\documentclass[11pt]{amsart}

\usepackage{amsmath, amssymb, amsthm, mathrsfs}
\usepackage[hidelinks]{hyperref}
\usepackage{geometry}
\usepackage{float}
\usepackage{esint}
\usepackage{mathtools}
\usepackage{tikz}
\usepackage{xcolor}
\newif\ifrevisions
\revisionstrue

\newtheorem{theorem}{Theorem}[section]
\newtheorem{proposition}[theorem]{Proposition}
\newtheorem{lemma}[theorem]{Lemma}

\newtheorem{question}[theorem]{Question}

\newtheorem{corollary}[theorem]{Corollary}
\theoremstyle{definition}
\newtheorem{definition}[theorem]{Definition}
\theoremstyle{remark}
\newtheorem{remark}[theorem]{Remark}
\newtheorem{example}[theorem]{Example}
 \newtheorem*{ack*}{Acknowledgements}
 \newtheorem*{fund*}{Funding}
 \newtheorem*{coi*}{Conflict of interest}
\newtheorem*{ai*}{AI-use Disclosure}

\numberwithin{equation}{section}
\numberwithin{figure}{section}
\numberwithin{table}{section}

\DeclareMathOperator{\Spec}{Spec}

\DeclareMathOperator{\tr}{tr}

\DeclareMathOperator{\Span}{span}

\DeclareMathOperator{\Hom}{Hom}

\DeclareMathOperator{\Hess}{Hess}

\newcommand{\C}{\mathbb{C}}
\newcommand{\R}{\mathbb{R}}

\newcommand{\vol}{\mathrm{vol}}

\newcommand{\dist}{\mathrm{dist}}

\newcommand\BR{\mathbb{R}}
\newcommand\BC{\mathbb{C}}

\newcommand\BZ{\mathbb{Z}}
\newcommand\BN{\mathbb{N}}

\newcommand\BS{\mathbb{S}}
\newcommand{\dbar}{\bar\partial}

\newcommand\CP{\mathbb{CP}}
\newcommand\BT{\mathbb{T}}

\newcommand\bz{\mathbf{z}}

\newcommand\CN{\mathcal{N}}

\newcommand\CH{\mathcal{H}}
\newcommand\CO{\mathcal{O}}
\newcommand\CL{\mathcal{L}}

\newcommand\CE{\mathcal{E}}

\newcommand\om{\omega}

\newcommand\Om{\Omega}

\newcommand\vph{\varphi}

\newcommand\w{\wedge}

\usepackage[
  backend=bibtex,
  style=numeric, 
  sorting=nyt,
  maxnames=50,
  doi=false,isbn=false,url=false,eprint=false,
  giveninits=true
]{biblatex}
\title[A strict stability framework]{A strict stability framework for minimal cones}
\author{Bryan Dimler}
\date{\today}
\address{Department of Mathematics \\ University of Notre Dame \\ Notre Dame, IN 46556 \\ USA}
\email{bdimler@nd.edu}

\begin{document}
\begin{abstract}
We develop a framework for determining the variational strict
stability of regular minimal cones in arbitrary codimension.
Given a homogeneous first-order representation of the second
variation of area, we use the Mellin transform to identify the
stability constant with the least eigenvalue of $B^*B$, where
$B$ is a first-order operator on normal sections of the link
which we call the critical indicial operator.

\medskip \noindent
For semi-calibrated minimal submanifolds of Riemannian manifolds,
we express the second variation of area as the sum of an excess
and a defect associated with the semicalibration. This formula
yields the requisite first-order representation for cones
calibrated by homogeneous calibrations and recovers the ground
state representation for stable minimal hypercones.

\medskip \noindent
For complex, special Lagrangian, associative, coassociative,
and Cayley cones, we characterize strict stability and the
critical normal Jacobi spaces. We establish sharp dimensional
lower bounds for the stability constant of strictly stable
complex hypercones and special Lagrangian cones of dimension
at least five. In other calibrated settings, we exhibit three
distinct mechanisms by which the stability constant can tend
to zero even when the topology of the link is fixed.

\medskip \noindent
Finally, we obtain a quantitative version of the Wu--Perdomo
characterization of equality in Simons' spectral estimate.
Using the isoparametric foliation through a Clifford hypersurface,
we establish a uniform spectral gap between the Lawson cones
and all other non-flat regular minimal hypercones of a given
dimension, including unstable cones. This answers a strengthened
form of a question posed by Chodosh in his ICM address concerning
minimal hypercones in $\mathbb{R}^8$.
\end{abstract}

\maketitle

\section{Introduction}
Minimal cones arise naturally in the study of singularities
of minimal submanifolds. For example, by the monotonicity
formula, tangent varifolds to stationary integral varifolds
are stationary cones \cite{All72}. Moreover, when a tangent
cone has multiplicity one and is smooth away from the origin
(i.e.\ \emph{regular}), it is unique by the work of Simon
\cite{Si83}. For higher codimension submanifolds, a natural class of
minimal cones to consider is the calibrated cones.
In their seminal work on calibrated geometries
\cite{HL82}, Harvey and Lawson identified five fundamental
calibrations: complex, special Lagrangian, associative,
coassociative, and Cayley. Of course, since calibrated cones are area-minimizing,
they are automatically stable. A much less understood
phenomenon is when their stability is strict, in the
sense that the second variation of area is coercive.

The original motivation for this work was to characterize
strict stability within each of the five calibrated classes
above. In doing so, we are led to a more general framework
for studying strict stability in arbitrary codimension.
The starting point is Simons' seminal work on minimal
varieties \cite{Sim68}, which initiated the study of stable
minimal hypercones. By separating variables on the cone,
Simons characterized stability in terms of the least
eigenvalue of an operator on the link, and showed that
stable regular minimal hypercones in $\BR^{n+1}$ are planar
when $n\leq6$, while the Simons cone in $\BR^8$ is stable.
In the same work, Simons showed that the second variation
of area of a complex submanifold can be expressed as the
squared $L^2$ norm of a first-order differential operator
whose kernel consists of the holomorphic normal sections.
McLean \cite{Mc98} later obtained second variation identities
of this type for the other fundamental calibrations (see
also the work of L\^e and Van\v{z}ura \cite{LV17} in the
associative and Cayley settings).

The key point of our approach is that these two ingredients,
namely separation of variables on the cone and the
first-order representation of the second variation,
can be combined. More precisely, whenever the second
variation admits a homogeneous first-order representation
as in Theorem~\ref{thm: main}, the associated spectral
operator on the link is of the form $B^*B$, where $B$
is a first-order differential operator on link normal
sections we will call the \emph{critical indicial
operator}. Thus, the study of strict stability reduces
to a first-order problem on the link.

Underlying our framework is a second variation
formula for semi-calibrated\footnote{An $n$-dimensional submanifold $M$ is semi-calibrated if there is an $n$-form of comass at most one on a neighborhood of $M$ which restricts to $\vol_M$ along $M$.} minimal submanifolds of Riemannian manifolds
(Theorem~\ref{thm: excess}), which expresses the second
variation of area as the sum of an excess and a defect
associated with a comass one form. In the calibrated
setting, the defect vanishes and we recover the
aforementioned second variation identities of Simons, McLean, and L\^e--Van\v{z}ura. More generally, the formula yields the
requisite first-order representation for every regular
cone calibrated by a parallel calibration in a metric
cone. By choosing the form associated
with the foliation generated by a positive homogeneous
Jacobi field, we also recover the classical ground state
representation for stable regular minimal hypercones.
As a consequence, our framework applies well beyond the five
fundamental calibrated geometries.

Before stating the main results, we define strict stability
and describe its relationship with the homogeneous Jacobi
fields on a cone. Let $C^n\subset\BR^m$ be a regular minimal
cone with link $\Sigma\subset\BS^{m-1}$ (that is, $C$ is
smooth and embedded away from the origin), and let
$C_1:=C\cap\overline{B}_1(0)\setminus\{0\}$.
We say that $C$ is \emph{strictly stable} if there exists
a constant $d_0>0$ such that
\begin{equation}\label{eq: strict stability}
    Q(V):=\int_{C_1}
    \big(|\nabla^\perp V|^2
    -\langle\widetilde A_CV,V\rangle\big)
    \,d\vol_C
    \geq d_0\int_{C_1}|V|^2r^{-2}\,d\vol_C
\end{equation}
for every compactly supported normal section $V$ on
$C_1$ vanishing on $\Sigma$. Here, $r$ denotes the
distance to the origin and $\widetilde A_C$ is the
symmetric endomorphism of the normal bundle determined
by the second fundamental form of $C$ (i.e. \emph{Simons'
operator}). We denote the largest real number $d_0$ for which the inequality holds in \eqref{eq: strict stability} by $d_0(C)$ and call it
the \emph{stability constant} of $C$. Thus, $C$ is
stable if and only if $d_0(C)\geq0$, and strictly stable
if and only if $d_0(C)>0$.

The stability constant of a minimal cone can be
characterized in terms of the spectrum of a second-order
elliptic operator on its link. Indeed, setting
$a:=(n-2)/2$ and letting $L_\Sigma$ denote the angular
part of the Jacobi operator of $C$, we have
\[
    d_0(C)=\min\Spec(J_\Sigma),
    \qquad J_\Sigma:=-L_\Sigma+a^2I.
\]
This characterization was first obtained for minimal
hypercones by Simons \cite[\S6]{Sim68}. In particular,
strict stability is equivalent to the positivity of
$J_\Sigma$. Notice that when $C$ is an $n$-dimensional
plane, we recover the classical Hardy inequality with
optimal constant $d_0(C)=a^2$.

Another way to characterize strict stability is in terms
of the homogeneous Jacobi fields on $C$. If $v$ is a
normal section on $\Sigma$ identified with its radial
parallel extension to $C$, then $r^\lambda v$ is a Jacobi
field on $C$ if and only if
\[
    J_\Sigma v=(\lambda+a)^2v.
\]
Thus, the homogeneities of Jacobi fields on a stable
regular minimal cone are symmetric about $-a$, and the
interval $(\gamma_-, \gamma_+)$, for 
\begin{equation} \label{eq: gamma_pm}
   \gamma_{\pm} := -a \pm \sqrt{d_0(C)},
\end{equation}
contains no such homogeneities. It follows that, for a
stable cone, strict
stability is equivalent to the nonexistence of nontrivial
homogeneous Jacobi fields of degree $-a$. We refer to
$-a$ as the \emph{critical homogeneity} and to the space
of homogeneous Jacobi fields of this degree as the
\emph{critical Jacobi space} of $C$. In our framework, we have
\[
    J_\Sigma = B^*B,\qquad
    d_0(C) = \min\Spec(B^*B),
\]
and the critical Jacobi space is identified with
$\ker B$.

A basic problem in the analysis of singular minimal
submanifolds is to solve the Jacobi equation with
asymptotic control of the solution near the singular
set. Strict stability gives a scale-invariant coercive
estimate on the cone, and hence solvability of the
Jacobi equation in the natural weighted energy space.
Moreover, the spectrum of $B^*B$ determines the
homogeneities of Jacobi fields and thus the exceptional
weights in the corresponding weighted linear theory. We emphasize that, although in the calibrated setting
the first-order operator arises from the calibration,
the coercivity estimate holds for arbitrary normal
variations. Thus, our characterizations are applicable
to the general conical Dirichlet problem for the minimal
surface system, rather than merely to perturbation
problems within a given calibrated class. Furthermore,
strict stability persists under sufficiently small
normal perturbations in scale-invariant norms, allowing
for the construction of (strictly) stable conically
singular minimal submanifolds by perturbative methods
\cite{CHS84,Sm89,Sm91,Dim25}. Strict stability, along with related quantitative
minimizing properties, has also played an important
role in the rigidity \cite{Sim68,HS85,Si94,ES24} and
regularity \cite{CMSW25,ES23} theory for minimal
hypersurfaces. Its significance for the structure of
area-minimizing hypercones and generic regularity is
further highlighted by Chodosh's discussion in his
ICM address \cite[\S14]{Cho26}.

Although canonical examples of strictly stable minimal
hypercones are known (such as the Simons cone),
surprisingly few examples are known in higher codimension. This is largely because the Jacobi operator for a higher codimension minimal cone acts on normal sections, which do not have a scalar representation. In \cite{DL252}, Lee and the author studied the strict
stability of complex, special Lagrangian, and coassociative calibrated cones.
Amongst other things, it was shown that every regular
special Lagrangian cone of dimension at least five
is strictly stable, and that a sufficient condition
for strict stability in dimension four is the simple
connectedness of the link. Moreover, examples of
regular complex cones which are stable but not strictly
stable were given, and the strict stability of the
graphical coassociative calibrated Lawson--Osserman
cone was proved. The results of the present work generalize those of \cite{DL252} considerably, and
provide a common explanation for the strict stability
phenomena observed therein.

\subsection{Main results}
We now state the main consequences of our proposed framework. While the theory
will be developed in the general metric cone setting,
for simplicity we state most of our results in the
Euclidean setting.

\subsubsection{Characterizations of strict stability}
We state the strict stability criteria for the five fundamental calibrations, each of which follows from a fairly direct application of the Mellin characterization theorem, Theorem \ref{thm: main}. The Mellin characterization is found in Section \ref{sec: framework}, and its proof in Appendix \ref{app: main}. A primer on each calibration we consider can be found in Section \ref{sec: calibrations}. We begin by setting some notation.

In the complex case, $C$ has complex dimension $n$,
$X$ denotes the projectivization of $C$, $\mathcal{N}$ denotes the
holomorphic normal bundle of $X$ in the corresponding complex projective space, $\CO_X(-n)$ denotes the $n$-th tensor power of the tautological line bundle over $X$, and \[h^0(X,E):=\dim_{\BC}H^0(X,E)\] represents the
complex dimension of the space of global holomorphic
sections of $E$. In the special Lagrangian case, $\Delta_0=-\Delta_\Sigma=d_\Sigma^*d_\Sigma$ represents the nonnegative scalar Laplacian on
$\Sigma$ and $b_i(\Sigma)$ its $i$-th Betti number. For a coassociative cone,
the curl operator
\[
  \operatorname{curl}_\Sigma := *_\Sigma d_\Sigma
\]
acts on coclosed $1$-forms on $\Sigma$, where $\Sigma$ is equipped with the
orientation induced by the orientation of $C$ opposite to its calibrated
orientation.\footnote{Note that many authors, such as Lotay~\cite{Lo12},
choose the opposite orientation. Our choice of orientation is that of
McLean~\cite{Mc98} since it is the McLean variational identities this work uses.}
For associative and Cayley cones, respectively, we set
\[
  T_\Sigma v := v + \sum_{j=1}^{2} \sigma \times \big(e_j \times \nabla^\perp_{e_j} v\big),
  \qquad
  D_\Sigma v := \sum_{j=1}^{3} e_j \times_\sigma \nabla^\perp_{e_j} v,
\]
where $\{e_j\}_{j=1}^{\dim\Sigma}$ is a local orthonormal tangent frame for $\Sigma$,
$v \in \Gamma(N\Sigma)$, and $\times$ and $\times_\sigma$ denote the cross
products associated with the standard $G_2$-structure on $\mathbb{R}^7$ and
the standard nearly parallel $G_2$-structure on $\mathbb{S}^7$, respectively.
\begin{theorem}[Strict stability criterion]\label{thm: strictly-stable}
Let $C \subset \mathbb{R}^m$ be a regular cone with $2\leq\dim_\BR C<m$ and link
$\Sigma$ in the ambient unit sphere, possibly disconnected, and suppose that $C$
is calibrated by one of the fundamental calibrations. Then $C$ is strictly
stable if and only if the corresponding condition in the table below holds: \medskip
\begin{center}
\renewcommand{\arraystretch}{1.3}
\begin{tabular}{l|c|c|c}
\hline
Calibration & $\dim_\BR C$ & Strict stability criterion & Critical nullity \\
\hline
Complex & $2n$ & $H^0(X,\mathcal{N}\otimes\mathcal{O}_X(-n))=\{0\}$ & $2h^0(X,\mathcal{N}\otimes\mathcal{O}_X(-n))$ \\
\hline
Special Lagrangian & $2$ & Never & $2\,b_0(\Sigma)$ \\
 & $3$ & $\frac{3}{4}\notin\operatorname{Spec}(\Delta_0)$ & $\dim\ker\big(\Delta_0-\frac{3}{4}\big)$ \\
 & $4$ & $b_1(\Sigma)=0$ & $b_1(\Sigma)$ \\
 & $\geq 5$ & Always & $0$ \\
\hline
Coassociative & $4$ & $-1\notin\operatorname{Spec}(\operatorname{curl}_\Sigma)$ & $\dim\ker(\operatorname{curl}_\Sigma+1)$ \\
\hline
Associative & $3$ & $\frac{1}{2}\notin\operatorname{Spec}(T_\Sigma)$ & $\dim\ker\big(T_\Sigma-\frac{1}{2}\big)$ \\
\hline
Cayley & $4$ & $1\notin\operatorname{Spec}(D_\Sigma)$ & $\dim\ker(D_\Sigma-1)$ \\
\hline
\end{tabular}
\end{center}
\medskip
Moreover, in each case $0 \le d_0(C) \le (\dim_{\mathbb{R}} C-2)^2/4$, with equality on the
right achieved, for instance, by the flat cones.\footnote{That is, a cone whose link is the union of totally geodesic spheres.}
\end{theorem}
For each of the complex, special Lagrangian, coassociative, associative, and Cayley calibrations, we exhibit explicit strictly stable examples. On the other hand, non-strict examples in each class are found, except for the associative case. For complex cones, examples exist having each complex dimension $\geq 1$. In contrast, in the special Lagrangian case non-strict examples are produced when $n = 2$ (the flat cones of Example~\ref{ex: flatcones}) and $n=4$, but not when $n = 3$. In both 3D cases where non-strict examples are not known, the issue is the restrictive condition that a single value must belong to the associated spectrum displayed in the table above. For the coassociative and Cayley calibrations, this issue is trivialized due to the existence of non-strict complex surface cones (Corollaries~\ref{cor: Fermat-coassoc} and \ref{cor: Cayley-inclusions}).

\begin{remark}[General ambients]
The characterizations of strict
stability extend to regular calibrated cones in metric cones
equipped with the corresponding parallel geometric structures.
Indeed, the Mellin characterization and the second variation
formula underlying our arguments are established in this
more general setting. We discuss the necessary adjustments
in Section~\ref{sec: general ambients}. Note, however, that
some of the quantitative bounds obtained in the Euclidean
setting rely on the Jacobi fields generated by ambient
translations and do not follow in general.
\end{remark}

\subsubsection{Dimensional bounds}
In view of Theorem~\ref{thm: strictly-stable}, it is natural to ask whether strict stability alone
gives a uniform positive lower bound for $d_0(C)$ amongst regular calibrated cones of a
given dimension. The following proposition shows that the answer is yes for complex
hypercones and for special Lagrangian cones of dimension at least five.
\begin{proposition}[Dimensional bounds]\label{prop:dimensional}
The following hold:
\begin{itemize}
\setlength{\itemsep}{3pt}
  \item[(i)] Let $C^n \subset \mathbb{C}^{n+1}$, $n \ge 2$, be a regular complex hypercone
  of degree $d$. Then $C$ is strictly stable if and only if $d < n$, in which case
  \[
    1 \le d_0(C) \le (n-d)^2 .
  \]
  Thus, $d_0(C) = 1$ when $d = n-1$, so the lower bound is sharp for each
  $n \ge 2$.
  \item[(ii)] Let $C^n \subset \mathbb{C}^n$, $n \ge 5$, be a regular special Lagrangian cone.
  Then
  \[
    d_0(C) \ge (n-4)^2/4,
  \]
  with equality achieved if and only if $b_1(\Sigma) > 0$. The equality holds, for example, for the special Lagrangian Harvey--Lawson cones.
\end{itemize}
\end{proposition}

Proposition~\ref{prop:dimensional} is proved in Proposition~\ref{prop: hypersurface} and Theorem~\ref{thm: SL}. Part~(i) also yields an analogue of Simons' upper bound for real hypercones: every non-planar regular complex hypercone satisfies $d_0(C)\le(n-2)^2$, with equality for the standard quadric cone (Proposition~\ref{prop: complex-Simons}). There is no such gap below the flat value $a^2$ of Lemma~\ref{lem: translation} for special Lagrangian cones in $\BC^3$ or associative cones, since non-flat cones in both classes attain $d_0(C)=a^2$ (Corollary~\ref{cor: HLcone}(i) and Corollary~\ref{cor: ASnulltorsion}).

In both cases of Proposition~\ref{prop:dimensional},
the lower bound follows from a spectral estimate on the
link that is independent of its geometry. In the case
of complex hypercones, this is a consequence of the
Bochner--Kodaira--Nakano identity applied to the
critically twisted normal bundle over the
projectivization $X$ (cf.\ \cite{De12}). In the
special Lagrangian case, the lower bound follows
directly from the expression for $d_0(C)$ in terms
of the Hodge spectra of the link.

It is natural to ask whether the codimension-one
assumption in (i) and the dimensional restriction
in (ii) are necessary, and, more generally, whether
strict stability alone gives a uniform positive
lower bound for $d_0(C)$ in the other calibrated
settings. The following proposition shows that,
in each of the cases where we establish the failure
of such a bound, the topology of the link can be
kept fixed.

\begin{proposition}[Sharpness]\label{prop:sharp}
For each of the complex, special Lagrangian ($n=3,4$), associative, and Cayley calibrations, there exist strictly stable regular calibrated cones
$C_j$ whose links have a fixed topology, such that $d_0(C_j) \to 0$. Hence, the codimension-one assumption in
Proposition~\ref{prop:dimensional}(i) and the restriction $n \ge 5$ in
Proposition~\ref{prop:dimensional}(ii) cannot be removed.
\end{proposition}

In the complex case, the cones are affine cones over projective linear images of the
twisted cubic in $\CP^3$ that degenerate to the union of a conic and a line
(Proposition~\ref{prop: Cfailure}). In the special Lagrangian case with $n = 3$, we use
the embedded minimal Legendrian tori of Haskins~\cite{Ha04}
(Proposition~\ref{prop: SL3failure}), and for $n = 4$, a family of Legendrian
projective linear images of the twisted cubic (Proposition~\ref{prop: SL4failure}).
The calibration, ambient space, and link of each of the examples above are recorded in the table below, with the second column in the last row displaying the complex dimension.

\medskip
\begin{center}
\renewcommand{\arraystretch}{1.2}
\begin{tabular}{l|c|c|c}
\hline
Calibration & Dimension & Ambient space & Link \\
\hline
Special Lagrangian & $3$ & $\BC^3$ & $\BT^2$ \\
Special Lagrangian & $4$ & $\BC^4$ & $\BS^3/\BZ_3$ \\
Complex & $2$ & $\BC^4$ & $\BS^3/\BZ_3$ \\
\hline
\end{tabular}
\end{center}

\medskip
The associative and Cayley examples are constructed from the 3D and 4D special Lagrangian examples described above, so the chart covers the degeneration families in each calibrated class in Proposition \ref{prop:sharp}. Interestingly, each example listed in the table exhibits a different mechanism of degeneration of the stability constant (see Remarks \ref{rmk: degeneration1}, \ref{rmk: degeneration2}, and \ref{rmk: degeneration3} for heuristic descriptions).

\subsubsection{A uniform spectral gap for minimal hypercones}
We now turn to minimal hypercones, for which the study of
strict stability is considerably more classical. Suppose
$C^n\subset\BR^{n+1}$ is a regular minimal hypercone with
link $\Sigma^{n-1}\subset\BS^n$, $n\geq3$. Recall that
$d_0(C)=a^2+\mu_1$, where $\mu_1$ is the least eigenvalue
of \[-L_\Sigma=-\Delta_\Sigma-|A_\Sigma|^2.\]
Simons showed that $\mu_1\leq-(n-1)$ unless $\Sigma$
is totally geodesic \cite[\S 6]{Sim68}. Thus, every
regular minimal hypercone which is not a hyperplane satisfies
\begin{equation}\label{eq: Simons bound}
    d_0(C)\leq\frac{n^2-8n+8}{4}.
\end{equation}
Equality is achieved by the Lawson cones $C_{p,q}$
(see Example~\ref{ex: lawsoncones}), and Wu and Perdomo
independently showed that equality characterizes them
\cite{Wu93, Per02}.

In his ICM address, Chodosh asks whether, assuming the
existence of non-quadratic area-minimizing hypercones in
$\BR^8$, one can estimate the gap between their stability
constants and that of the quadratic cones
\cite[\S14, item (2)]{Cho26}.\footnote{In a recent research draft, Halavati, Lihn, and Spolaor
\cite[Theorem 11.1]{HLS26} have announced a classification
of area-minimizing hypercones in $\BR^8$: up to rotation,
every such cone is a hyperplane, $C_{3,3}$, or $C_{2,4}$. The proof
in \cite{HLS26} is computer-assisted and, by their own account, makes extensive use of Astra 6.3. As stated there, the proofs await independent verification.}
Since the singular set of an area-minimizing hypercone in
$\BR^8$ has dimension zero, every such cone is regular. We answer a stronger form of Chodosh's question in the affirmative. Precisely, we establish a spectral
gap in every dimension $n\geq3$ using an elementary argument without assuming stability.
\begin{theorem}\label{thm: uniform gap intro}
For each $n\geq3$, there exists $\varepsilon_n>0$ such that
every regular minimal hypercone $C^n\subset\BR^{n+1}$
which is neither a hyperplane nor a Lawson cone satisfies
\[
    d_0(C)\leq\frac{n^2-8n+8}{4}-\varepsilon_n.
\]
\end{theorem}
\begin{corollary}\label{cor: R8}
There exists $\varepsilon>0$ such that every regular
minimal hypercone $C^7\subset\BR^8$ which is neither
flat nor quadratic (i.e.\ not one of the Lawson cones
$C_{1,5}$, $C_{2,4}$, $C_{3,3}$) satisfies
\[
    d_0(C)\leq\frac14-\varepsilon.
\]
\end{corollary}
\begin{remark}\label{rmk: R8}
If the spectral gap in dimension seven could be shown
to be at least $1/4$, then every strictly stable regular
minimal hypercone in $\BR^8$ would be either flat or
quadratic, while a gap $\varepsilon > 1/4$
would yield the same classification for stable cones, together with the uniform bound $d_0(C)\leq1/4-\varepsilon<0$ for every other non-flat regular minimal hypercone in $\BR^8$. The strictly stable class is
strictly larger: the Lawson cone $C_{1,5}$ is strictly stable but
not area-minimizing \cite{Sim74, Lin87}.
\end{remark}

The proof of Theorem~\ref{thm: uniform gap intro} makes
use of the ground state transform, which, as we will see
in Corollary~\ref{cor:applies}, provides a realization of
our framework in the setting of stable minimal hypercones.
To illustrate the usefulness of the ground state identity
in this setting, let $\phi_1>0$ be a first eigenfunction
of $-L_\Sigma$, and define the spectral gap
\[
    \delta(C):=\frac{n^2-8n+8}{4}-d_0(C)
    =-(n-1)-\mu_1.
\]
Applying the ground state identity on $\Sigma$ gives
\begin{equation}\label{eq: gap formula intro}
    \delta(C)
    =\fint_\Sigma\big(|A_\Sigma|^2-(n-1)\big)
    +\fint_\Sigma|\nabla\log\phi_1|^2.
\end{equation}
This identity already appears in the work of Perdomo
\cite[\S3, eq.~(3.1)]{Per02}. Applying the same ground state identity
to $|A_\Sigma|$ and using Simons' identity, we obtain
\begin{equation}\label{eq: second gap formula intro}
    \delta(C)\int_\Sigma|A_\Sigma|^2
    =  \int_\Sigma
    \big(|\nabla A_\Sigma|^2-|\nabla|A_\Sigma||^2\big) +\int_\Sigma\phi_1^2
    \big|\nabla(|A_\Sigma|/\phi_1)\big|^2.
\end{equation}
Together with the refined Kato inequality, the latter
identity yields a short alternative proof of Simons'
estimate \eqref{eq: Simons bound} and the Wu--Perdomo
characterization of its equality case. More importantly
for our purposes, it retains the error in the classical
estimate. Indeed, we have
\[
    \fint_\Sigma|\nabla A_\Sigma|^2
    \leq\frac{n+1}{2}\delta(C)
    \fint_\Sigma|A_\Sigma|^2.
\]
Using the two gap identities, we show that if $\delta(C)$
is small, then the second fundamental form of $\Sigma$
is nearly parallel and its squared norm is close to
$n-1$ in $L^2$. The remaining difficulty lies in turning
these integral estimates into a rigidity statement,
without an a priori bound on the area of $\Sigma$.
This is accomplished in Section \ref{sec: gap}
using the isoparametric foliation associated with a
Clifford hypersurface. Interestingly, the excess and
defect of the comass one form determined by this
foliation, in the sense of Theorem~\ref{thm: excess},
play an important role in the argument.\footnote{Note that Theorem \ref{thm: uniform gap intro} has recently been obtained independently by Cui and Wang \cite[Theorem~1.1]{CW26} in the equivalent setting of closed embedded minimal
hypersurfaces of spheres. While the two proofs share several key ideas, our argument
differs primarily in its use of the ground state representation
and the excess--defect decomposition associated with the
isoparametric foliation through a Clifford hypersurface, and can be used to obtain quantitative estimates for the gap constant (see \cite{Dim26b}).}

\begin{remark}
    The reader primarily interested in Theorem \ref{thm: uniform gap intro} can safely skip ahead to Section \ref{sec: gap}, provided they are familiar with the material in Section \ref{sec: strictlystable} and take a look at Corollary \ref{cor:applies}(ii). In fact, each subsection of Section \ref{sec: calibrated} is mostly self-contained outside of the preliminary material in Sections \ref{sec: theory} and \ref{sec: calibrations}.
\end{remark}
\begin{remark}
    The proof of Theorem~\ref{thm: uniform gap intro} is
qualitative. In a companion paper \cite{Dim26b},
we obtain an explicit value for $\varepsilon_n$ by a
more technical argument. We have included the qualitative
proof here due to its relationship to our framework,
along with its relative simplicity.
\end{remark}

\subsection{Relation to other notions of stability.}
We emphasize that the notion of strict stability
considered in this work is a variational one
and should be distinguished from the notions
of stability arising in the deformation theory
of calibrated submanifolds with conical
singularities. For instance, in the special Lagrangian setting
Joyce \cite{JoyceV} introduced the stability
index $\operatorname{s\text{-}ind}(C)$ of a
special Lagrangian cone, defined in terms
of the eigenvalues of the scalar Laplacian
on its link in a certain interval, after
accounting for the eigenfunctions arising
from ambient symmetries and the locally
constant functions. A special Lagrangian
cone is said to be stable in the sense of
Joyce if its stability index is zero. This condition is
sometimes called strict stability in the literature, and
should not be confused with the variational notion used here. Analogous stability indices have been
introduced in the coassociative and
associative cases by Lotay \cite{Lo12}
and Bera \cite{Be26}, respectively. It is unclear whether a corresponding Joyce-type stability index has been developed for Cayley cones, though the deformation theory is reasonably well developed (e.g. \cite{Moore}).

\subsection{Organization}
Section~\ref{sec: theory} develops the strict stability framework. In
Section~\ref{sec: strictlystable}, we recall the spectral
characterization of the stability constant and record two
elementary upper bounds. Section~\ref{sec: framework} introduces the Mellin characterization (Theorem~\ref{thm: main}) which is the foundation of this work. We then discuss the
excess--defect second variation formula (Theorem~\ref{thm: excess}),
show that both calibrated cones and stable minimal hypercones admit
Mellin representations (Corollary~\ref{cor:applies}), and interpret
the critical indicial operator in terms of the excess and defect of
the link. 

Section~\ref{sec: calibrations} recalls the five
fundamental calibrations, their primary conical models, and the
corresponding second variation identities we use. In Section~\ref{sec: calibrated}, we apply our framework to each
calibration in turn: complex cones (Section~\ref{sec: complex}),
special Lagrangian cones (Section~\ref{sec: SL}), coassociative
cones (Section~\ref{sec: coassociative}), and associative and
Cayley cones (Section~\ref{sec: AC}). Together, this collection of results proves
Theorem~\ref{thm: strictly-stable} and
Propositions~\ref{prop:dimensional} and~\ref{prop:sharp}.
Section~\ref{sec: general ambients} discusses generalizations of these
results in K\"ahler, Calabi--Yau, $G_2$, and
$\operatorname{Spin}(7)$ cones.

In Section~\ref{sec: gap}, we turn to minimal hypercones. Here, we prove
the two gap identities, derive integral pinching estimates for
the second fundamental form, and combine them with the
excess--defect decomposition along the isoparametric foliation
through a Clifford hypersurface to prove
Theorem~\ref{thm: uniform gap intro}. Section~\ref{sec: questions}
discusses open questions stemming from this work and related works.

Finally, Appendix~\ref{app: framework} contains the proofs of
Theorems~\ref{thm: main} and~\ref{thm: excess}, along with
Corollary~\ref{cor:applies}. In Appendix~\ref{app: simons}, we
re-derive Simons' second variation identity within our
framework. Appendix~\ref{app: degenerate} contains the
constructions behind Proposition~\ref{prop:sharp}, and
Appendix~\ref{app: figures} collects the accompanying figures to assist the reader.

\begin{ack*}
    I thank Connor Mooney and Rick Schoen for the many conversations and lectures during my doctoral studies that inspired this project, as well as Nick Edelen and Yangyang Li for their continued support during my time as a postdoctoral researcher. I am also grateful to Rafe Mazzeo and Otis Chodosh for their interest, along with Aranya Sen and Chen-Kuan Lee for feedback on earlier drafts of this manuscript.
\end{ack*}
\begin{ai*}
The author acknowledges the use of ChatGPT Edu (GPT--6.2 series reasoning models) and Claude Opus--5.5 in exploring proof strategies, assisting with symbolic computations, locating examples and references, and refining the exposition. The proof of Theorem \ref{thm: uniform gap intro} was discovered by GPT after the author suggested its resolution seemed plausible under the Mellin representation framework. We have provided a simplified version of the original proof. A quantitative version of the result can be found in \cite{Dim26b}, which is available as a research note on the author's academic webpage.\footnote{The quantitative proof was produced by the author (via ChatGPT) due to interest by O. Chodosh. The public draft of the quantitative proof is largely AI generated, with light editing from the author. The current estimate on $\varepsilon_n$ is by no means sharp. The note is being made available in the hopes that progress on a sharp estimate and classification of stable hypercones can be made. However, it seems that a different approach is needed.} All AI-assisted proofs have been independently checked by the author. Access to ChatGPT Edu was provided by the University of Notre Dame, and access to Claude was provided by Y. Li with support from the University of Notre Dame. 
\end{ai*}

\section{Framework}\label{sec: theory}

We discuss strict stability of regular cones more thoroughly and introduce the Mellin representation framework.
\subsection{Strict stability}\label{sec: strictlystable}
Let $(Y^{m-1},g_Y)$ be a Riemannian manifold and let \[M := \mathbf C(Y)= \big((0,\infty) \times Y\big) \cup\{o\}\] be its metric cone, with vertex $o$ the image of $\{0\}\times Y$, the inherited cone metric $g:=dr^2+r^2g_{Y}$ on $M\setminus\{o\}$, and dilations $\delta_\mu(r,y)=(\mu r,y)$. The model case is $Y = \mathbb{S}^{m-1}$, for which $M = \mathbb R^m$ is flat Euclidean space and $o=0$. Let $n,m \in \BN$ with $1 \leq n \leq m-1$ and $m \geq 3$ and suppose $C^n\subset M$ is a \emph{regular minimal cone} with vertex at $o$; i.e. $C=\mathbf C(\Sigma)$ for a closed embedded minimal submanifold $\Sigma^{n-1}\subset Y$, so that $C$ is embedded and $C \setminus \{o\}$ is smooth. The intersection $C \cap \{r=1\} \cong\Sigma$ is called the \emph{link} for $C$, and it is a compact embedded smooth submanifold of $Y$. When $M = \mathbb R^m$, the origin is a regular point for $C$ if and only if $\Sigma$ is a totally geodesic $(n-1)$-sphere in $\mathbb{S}^{m-1}$. In this case, $C$ is an $n$-plane in $\R^m$ passing through the origin. When $M=\mathbb R^m$ and $n \leq 2$, then $C$ is a flat cone; i.e. a union of rays when $n=1$, or a union of planes meeting only at the origin when $n=2$. We will always identify $C$ with $C\setminus \{o\}$ when $C$ is singular at the vertex.

Let $r$ be the radial coordinate of $M$ (so $r=|x|$ when $M=\mathbb R^m$) and set $C_1 := C\cap\{0<r\leq1\}$. Throughout, $\Gamma_c(NC)$ denotes smooth normal sections compactly supported away from the vertex, including when the vertex is regular. After integrating by parts in the connection term, one can express the second variation $Q$ on normal sections $V \in \Gamma_c(NC)$ by
\[Q(V)=-\int_C\langle LV,V\rangle, \qquad
 L=\Delta^\perp+\widetilde A_C +\mathcal R_M,\]
where $\Delta^\perp$ is the normal Laplacian (with non-positive sign) and \[\mathcal R_M(V):=\sum_{i=1}^n\bigl(R_M(e_i,V)e_i\bigr)^\perp\] for a local orthonormal frame $\{e_i\}$ of $TC$, with the sign convention \[\langle\mathcal R_M(V),V\rangle = \sum_i\sec_M(e_i,V)|V|^2\] for unit $e_i\perp V$. When $M = \BR^m$ we have $\mathcal R_M  \equiv 0$. The operator $L$ is called the \emph{Jacobi operator} for $C$. Since $R_M(\cdot,\partial_r)=0$ and, on vectors tangent to the slices, $R_M=r^{-2}\bigl(R_Y-g_Y\wedge g_Y\bigr)$ (O'Neill's formulas for the warped product), the Jacobi operator has the polar form
\[L = \partial_r^2 + (n-1)r^{-1}\partial_r + r^{-2}L_\Sigma, \qquad L_\Sigma := \Delta_\Sigma^\perp + \widetilde A_\Sigma +\mathcal R_{Y}-(n-1),\]
where $\widetilde A_\Sigma$ and $\mathcal R_{Y}$ are computed for $\Sigma\subset Y$. Thus, \[-L_\Sigma=\mathcal J_{\Sigma\subset Y}+(n-1), \qquad  \mathcal J_{\Sigma\subset Y}:=-\Delta^\perp_\Sigma-\widetilde A_\Sigma-\mathcal R_{Y}\] where $\mathcal{J}_{\Sigma\subset Y}$ is the Jacobi operator of $\Sigma$ as a minimal submanifold of $Y$. For $Y = \mathbb S^{m-1}$, one has $\mathcal R_{Y} =(n-1)\,I$, and $L_\Sigma=\Delta^\perp_\Sigma+\widetilde A_\Sigma$.

We now describe (strict) stability variationally, as opposed to the spectral characterization in the introduction. Define the weighted Rayleigh quotient
 \begin{equation}\label{eq: rquotient}
     d_0(C) := \inf\Bigg\{
 \frac{Q(V)}{\| V\|_{r}^2} : V \in \Gamma_c(NC_1), \quad V = 0 \text{ on } \Sigma, \quad V \neq 0\Bigg\}, \quad \|V\|_r := \Big(\int_{C_1} |V|^2 r^{-2} \Big)^{\frac{1}{2}}.
 \end{equation}
A regular minimal cone is called \emph{stable} if $Q(V) \geq 0$ for all $V \in \Gamma_c(NC_1)$ vanishing on $\Sigma$. This is equivalent to the condition that $d_0(C) \geq 0$. We say that $C$ is \emph{strictly stable} if $d_0(C) > 0$. Equivalently, one may take the infimum over nonzero $V\in\Gamma_c(NC)$, with both integrals taken over $C$. This is because a dilation moves any compact support into $\{0<r<1\}$ without changing the quotient. Conversely, a section with zero trace on $\Sigma$ can be extended by zero and approximated in $W^{1,2}$ on a compact annulus by smooth sections. We use $\|\cdot\|_r$ for the corresponding weighted norm on either domain. Set
\[a := (n-2)/2, \qquad t=\log r.\]
Then every $V \in \Gamma_c(NC)$ supported away from the vertex has a unique representation \[V(r,\sigma) = r^{-a}w(t,\sigma).\] In these coordinates, we have
\begin{equation}\label{eq: cylinder}
    Q(r^{-a}w) =\int_{\mathbb R}\bigl(\|w_t\|_{L^2(\Sigma)}^2+
       \langle(-L_\Sigma+a^2)w,w\rangle\bigr)\,dt, \quad
 \|r^{-a}w\|_r^2 =\int_{\mathbb R} \|w\|_{L^2(\Sigma)}^2\,dt.
\end{equation}

Indeed, since the cone metric is
\[g_C := dr^2 + r^2 g_\Sigma\]
for $g_\Sigma$ the metric induced on $\Sigma$ by $Y$ and $dt = r^{-1}dr$, integration by parts, the polar form for the Jacobi operator, and a change of variable give:
\begin{equation*}
    Q(V)= \int_\BR \big(\|w_t - aw\|_{L^2(\Sigma)}^2 - \langle L_\Sigma w, w \rangle_{L^2(\Sigma)}\big) \, dt.
\end{equation*}
For compactly supported $w$, the cross term vanishes in the first term in the sum and we get the first expression in \eqref{eq: cylinder}. The second expression is immediate after one notes that the volume measure on $C$ is
\[d\vol_C := r^{n-1} \,dr d\sigma,\]
where $d\sigma$ is the volume measure on $\Sigma$ induced by the metric $g_\Sigma$. As a result, we recover the spectral formula stated in the introduction
\begin{equation}\label{eq: spectral}
    d_0(C) = a^2+\mu_1, \qquad \mu_1 := \min\operatorname{Spec}(-L_\Sigma),
\end{equation}
originally obtained by Simons \cite[\S 6]{Sim68} for $M=\mathbb R^m$ (see \cite[Proposition 2.1]{DL252} for high codimension). The inequality
\[d_0(C) \geq a^2 + \mu_1\]
is proved directly by plugging \eqref{eq: cylinder} into the Rayleigh quotient \eqref{eq: rquotient}, while the reverse inequality can be proved by considering
\[w_T(t,\theta) := \chi(t/T)\phi_1(\theta) \text{ } \text{ for } T>0, \quad \chi \in C_c^\infty(\BR), \quad -L_\Sigma \phi_1 = \mu_1 \phi_1.\]
It follows that $C$ is stable if and only if $a^2 \geq - \mu_1$, and strictly stable if and only if the inequality is strict. We will set
\[J_\Sigma := -L_\Sigma + a^2.\]
Since $(n-1)+a^2=n^2/4$, equivalently $J_\Sigma=\mathcal J_{\Sigma \subset Y}+n^2/4$ and
\[
d_0(C)=\lambda_1\bigl(\mathcal J_{\Sigma \subset Y}\bigr)+\frac{n^2}{4},
\]
so $C$ is strictly stable if and only if $\lambda_1(\mathcal J_{\Sigma \subset Y})>-n^2/4$.
\begin{example}[Flat Cones]\label{ex: flatcones}
    If $C$ is a flat regular minimal cone in $M=\mathbb R^m$, then $d_0(C) = (n-2)^2/4$ since $\widetilde A_C$ vanishes. Hence, flat cones are strictly stable unless $n = 2$. Consequently, all 1D regular minimal cones in $\mathbb R^m$ are strictly stable since they are necessarily unions of rays, while all 2D regular minimal cones in $\mathbb R^m$ are not strictly stable since their links are great circles --- implying they are flat. In particular, every 1D regular complex cone, i.e. a finite union of complex lines, is not strictly stable. Similarly, the special Lagrangian cone $\BR^2 \cup i \BR^2 \subset \BC^2$, which has an isolated singularity at the origin, is not strictly stable.
\end{example}

The spectral formula \eqref{eq: spectral} reduces the problem of checking strict stability to the computation of the least eigenvalue $\mu_1$ of $-L_\Sigma$: the cone $C$ is strictly stable if and only if $\mu_1 > -a^2$. We illustrate this with the Lawson cones, for which $\mu_1$ can be computed by hand.
\begin{example}[Lawson Cones]\label{ex: lawsoncones}
For integers $p,q\geq 1$, set $n=p+q+1$ and consider
the Lawson cone
\[
C_{p,q}:=
\left\{(x,y)\in
\BR^{p+1}\times\BR^{q+1}:
q|x|^2=p|y|^2\right\}
\subset \BR^{n+1}.
\]
Its link is the minimal hypersurface
\[
\Sigma_{p,q}
:=
\BS^p\left(\sqrt{\frac{p}{p+q}}\right)
\times
\BS^q\left(\sqrt{\frac{q}{p+q}}\right)
\subset \BS^n.
\]
The squared norm of its second fundamental form is
constant and satisfies
\[
|A_{\Sigma_{p,q}}|^2=p+q=n-1.
\]
Since the link is minimal and
$\Delta_{\Sigma_{p,q}}$ has a nonpositive spectrum,
the least eigenvalue of the operator
\[
-L_{\Sigma_{p,q}}
=-\Delta_{\Sigma_{p,q}}-|A_{\Sigma_{p,q}}|^2
\]
is $-(n-1)$, attained by constant functions.
The spectral formula \eqref{eq: spectral} gives
\[
d_0(C_{p,q})
=\frac{(n-2)^2}{4}-(n-1)
=\frac{n^2-8n+8}{4}.
\]
We deduce that $C_{p,q}$ is stable if and only if
$n\geq 7$, and it is strictly stable in precisely the
same dimensions. When $n = 7$, one has
\[
d_0(C_{p,q}) = 1/4.
\]
Thus, every Lawson cone of dimension at least seven
is a strictly stable regular minimal cone with
an isolated singularity at the origin.
\end{example}

We record the following two simple lemmas for future use. Both use the translations of $\mathbb R^m$, so we state them for $M=\mathbb R^m$. The first shows that the stability constant of any regular minimal cone in $\mathbb R^m$ is bounded above by that of a plane of the same dimension.\footnote{This fact is classical, and follows from the observation that translations generate Jacobi fields \cite[Corollary 3.3.1]{Sim68}.}
\begin{lemma}\label{lem: translation}
Let $C^n\subset\R^m$ be a regular minimal cone with link $\Sigma$. For $e \in \BR^m$, let $e^\perp$ denote the normal projection of $e$ onto $N_\sigma C$ at $\sigma \in \Sigma$. Then there is an $e \in \BR^m$ satisfying
\[
J_\Sigma e^\perp = a^2 e^\perp, \qquad e^\perp \not\equiv 0.
\]
In particular, $d_0(C) \le a^2 = (n-2)^2/4$, with equality achieved for the flat cones.
\end{lemma}
\begin{proof}
Since translations preserve minimality, the normal component $e^\perp$ of the constant vector field $e$ is a Jacobi field on $C$. Since the normal space of $C$ is constant along rays, we have $e^\perp(r\sigma) = e^\perp(\sigma)$, so $e^\perp$ is homogeneous of degree zero. For a normal section $v$ on $\Sigma$, identified with its radial extension, the polar form of the Jacobi operator gives
\[
L(r^\lambda v) = r^{\lambda-2}\big(\lambda(\lambda+n-2)v + L_\Sigma v\big).
\]
Since $\lambda(\lambda+n-2) = (\lambda+a)^2-a^2$, it follows that $r^\lambda v$ is a Jacobi field if and only if $J_\Sigma v = (\lambda+a)^2 v$. Taking $\lambda = 0$ and $v = e^\perp$ gives $J_\Sigma e^\perp = a^2 e^\perp$. If $e^\perp \equiv 0$ for every $e \in \BR^m$, then $T_\sigma C = \BR^m$ for each $\sigma \in \Sigma$, contradicting $n \leq m-1$. Since $d_0(C) = \min\Spec(J_\Sigma)$ by \eqref{eq: spectral}, we conclude that $d_0(C) \le a^2$. Equality for the flat cones was observed in Example \ref{ex: flatcones}.
\end{proof}
Lemma \ref{lem: translation} shows that the upper bound in Theorem \ref{thm: strictly-stable} holds for every regular minimal cone in $\mathbb R^m$. Note that Simons proves a stronger estimate in codimension one \cite[Lemma 6.1.7]{Sim68}.

\begin{lemma}\label{lem: inclusion}
For a regular minimal cone $C^n\subset\R^m$, the inclusion
$C \hookrightarrow\R^{m+k}$ satisfies
\[
 d_0^{m+k}(C)= d_0^{m}(C).
\]
\end{lemma}
\begin{proof}
    If $C \hookrightarrow \BR^{m+k}$, then $\Sigma \hookrightarrow \mathbb{S}^{m+k - 1}$. Notice that the $a^2$ term depends only on $n$, so we need to show that $\mu_1$ is not altered. Let $L_\Sigma^m$ be $L_\Sigma$ in the ambient $\BR^m$, let $L_\Sigma^{m+k}$ be $L_\Sigma$ in the ambient $\BR^{m+k}$, and let $\Delta_\Sigma^{\oplus k}$ be the componentwise scalar Laplacian on the trivial bundle $\Sigma\times\BR^k$. Since the normal bundle $N^{m+k}C$ for $C$ in $\BR^{m+k}$ splits as
    $N^{m+k}C = N^mC \oplus (C \times \BR^k)$, we have
    \[L_\Sigma^{m+k} = L_\Sigma^m \oplus \Delta_\Sigma^{\oplus k}.\]
    It follows that
    \[\mu_1^{m+k} = \min\{\mu_1^m,0\}.\]
    Since $\mu_1^m \leq 0$ by Lemma \ref{lem: translation} (which gives $-L_\Sigma^m e^\perp = 0$), $\mu_1^{m+k} = \mu_1^m$ implying the conclusion.
\end{proof}

By applying Lemma \ref{lem: inclusion} to the strictly stable Lawson cones in Example \ref{ex: lawsoncones}, we obtain many trivial examples of high codimension strictly stable regular minimal cones with an isolated singularity.

\subsection{The Mellin representation}\label{sec: framework}
Let $C=\mathbf C(\Sigma)\subset M=\mathbf C(Y)$ be a regular minimal cone, as in Section \ref{sec: strictlystable}. Set $E := NC$ and let $F \rightarrow C$ be a Euclidean vector bundle over $C$. Suppose that $\mathcal{D}_C$ is a first-order linear partial differential operator (PDO) with continuous coefficients
\[\mathcal{D}_C: \Gamma(E) \rightarrow \Gamma(F),\]
homogeneous of degree $-1$, i.e.\ $\mathcal D_C(V\circ\delta_\mu)=\mu\,(\mathcal D_CV)\circ\delta_\mu$ for all $\mu>0$, where $\delta_\mu$ denotes the dilations of $M$. Set $E_\Sigma := NC \lvert_\Sigma \rightarrow \Sigma$ and $F_\Sigma := F \lvert_{\Sigma} \rightarrow \Sigma$. We identify $E$ and $F$ with the pullbacks of their restrictions to $\Sigma$ using isometric dilation-invariant bundle identifications, given on $E$ by radial parallel transport. By homogeneity, the coefficients of $\mathcal D_C$ in these identifications are independent of $r$ after factoring out $r^{-1}$ from the tangential part, so $\mathcal D_C$ has the following polar representation for $V(r,\cdot)=r^{-a}w(t,\cdot)$ with $t=\log r$,
\[\mathcal{D}_C V = A \partial_r V(r, \cdot) + r^{-1} \mathcal{D}_\Sigma V(r, \cdot) = r^{-a-1}\big(Aw_t(t,\cdot) + Bw(t,\cdot)\big)\]
for a bundle map $A: E_\Sigma \rightarrow F_\Sigma$ and first-order PDOs $B, \mathcal{D}_\Sigma: \Gamma(E_\Sigma) \rightarrow \Gamma(F_\Sigma)$, all independent of $r$. Explicitly, we have $B = \mathcal{D}_\Sigma - aA$. Following the standard indicial formalism (cf. \cite{Maz91, MV14, LM85}), we define the \emph{indicial family} of $\mathcal D_C$ by
\[
\mathcal D(\lambda):=\lambda A+\mathcal D_\Sigma,\qquad
\mathcal D_C(r^\lambda\tilde v)=r^{\lambda-1}\,\widetilde{\mathcal D(\lambda)v},\qquad \lambda\in\mathbb C,
\]
so that $B=\mathcal D(-a)$ is its value at the critical exponent (here, the tilde represents radial extension to $C$). In terms of $\mathcal{D}_C$, the action $Bv$ on $v \in \Gamma(E_\Sigma)$ is
\[Bv = \mathcal{D}_C(r^{-a}\tilde{v})\lvert_{r = 1}, \qquad \widetilde{Bv} = r^{a+1} \mathcal{D}_C(r^{-a}\tilde{v}).\]
The operator $B$ is called the \emph{critical indicial operator}; it need not be square or
self-adjoint. We will further suppose that $\mathcal{D}_C$ satisfies
\begin{equation}\label{eq: factor}
    Q(V)= \|\mathcal{D}_C V\|_{L^2(C)}^2,\qquad V\in\Gamma_c(C\setminus\{o\};E).
\end{equation}
Hence, $C$ is stable.

\begin{theorem}[Mellin characterization]\label{thm: main}
Let $\mathcal D_C:\Gamma(E)\to\Gamma(F)$ be a first-order differential operator with
continuous coefficients of the form preceding the theorem, homogeneous of degree $-1$, such that
\[
Q(V)=\|\mathcal D_CV\|^2_{L^2(C)}\qquad\text{for all }V\in\Gamma_c(C\setminus\{o\};E).
\]
Set \[\sigma_{\min}(P):=\inf_{\|v\|_{L^2(\Sigma)}=1}\|Pv\|_{L^2(\Sigma)}\] and let $\hat w(\xi)$ be the Fourier transform of $w$ in the Fourier variable $\xi$, where $V = r^{-a}w(t,\cdot)$.
We primarily work over the reals and complexify when taking the Fourier transform. For continuous coefficients, identities involving formal adjoints are understood in the weak sense. Then:
\begin{enumerate}
\setlength{\itemsep}{3pt}
\item[(i)] $A^*A=I$, $A^*B$ is formally self-adjoint, and
\[
Q(V)=\frac1{2\pi}\int_{\mathbb R}\bigl\|\mathcal D(-a+i\xi)\,\hat w(\xi)\bigr\|^2_{L^2(\Sigma)}\,d\xi,
\qquad
\mathcal D(-a+i\xi)^*\mathcal D(-a+i\xi)=B^*B+\xi^2 .
\]
\item[(ii)] $J_\Sigma=B^*B$ and
\[d_0(C)=\inf_{\operatorname{Re}\lambda=-a}\sigma_{\min}\bigl(\mathcal D(\lambda)\bigr)^2
=\sigma_{\min}(B)^2=\min\operatorname{Spec}(J_\Sigma).\]
\item[(iii)] $C$ is strictly stable $\iff\ker B=0\iff$ no nonzero element of
$\ker\mathcal D_C$ is homogeneous of degree $-a$. The critical Jacobi fields are exactly
$r^{-a}v$ with $v\in\ker B$.
\item[(iv)] If $\operatorname{rank}F=\operatorname{rank}E$, then $A$ is fiberwise orthogonal,
$B=A\mathcal{T}$ with $\mathcal{T}:=A^*B$ first-order and formally self-adjoint, $J_\Sigma=\mathcal{T}^2$, and
$r^\lambda v\in\ker\mathcal D_C$ if and only if $\mathcal{T}v=-(\lambda+a)v$.
\end{enumerate}
\end{theorem}
\begin{remark}
    We defer the proofs of Theorems \ref{thm: main} and \ref{thm: excess} and Corollary \ref{cor:applies} to Appendix \ref{app: framework}.
\end{remark}
It is helpful to introduce the following definition.
\begin{definition}\label{def: mellin}
    We say that a regular minimal cone $C:= C(\Sigma) \subset M$ has a \emph{Mellin representation} if its second variation $Q$ satisfies the hypotheses of Theorem \ref{thm: main}. By definition, if $C$ has a Mellin representation, it is stable.
\end{definition}

The Mellin representation framework implied by Theorem \ref{thm: main} is not obscure. For example, it accounts for cones belonging to each of the five classes of fundamental calibrations. Indeed, if $\mathscr{D}$, $D_{\rm{as}}$, and $D_{\rm{cay}}$ are the first order operators governing infinitesimal deformations of complex, associative, and Cayley calibrated submanifolds --- identified by Simons \cite{Sim68}, McLean \cite{Mc98}, as well as L\^e and Van\v{z}ura \cite{LV17} --- then we have (see Section \ref{sec: calibrations} for details):
\[
\begin{array}{c|c|c}
\text{Calibration}&\mathcal{D}_C&\Gamma(F)\\ \hline
\text{Complex}
&\frac{1}{\sqrt2}\mathscr{D}
&\Omega^1(C;NC)\\[2pt]
\text{Special Lagrangian}
&(d+d^\ast)\circ I_{\rm{SL}}
&\Omega^0(C)\oplus\Omega^2(C)\\[2pt]
\text{Associative}
&D_{\rm{as}}
&\Gamma(NC)\\[2pt]
\text{Coassociative}
&d\circ I_{\rm{co}}
&\Omega^3(C)\\[2pt]
\text{Cayley}
&D_{\rm{cay}}
&\Gamma(F_C)
\end{array}
\]
The bundle maps $I_{\rm{SL}}$ and $I_{\rm{co}}$ are the isomorphisms sending normal vectors for special Lagrangian and coassociative submanifolds to their respective identifications as forms,\footnote{In the special Lagrangian case, $I_{\rm{SL}}(V) = (JV)^\flat$, while in the coassociative case $I_{\rm{co}}(V)$ sends $V$ to an anti-self-dual 2-form on $C$.} and $F_C$ is the canonical rank-four subbundle of the 2-forms identified with normal sections of a Cayley submanifold.
The second variation identities recorded in Section \ref{sec: calibrations} show that each of
the above operators satisfies \eqref{eq: factor}. More generally, Theorem~\ref{thm: excess}, stated below, produces an operator $\mathcal D_C$ satisfying \eqref{eq: factor} for \emph{every} regular cone calibrated by a closed, homogeneous calibration, and produces one for \emph{all} stable regular minimal hypercones in $\BR^{n+1}$, where the relevant form is not closed but its defect vanishes (Corollary \ref{cor:applies}(ii)). In addition, it holds for general submanifolds in a possibly curved ambient. 

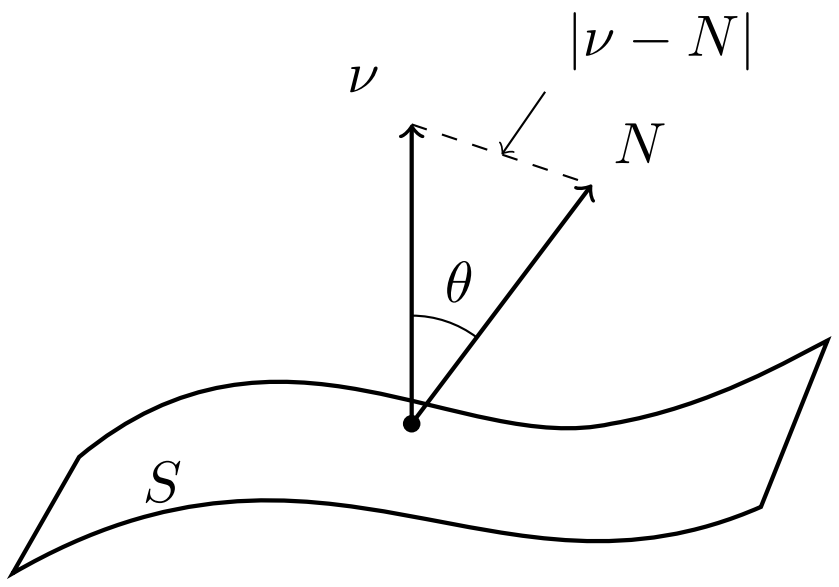
\begin{figure}[htbp]
\centering
\begin{tikzpicture}[thick,scale=1.1]

\draw
(-2,-0.2)
.. controls (-0.8,0.8) and (0.3,-0.2) .. (1.2,0)
.. controls (1.8,0.1) and (2.3,0.4) .. (2.5,0.5)
-- (2.1,-0.5)
.. controls (0.5,-1.2) and (-0.5,0.2) .. (-2.4,-0.9)
-- cycle;

\node at (-1.5,-0.35) {$S$};

\fill (0,0) circle (1.5pt);

\draw[->] (0,0) -- (90:1.8)
    node[above left=2pt] {$\nu$};

\draw[->] (0,0) -- (53:1.8)
    node[above right] {$N$};

\draw[dashed,thin] (90:1.8) -- (53:1.8)
    coordinate[midway] (difference);

\node (difflabel) at (1.5,2.3) {$|\nu-N|$};
\draw[->,thin] (difflabel.south west) -- (difference);

\draw[thin] (53:0.65)
    arc[start angle=53,end angle=90,radius=0.65];
\node at (71.5:0.9) {$\theta$};

\end{tikzpicture}

\[
\operatorname{Area}(S)
=
\underbrace{\int_S\langle N,\nu\rangle\,dA}
_{\text{Flux}}
+
\underbrace{\frac12\int_S|\nu-N|^2\,dA}
_{\text{Excess}}.
\]
\caption{The decomposition
of area into flux and excess. The excess measures
the failure of the unit normal $\nu$ to align with
the unit vector field $N$.}
\label{fig: flux excess}
\end{figure}

Theorem \ref{thm: excess} is, in fact, much broader than a tool for determining whether a given minimal submanifold admits a Mellin representation. It is a general second variation formula underlying each of the known formulae of Simons, McLean, and L\^e--Van\v{z}ura for minimal hypercones and higher codimension calibrated submanifolds which adapts naturally to the conical setting, independent of dimension and codimension. Since it is technical and the proof is independent of our primary applications, we leave it to the appendix. 
\begin{theorem}[Second variation formula]\label{thm: excess}
Let $\mathscr{L}^n \subset (M^m,g)$ be an oriented minimal submanifold of a Riemannian manifold, and let $\varphi$ be a $C^2$
$n$-form defined on a neighborhood $U$ of $\mathscr{L}$ with comass at most $1$ and
$\varphi|_\mathscr{L}=\operatorname{vol}_\mathscr{L}$ (i.e. $\varphi$ is a semicalibration of $\mathscr{L}$ on $U$). On the oriented Grassmannian bundle $\operatorname{Gr}^+_n(U)$, define the calibration excess \[\hat{e}(y,\xi) := 1-\varphi_y(\xi)\ge0,\]
which vanishes at $(x,T_x\mathscr{L})$ for every $x\in \mathscr{L}$. For a compactly supported normal section $V$, let $F_t$ be a compactly supported variation of $\mathscr{L}$ with $\partial_tF_t|_{t=0}=V$, and let $\dot\gamma_x$ be the velocity at $t=0$ of $\gamma_x(t):= (F_t(x),dF_t(T_x\mathscr{L}))$. If $\mathscr{L}$ has boundary, we require that $F_t$ fixes $\partial \mathscr{L}$. Then
\[
Q(V)=\int_\mathscr{L}\Hess\hat{e}\,(\dot\gamma_x,\dot\gamma_x)\,d\operatorname{vol}_\mathscr{L}+\int_\mathscr{L}W(x,\nabla^\perp V(x),V(x))\,d\operatorname{vol}_\mathscr{L}.
\]
Here, $\Hess\hat e$ is the Hessian of $\hat e$ at its zero $(x,T_x\mathscr{L})$, the defect term
\[W(x,\nabla^\perp V(x),V(x)):=\frac{d}{dt}\Big|_{t=0}\,d\varphi_{F_t(x)}\bigl(\partial_tF_t(x),\,dF_t(\xi_x)\bigr),\]
is quadratic in $\nabla^\perp V$ and $V$, vanishing when $d\varphi=0$, and $\xi_x$ is the unit $n$-vector of $T_x\mathscr{L}$. If $\mathscr{L}=C$ is a regular minimal cone in a metric cone $M=\mathbf C(Y)$ and $\varphi$ is
closed and homogeneous (i.e.\ $\delta_\mu^*\varphi=\mu^n\varphi$), then $C$ has a Mellin representation \[\mathcal{D}_C:=(\Hess\hat e)^{1/2}\circ\dot\gamma: \Gamma(NC) \rightarrow \Gamma(\gamma^*T\operatorname{Gr}_n^+(M)),\]  
where $\mathcal{D}_C$ has continuous coefficients.
\end{theorem}
\begin{remark}
The closedness assumption in Theorem~\ref{thm: excess} for the conical setting
can be relaxed. The proof of the homogeneity of
$\mathcal D_C$ uses only the homogeneity of $\varphi$,
and not its closedness. Thus, if $C$ is semi-calibrated
by a homogeneous form $\varphi$ for which
\[
    \int_C W(x,\nabla^\perp V,V)=0
\]
for every compactly supported normal section $V$,
then $C$ admits a Mellin representation. More generally,
the same conclusion holds whenever the combined
excess--defect quadratic form
\[
    (Z,P)\longmapsto
    \Hess\hat e\big((Z,P),(Z,P)\big)+W(x,P,Z)
\]
is pointwise nonnegative, or agrees with a pointwise
nonnegative homogeneous quadratic form upon integration.
In this case, the first-order operator is obtained by
taking the square root of the associated nonnegative
self-adjoint endomorphism, as in the proof of
the theorem.
The ground state representation for stable regular
minimal hypercones in Corollary~\ref{cor:applies}(ii) below satisfies the first condition. 
\end{remark}
We illustrate Theorem~\ref{thm: excess} in the simplest case: a surface in \(\mathbb{R}^3\).
Let \(N\) be a unit vector field on an open set \(U\subset\mathbb{R}^3\), and let
\(\varphi=\iota_N\vol\). For an oriented surface \(S\subset U\) with unit normal \(\nu\), we have
\[
    \varphi|_S=\langle N,\nu\rangle\,dA \qquad \Longrightarrow \qquad
    \int_S\varphi=\int_S\langle N,\nu\rangle\,dA
\]
is the flux of \(N\) through \(S\). Since \(|N|=1\), we have \(\langle N,\nu\rangle\leq1\) with
equality if and only if \(\nu=N\). In other words, \(\varphi\) has comass one, the flux
bounds the area from below, and the two are equal precisely on surfaces semi-calibrated by
\(\varphi\); namely, those surfaces whose normal is \(N\). The excess of a plane with unit normal
\(\nu\) is $\hat e=1-\langle N,\nu\rangle=\tfrac12|\nu-N|^2$ (see Figure \ref{fig: flux excess}).

This suggests a helpful heuristic: the area is equal to the flux plus an excess, and the \emph{defect} records the second-order change in the flux. The observation is made explicit in the proof of the theorem via \eqref{eq: excess-identity}. In the general setting of Theorem \ref{thm: excess}, the two terms on the right-hand side of the expression for $Q$ can be understood as follows.
\begin{enumerate}
\setlength{\itemsep}{3pt}
\item[(a)] \emph{The excess term.} The tangent planes of \(\mathscr{L}\) are zeros of \(\hat e\). Deforming
\(\mathscr{L}\) by \(V\) moves them off this zero set, and $\Hess\hat e\,(\dot\gamma_x,\dot\gamma_x)$
measures the second-order growth of the excess under this
deformation. This quantity is pointwise nonnegative and
vanishes if the deformation preserves the calibrated
tangent planes to first order. For the fundamental
calibrations, the converse also holds
(Example~\ref{ex: complexpointwise} and
Remark~\ref{rmk: constant-general}). 
\item[(b)] \emph{The defect term.} The integral of \(W\) is the second-order change in the flux integral
\[\int F_t^*\varphi,\] and measures how far \(\varphi\) is from being closed. When \(\varphi\) is a calibration, we have \(d\varphi=0\), the flux is constant, and \(W\equiv0\).
\end{enumerate}
We note that, while the quadratic form $Q$ is independent
of $\varphi$, its decomposition into excess and defect
terms is not. An appropriate choice of $\varphi$ may
therefore simplify the second variation formula and be used to establish stability. In the
calibrated case, the second variation is given entirely
by the excess term (Corollary \ref{cor:applies}(i)).
The same holds for a stable hypercone upon choosing
the form associated with its ground-state foliation,
despite this form not being closed
(Corollary \ref{cor:applies}(ii)). Similar observations
have been made by other authors (see, e.g.,
\cite[Remark 2.3]{LV17} and \cite[Theorem 3.4]{PR24}).
However, to our knowledge the decomposition of the second variation of area has not
been established in this generality.

In Corollary \ref{cor:applies}, $\gamma_+$ corresponds to that in \eqref{eq: gamma_pm}, and $\phi_1$ is the positive $L^2$-normalized eigenfunction corresponding to the least eigenvalue $\mu_1$ of $-L_\Sigma$. The link in part (ii) is connected by Frankel's theorem \cite{Fra66}.
\begin{corollary}\label{cor:applies}
The following have Mellin representations as in Theorem \ref{thm: main}:
\begin{enumerate}
\setlength{\itemsep}{3pt}
\item[(i)] Every regular cone $C\subset M=C(Y)$
calibrated by a parallel calibration $\varphi$. In this case, the operator $\mathcal D_C$ is given by
\[
    \mathcal D_C V(x)
    =H_{T_xC}^{1/2}(\nabla^\perp V(x)),
\]
where $H_\xi$ is the endomorphism associated with
the vertical Hessian of $\hat e$ at $\xi$.
If for each $x\in C$, the stabilizer
\[
    \operatorname{Aut}(\varphi_x)
    :=\{g\in O(T_xM):g^*\varphi_x=\varphi_x\}
\]
acts transitively on the $\varphi_x$-calibrated planes,
then the coefficients of $\mathcal D_C$ are smooth.

\item[(ii)] Every stable regular minimal hypercone $C^n\subset\BR^{n+1}$, $n\geq2$.
In fact, a regular minimal hypercone is
stable if and only if it admits a homogeneous
semicalibration with vanishing defect.
In this case, $\varphi=\iota_N\vol$ for $N$ the unit
normal field of the foliation generated by the
positive Jacobi field $u_+\nu$, where $\nu$ is the
outward unit normal to $C$ and
$u_+=r^{\gamma_+}\phi_1$.
Moreover, $d\varphi$ and
$\nabla d\varphi$ vanish along the regular part of $C$.
In this setting, the operator $\mathcal D_C$ is the
ground state transform given explicitly by
\[
    \mathcal D_C(f\nu)=u_+\nabla(f/u_+)
    =\nabla f-f\Big(\frac{\gamma_+}{r}\,\partial_r
    +r^{-1}\nabla_\Sigma\log\phi_1\Big).
\]
The critical indicial operator is
\(Bv=-\sqrt{d_0(C)}\,v\,\partial_r
+\phi_1\nabla_\Sigma(v/\phi_1)\).
\end{enumerate}
\end{corollary}
\begin{remark}
    Theorem \ref{thm: excess} recovers the second variation formulas for calibrated submanifolds found in \cite{Sim68, Mc98, LV17} in the smooth setting, while Corollary \ref{cor:applies}(i) justifies the claim that Theorem \ref{thm: main} applies to the five fundamental calibrations in the conical setting since they are homogeneous. To assist with intuition, we have included an example in Appendix \ref{app: simons} showing how to compute $\mathcal{D}_C$ in the complex calibrated setting, re-deriving the Simons second variation formula within our framework.
\end{remark}
\begin{remark}[The conical Dirichlet problem]
The usefulness of the Mellin representation
is not limited to the characterization of strict
stability. Indeed, if $d_0(C)>0$, then the second
variation formula, together with the homogeneity of
the zeroth-order term in the Jacobi operator, gives
\[
    Q(V)\geq c\int_C
    \big(|\nabla^\perp V|^2+r^{-2}|V|^2\big)
\]
for some $c>0$ depending only on the geometry of the link and dimension. By the Lax--Milgram
theorem, we obtain solvability of the linear Dirichlet
problem on the truncated cone in the natural weighted
energy space. The same argument applies on the whole cone. This can be seen by completing $\Gamma_c(NC)$ in the norm given by the square root of the integral on the right to obtain a Hilbert space on which the polarized form is bounded and coercive. Thus, each element of its dual gives a unique weak solution in this space. Moreover, the identity $J_\Sigma=B^*B$
allows us to express the indicial roots of the Jacobi
operator in terms of the singular values of $B$. Thus, both the coercivity
estimate and the spectral information appearing in the
weighted linear theory of Caffarelli--Hardt--Simon
\cite{CHS84} (see also \cite{Sm93}) can be obtained by studying $B$.

We emphasize that, in the calibrated setting, although
$\mathcal D_C$ arises from the calibration, the
coercivity estimate holds for arbitrary normal
variations. Therefore, the spectral characterizations
obtained in this work are applicable to the general
conical Dirichlet problem for the minimal surface
system, rather than only to perturbation problems
within the corresponding calibrated class (compare with \cite{DG26}). In
particular, they provide a means of verifying the
strict stability hypothesis in perturbative
constructions of minimal submanifolds with prescribed
conical singularities 
(e.g. \cite{Sm89, Sm93, Dim25}).
\end{remark}

Let us return to the topic of strict stability of calibrated cones, which will be the focus of much of the rest of this paper. If \(C\) is calibrated by a closed form \(\varphi\) with \(\delta_\mu^*\varphi=\mu^n\varphi\), then Theorem~\ref{thm: excess} places all of \(Q\) in the excess term, and Theorem~\ref{thm: main} shows that \(C\) is strictly stable if and only if \(\ker B = \{0\}\). We now describe what \(B\) measures geometrically. The answer comes from the link, which is where non-closed forms enter. 

Since any homogeneous $n$-form $\varphi$ takes the form
\[
    \varphi=r^{n-1}dr\wedge\alpha+r^n\beta,
\]
where $\alpha$ and $\beta$ are forms on $Y$,
if $\varphi$ is closed we have
\[
    0=d\varphi
    =r^{n-1}dr\wedge(n\beta-d\alpha)+r^nd\beta
\]
implying $d\alpha=n\beta$. At $r=1$, for every unit
simple $(n-1)$-vector $\zeta$ tangent to $Y$ we have
\[
    \alpha(\zeta)=\varphi(\partial_r\wedge\zeta)\leq1,
\]
with equality on the oriented tangent planes of $\Sigma$.
Thus, $\Sigma$ is a minimal submanifold of $Y$
semi-calibrated by $\alpha$, which is not
closed unless $\beta=0$. A non-closed $\alpha$ occurs, for example, with special Legendrian submanifolds of
$\BS^{2n-1}$, pseudoholomorphic curves in the nearly
K\"ahler $\BS^6$, and associative submanifolds of the
nearly parallel $G_2$-manifold $\BS^7$.

Let $E_\alpha(v)$ and $W_\alpha(v)$ denote the
excess and defect terms, respectively, in the
second variation formula of Theorem~\ref{thm: excess}
applied to $\Sigma\subset Y$, so that
\[
    Q_\Sigma(v)=E_\alpha(v)+W_\alpha(v).
\]
From above, we may apply Theorem~\ref{thm: excess} to
$\Sigma\subset Y$ with the form $\alpha$. Let $v$ be
a normal section of $\Sigma$ and consider the conical
variation generated by $V=rv$. Since the tangent planes
of the varied cone contain $\partial_r$, we have
\[
    \hat e_\varphi(\partial_r\wedge\zeta)
    =\hat e_\alpha(\zeta)
\]
along the corresponding variations at $r=1$. Let $\zeta_t$ denote the oriented unit tangent
$(n-1)$-vector along the variation of $\Sigma$
generated by $v$. The corresponding conical
variation has initial velocity $V=rv$ and oriented
unit tangent $n$-vector $\partial_r\wedge\zeta_t$
at $r=1$. Differentiating twice at $t=0$ and using the fact
that the differentials of both excess functions
vanish at the initial tangent planes, we obtain
\[
    \left.\Hess\hat e_\varphi
    (\dot\gamma_C,\dot\gamma_C)\right|_{r=1}
    =\Hess\hat e_\alpha
    (\dot\gamma_\Sigma,\dot\gamma_\Sigma),
\]
where $\gamma_C$ and $\gamma_\Sigma$ are the
corresponding curves in the oriented Grassmannian
bundles of $M$ and $Y$, respectively. Moreover, since $\varphi$ is closed,
the construction of $\mathcal D_C$ in
Theorem~\ref{thm: excess} gives
\[
    E_\alpha(v)
    =\int_\Sigma
    \left|\mathcal D_C(rv)\big|_{r=1}\right|^2
    =\|\mathcal D(1)v\|_{L^2(\Sigma)}^2.
\]
Recalling that $\mathcal D(\lambda)=B+(\lambda+a)A$
and that $1+a=n/2$, we deduce
\[
    \mathcal D(1)=B+\tfrac n2 A.
\]
Expanding the square and using $A^*A=I$, we obtain
\[
    E_\alpha(v)
    =\|Bv\|_{L^2(\Sigma)}^2+n\langle\mathcal Tv,v\rangle_{L^2(\Sigma)}
    +\frac{n^2}{4}\|v\|_{L^2(\Sigma)}^2, \quad \mathcal T=A^*B.
\]

On the other hand, by Theorem~\ref{thm: main}(ii) we have
\[
    B^*B=J_\Sigma
    =\mathcal J_{\Sigma\subset Y}+\frac{n^2}{4}.
\]
Since
\[
    \langle\mathcal J_{\Sigma\subset Y}v,v\rangle_{L^2(\Sigma)}
    =E_\alpha(v)+W_\alpha(v),
\]
it follows that
\[
    W_\alpha(v)
    =-n\left\langle
    \left(\mathcal T+\frac n2\right)v,v
    \right\rangle_{L^2(\Sigma)}.
\]
We therefore have
\[
    E_\alpha(v)+W_\alpha(v)
    +\frac{n^2}{4}\|v\|_{L^2(\Sigma)}^2=\|Bv\|_{L^2(\Sigma)}^2.
\]
That is, the addition of the dimensional constant
$n^2/4$ to the excess--defect decomposition on the
link completes the square to give the critical indicial
operator. The origin of this constant is simple:
the excess of the link is measured at the weight
$\lambda=1$, while strict stability is measured at
the critical weight $\lambda=-a$, and these weights
differ by $1+a=n/2$. In the equal-rank case, the
above identity reduces to
$J_\Sigma=\mathcal T^2$. This can be seen in the associative and Cayley cases, for instance.

The preceding discussion gives a geometric
interpretation of the stability constant:
\[
    d_0(C)=\sigma_{\min}(B)^2
    =\inf_{\|v\|_{L^2(\Sigma)}=1}
    \big(E_\alpha(v)+W_\alpha(v)\big)
    +\frac{n^2}{4}.
\]
Although the cone is calibrated, its link is
typically unstable in $Y$, and this instability
is accounted for by the defect. A simple example comes from considering constant ambient vectors. Suppose that $M=\BR^m$ and $\varphi$ has constant
coefficients. Let $e$ be a constant vector and
$e^\perp$ its normal projection. Since translations
preserve $\varphi$, we have
$\mathcal D(0)e^\perp=0$ so that
\[
    Be^\perp=-aAe^\perp,\qquad
    \mathcal Te^\perp=-ae^\perp.
\]
Hence,
\[
    E_\alpha(e^\perp)=\|e^\perp\|^2,\qquad
    W_\alpha(e^\perp)=-n\|e^\perp\|^2,
\]
which recovers the classical identity
\[
    Q_\Sigma(e^\perp)=-(n-1)\|e^\perp\|^2.
\]
Since $E_\alpha\geq0$, a lower bound of the form
$W_\alpha(v)\geq-\kappa\|v\|^2$ gives
$d_0(C)\geq n^2/4-\kappa$. However, the translation
fields force $\kappa\geq n$, so such an estimate
alone cannot establish strict stability when
$n\leq4$. In general, one must account for both
the excess and the defect, which is precisely the role of the critical indicial operator.
In Section \ref{sec: calibrated}, we compute $J_\Sigma$ (or
$\mathcal T^2$ in the equal-rank case) for each of
the five fundamental calibrations and characterize
strict stability in terms of its kernel.

\section{The fundamental calibrations}
\label{sec: calibrations}

Recall that a \emph{calibration} on a Riemannian
manifold $(M,g)$ is a closed differential form
$\varphi$ of comass at most one. An oriented
$n$-dimensional submanifold $ \mathscr{L} \subset M$ is said
to be \emph{calibrated} by an $n$-form $\varphi$ if
\[
    \left.\varphi\right|_{\mathscr{L}}=d\operatorname{vol}_{\mathscr{L}}.
\]
An important property of calibrated submanifolds is that they are locally
area-minimizing and, hence, stable. Below, we recall the five fundamental calibrations
identified by Harvey and Lawson in their pioneering
work \cite{HL82} --- complex, special Lagrangian,
associative, coassociative, and Cayley --- and record
the geometric structures and second variation
identities used in this work.

\subsection{Complex}
 We say that $M \subset \mathbb{C}^m$ is an $n$-dimensional \emph{complex submanifold} (real dimension $2n$), with or without boundary, if $T_p M$ is an $n$-dimensional complex vector subspace of $\mathbb{C}^m$ for each $p \in M$. Using the identification $\mathbb{C}^m \simeq \mathbb{R}^m + i \, \mathbb{R}^m$, it is common to identify $\mathbb{C}^m$ with $\mathbb{R}^{2m}$ in the coordinates \[z := (z^1,\ldots, z^m) = (x^1, \ldots, x^m, y^1, \ldots, y^m), \text{ } z^k := x^k + i \, y^k.\] Let $\omega$ be the standard K\"ahler form on $\C^m$
 \begin{equation}
    \omega(z) := \frac{i}{2} \sum_{j = 1}^m dz^j \wedge d \overline{z}^j =\sum_{j = 1}^m dx^j \wedge dy^j.\label{symplectic}
\end{equation}
Then
\[\vph_{\BC}(z) :=  \om^n(z)/n! := \frac{1}{n!}\underbrace{\om(z) \wedge \cdots \wedge \om(z)}_{n \text{ times}}\]
is a closed real $2n$-form. By Wirtinger's inequality \cite[Section 1.8.2]{Fed69}, $\vph_{\BC}$ is a calibration and $M$ is calibrated by $\vph_\BC$ whenever $M$ is an $n$-dimensional complex submanifold of $\BC^m$. An important case for this work is the zero set $Z(f)$ of a holomorphic function $f: \Om \subset \BC^{n+1} \rightarrow \BC$ having no critical points in $Z(f)$.

\begin{example}[Fermat Cones]\label{ex: Fermat}
For integers \(n,d\geq 1\), set
\[
f_{n,d}(z) := z_1^d+\cdots+z_{n+1}^d,
\qquad
C_F^{n,d} := Z(f_{n,d})\subset\mathbb C^{n+1}.
\]
Since \(f_{n,d}\) is homogeneous of degree \(d\), the \emph{Fermat cones} \(C_F^{n,d}\) are affine cones over the \emph{Fermat hypersurfaces}
\[
X_{n,d}=\{[z]\in\mathbb{CP}^{n}:f_{n,d}(z)=0\}.
\]
For \(d=1\), \(C_F^{n,1}\) is a complex hyperplane, and for \(d\geq 2\) the partials $\partial_{z_j}f_{n,d}$ vanish simultaneously only
at the origin (i.e. the vertex). Hence, \(X_{n,d}\) is smooth and \(C_F^{n,d}\) is a regular cone, singular at the origin precisely when $d\geq2$. The cone $C_F^{2,2} \subset \BC^3$ is called the \emph{complex quadric Fermat cone} in $\BC^3$. The Fermat cones will be a source of inspiration throughout this article, especially for finding non-strictly stable singular examples.
\end{example}

For a (real) normal section $V \in \Gamma(NC)$, define
\begin{equation}\label{eq:SimonsD}
(\mathscr{D} V)(Y)=\nabla_{JY}^\perp V-J\nabla_Y^\perp V,
\qquad Y \in \Gamma(TC).
\end{equation}
This is a real vector-bundle-valued 1-form, and its squared norm is the sum of the squared norms over a $J$-adapted real orthonormal frame. The equation $\mathscr{D} V=0$ says that $V$
is a holomorphic section of the complex normal bundle (see Section \ref{sec: Dol}). Equivalently, its
normal $(0,1)$-derivative vanishes. In \cite[\S3.5, proof of Theorem 3.5.1, eq.~($\ast$)]{Sim68}, Simons proves that for $V \in \Gamma_c(NC)$
\begin{equation}\label{eq: SimonsQ}
Q(V)=\frac12\|\mathscr{D}V\|_{L^2(C)}^2,
\qquad -L=\frac12\mathscr{D}^*\mathscr{D}.
\end{equation}
The second equality is the local differential operator identity obtained by
polarizing the first and integrating by parts (e.g. see the beginning of Section \ref{sec: complex}).

\subsection{Special Lagrangian}
Again, we identify $\BC^n \simeq \BR^{2n}$ and let $\om$ be the K\"ahler form \eqref{symplectic}. A real $n$-dimensional submanifold $M \subset \BC^n$ is called a \emph{Lagrangian submanifold} if $\om \lvert_M = 0$. Let
\[d\bz := dz^1 \w \cdots \w dz^n = \Re(d\bz)+i\Im(d\bz)\]
be a holomorphic $n$-form on $\BC^n$. A Lagrangian submanifold $M \subset \BC^n$ is called \emph{special Lagrangian} if, in addition, $\Im(e^{-i\vartheta}d \bz)\big|_M = 0$. In this case, $\vph_{\rm{SL}}(z) = \Re(e^{-i\vartheta}d \bz)$ (as a real $n$-form) is a calibration, and $M$ is calibrated by $\vph_{\rm SL}$ whenever $M$ is a special Lagrangian submanifold in $\BC^n$. The number $\vartheta$ is called the \emph{Lagrangian phase}.

Recall that the standard contact form on $\BS^{2n-1}$
is given by
\[
\gamma_\sigma(Y):=\omega(\sigma,Y)
=\langle J\sigma,Y\rangle,
\qquad Y\in T_\sigma\BS^{2n-1}.
\]
An $(n-1)$-dimensional submanifold
$\Sigma\subset\BS^{2n-1}$ is called \emph{Legendrian} if
$\gamma|_\Sigma=0$. A regular cone
$C^n\subset\mathbb C^n$ is Lagrangian if and only
if its link $\Sigma$ is Legendrian. In particular,
the link of a regular special Lagrangian cone is
minimal Legendrian
(see \cite[\S2.3]{HP06}).
\begin{example}\label{ex: sLag}
    We record a few examples relevant to this work.
    \begin{itemize}
        \setlength{\itemsep}{3pt}
        \item[(1)] The Harvey--Lawson $\BT^{n-1}$ cones in $\BC^n$ \cite[\S III.3.A, Theorem 3.1]{HL82}, we denote by $C_{\rm{HL}}^n$, whose links are the flat tori $\BT^{n-1} \subset \mathbb{S}^{2n-1}$.
        \item[(2)] Ohnita's 4D cone in $\BC^4$, represented by $C_{\rm{Oh}}^4$, with link $SU(2)/\mathbb{Z}_3 \subset \mathbb{S}^{7}$ \cite[\S3, eqs.~(3.3)--(3.4)]{Ohn07}.
        \item[(3)] The graphical 5D special Lagrangian cone in $\BC^5$ with an isolated singularity, recently discovered by Bhattacharya, Orriols, and Skorobogatova \cite{BOS26}. We will write $C_{\rm{BOS}}^5$.
    \end{itemize}
\end{example}

For a smooth manifold $M$, we denote by
$\Lambda^k(T^*M)$ the $k$-th exterior power of
the cotangent bundle and by
$\Omega^k(M):=\Gamma(\Lambda^k(T^*M))$
the space of smooth differential $k$-forms on $M$. The Lagrangian condition $\omega \lvert_M = 0$ shows that the standard complex structure $J$ induces a linear isomorphism $\Gamma(TM) \rightarrow \Gamma(NM)$. That is, a general normal vector field $V \in \Gamma(NM)$ of a Lagrangian submanifold $M$ takes the form $V = JX$ for some $X \in \Gamma(TM)$. We can identify $\Gamma(NM)$ with $\Omega^1(M)$ via the induced metric isomorphism $I_{\rm SL}: \Gamma(NM) \rightarrow \Omega^1(M)$ given by interior multiplication: \[I_{\rm{SL}}(V)(\cdot) := \iota_V \omega(\cdot) = \omega(JX, \cdot) = -\langle X, \cdot\rangle.\]
Explicitly, we have $I_{\rm{SL}}(V)= (JV)^\flat$ where $(JV)^\flat$ is the metric dual $1$-form of $JV=-X$ on $M$. Given $V \in\Gamma(NM)$, we will denote the resultant 1-form $(JV)^\flat$ by $\alpha_V$. For a special Lagrangian cone $M=C$, we write $\Delta_C=dd^*+d^*d$ on forms. Under the isometry $I_{\rm SL}$, McLean proved the second variation identities \cite[Theorem 3.13 \& Corollary 3.14]{Mc98} (see also \cite{Oh90})
\begin{equation}\label{eq: McLeanSL}
    Q(V) = \|d\alpha_V\|_{L^2(C)}^2 + \|d^\ast \alpha_V\|_{L^2(C)}^2, \qquad I_{\rm{SL}}(-LV) = \Delta_C \alpha_V.
\end{equation}

\subsection{Associative and coassociative} \label{sec: as-co}
Identify $\BR^7\simeq\BR\oplus\BC^3$,
let $x$ represent the coordinate on $\BR$, let $\omega$
be the standard K\"ahler form on $\BC^3$, and let
$d\mathbf{z} := dz^1\wedge dz^2\wedge dz^3$. The associative
calibration on $\BR^7$ is the closed $3$-form
\[
\varphi_{\rm{as}}:=dx\wedge\omega+\Re(d\mathbf{z}).
\]
The coassociative calibration is the closed $4$-form
\[
\varphi_{\rm{co}}:=*\varphi_{\rm{as}}
=\frac12\omega^2-dx\wedge\Im(d\mathbf{z}),
\]
where $*$ is the Euclidean Hodge star on $\BR^7$.
A real $3$-dimensional submanifold $M\subset\BR^7$
is called \emph{associative} if it is calibrated by
$\varphi_{\rm{as}}$, while a real $4$-dimensional
submanifold $M\subset\BR^7$ is called \emph{coassociative}
if it is calibrated by $\varphi_{\rm{co}}$.
Equivalently, up to a choice of orientation, a
$4$-dimensional submanifold $M\subset\BR^7$ is
coassociative if $\varphi_{\rm{as}}|_M=0$. The exceptional Lie group $G_2$ is the subgroup of
$SO(7)$ preserving the associative $3$-form $\varphi_{\rm{as}}$. See \cite[\S IV]{HL82} for an introduction to the associative and coassociative calibrated geometries.

The standard $G_2$-structure on $\BR^7$ determines
a cross product on $\BR^7$ given by
\[
\langle X\times Y,Z\rangle
:=\varphi_{\rm{as}}(X,Y,Z),
\qquad X,Y,Z\in\BR^7.
\]
A $3$-dimensional submanifold
$M\subset\BR^7$ is associative, up to a choice
of orientation, if and only if $T_pM$ is closed
under the cross product for each $p\in M$.
If $X\in T_pM$ and $V\in N_pM$, then
$X\times V\in N_pM$. At $\sigma\in\BS^6$, the cross product determines
an almost complex structure on $\BS^6$ given by \cite{Bry82} (see also \cite[\S2]{DVV90})
\[
J_\sigma X:=\sigma\times X,
\qquad X\in T_\sigma\BS^6
.\]
Together with the standard metric on $\BS^6$,
$J$ induces the nearly K\"ahler structure
on $\BS^6$. A $2$-dimensional submanifold
$\Sigma\subset\BS^6$ is called \emph{pseudoholomorphic}
if $J_\sigma(T_\sigma\Sigma)=T_\sigma\Sigma$
for each $\sigma\in\Sigma$, while a
$3$-dimensional submanifold $\Sigma\subset\BS^6$
is called \emph{Lagrangian} if $J_\sigma(T_\sigma\Sigma)
=N_\sigma^{\BS^6}\Sigma$.
A regular cone $C^3\subset\BR^7$ is associative
if and only if its link is pseudoholomorphic \cite[Lemma 2.12]{Lo11}.
Similarly, a regular cone $C^4\subset\BR^7$ is
coassociative if and only if its link is
Lagrangian in $\BS^6$ (cf.\ \cite{Lo12}).

Observe that, under the identification
$\BR^7\simeq\BR\oplus\BC^3$, a special Lagrangian
submanifold of $\{0\}\times\BC^3$ with phase zero
is associative, while a complex surface in
$\{0\}\times\BC^3$ is coassociative. Thus, many
examples of associative and coassociative cones
can be obtained from the preceding two classes
of calibrations.

\begin{example}
In this work, we will emphasize the following associative and coassociative examples.
\begin{enumerate}
 \setlength{\itemsep}{3pt}
    \item The Harvey--Lawson cone $C_{\rm{HL}}^3$
    from Example~\ref{ex: sLag}(1), regarded as an associative
    cone in $\BR\oplus\BC^3$.

    \item The Lawson--Osserman cone
    $C_{\rm{LO}}\subset\BR^7$ \cite{LO77}, which is a
    $4$-dimensional graphical coassociative cone
    with an isolated singularity at the origin.

    \item The complex quadric Fermat cone
    $C_F^{2,2}$ from Example~\ref{ex: Fermat},
    regarded as a coassociative cone in
    $\BR\oplus\BC^3$.

    \item The homogeneous coassociative cones
    with links diffeomorphic to $SO(3)/S_3$
    and $SO(3)/A_4$ appearing in the classification
    of Mashimo
    \cite[Theorem 4.4]{Ma85}.
\end{enumerate}
\end{example}

For a normal section $V\in\Gamma(NC)$ of an
associative cone $C^3\subset\BR^7$, define the
first-order operator
\[
D_{\rm{as}}:\Gamma(NC)\longrightarrow\Gamma(NC),
\qquad
D_{\rm{as}}V
:=\sum_{j=1}^3 e_j\times\nabla^\perp_{e_j}V,
\]
where $\{e_j\}_{j=1}^3$ is a local orthonormal
tangent frame for $C$. This is the Dirac-type
operator governing infinitesimal associative
deformations introduced by McLean \cite[\S5]{Mc98}.
For $V\in\Gamma_c(NC)$,
the associative second variation identity \cite[Theorem 3.9 \&
Remark 4.6]{LV17} gives
\begin{equation}\label{eq: ASvariation}
Q(V)=\|D_{\rm{as}}V\|_{L^2(C)}^2,
\qquad
-L=D_{\rm{as}}^\ast D_{\rm{as}}.
\end{equation}
As in the complex case, the second equality
is the local differential operator identity
obtained by polarizing the first and integrating
by parts.

In the coassociative case, we can identify normal
sections with differential $2$-forms on $C$.
For the purposes of this work, we equip a
coassociative cone $C^4\subset\BR^7$ with the
orientation opposite to its calibrated
orientation. With this convention, interior
multiplication by $\varphi_{\rm{as}}$ induces
the vector bundle isomorphism
\[
I_{\rm{co}}:\Gamma(NC)\longrightarrow\Omega^2_-(C),
\qquad
I_{\rm{co}}(V):=
(\iota_V\varphi_{\rm{as}})|_C=:\alpha_V,
\]
where
\[
\Omega^2_-(C):=
\{\alpha\in\Omega^2(C):*_C\alpha=-\alpha\}
\]
is the space of smooth \emph{anti-self-dual} $2$-forms on $C$. Unlike the isomorphism $I_{\rm{SL}}$ in the
special Lagrangian case, $I_{\rm{co}}$ is not
an isometry. This is because $|\alpha_V|^2=2|V|^2$.
Under this identification, McLean proved the
coassociative second variation identities \cite[Theorem 4.9 \& Corollary 4.10]{Mc98}
\begin{equation}\label{eq: COvariation}
Q(V)=\|d\alpha_V\|_{L^2(C)}^2,
\qquad
I_{\rm{co}}(-LV)=\Delta_C\alpha_V.
\end{equation}

\subsection{Cayley.}\label{sec: cayley}
Let $\omega$ be the standard K\"ahler form on
$\BC^4 \simeq \BR^8$ and let $d\mathbf{z}:=dz^1\wedge\cdots\wedge dz^4$.
The \emph{Cayley calibration} on $\BR^8$ is the closed
$4$-form
\[
\varphi_{\rm{cay}}:=\frac12\omega^2+\Re(d\mathbf{z}).
\]
A real $4$-dimensional submanifold $M\subset\BR^8$
is called \emph{Cayley} if it is calibrated by
$\varphi_{\rm{cay}}$. The subgroup of $SO(8)$
preserving $\varphi_{\rm{cay}}$ is $\operatorname{Spin}(7)$
(see \cite[\S IV.1, Proposition 1.36 \& proof of Theorem 1.38]{HL82}). Alternatively, using
$\BR^8\simeq\BR\oplus\BR^7$ we can write
\[
\varphi_{\rm{cay}}
=dx\wedge\varphi_{\rm{as}}+\varphi_{\rm{co}}
\]
after choosing compatible coordinates. This is because $\operatorname{Spin}(7)$ preserves the form and acts transitively on $\BS^7$. An element of the stabilizer of the form fixing the first coordinate vector preserves $\varphi_{\rm as}$ on its orthogonal complement and hence belongs to $G_2\subset\operatorname{Spin}(7)$ \cite[\S IV.1]{HL82}.
As a consequence, every coassociative submanifold
of $\{0\}\times\BR^7$ is Cayley, and the product
of an associative submanifold of $\BR^7$ with
$\BR$ is Cayley. Moreover, complex surfaces in
$\BC^4$ and special Lagrangian submanifolds of
$\BC^4$ with phase zero are Cayley.

At $\sigma\in\BS^7$, the restriction of
$\iota_\sigma\varphi_{\rm{cay}}$ to
$T_\sigma\BS^7$ defines the standard nearly parallel $G_2$-structure on $\BS^7$:
\[
\varphi_\sigma:=
(\iota_\sigma\varphi_{\rm{cay}})|_{T_\sigma\BS^7}.
\]
We will denote the
corresponding cross product by $\times_\sigma$.
Explicitly,
\[
\langle X\times_\sigma Y,Z\rangle
:=\varphi_\sigma(X,Y,Z),
\qquad X,Y,Z\in T_\sigma\BS^7.
\]
A regular cone $C^4\subset\BR^8$ is Cayley
if and only if its link $\Sigma\subset\BS^7$
is associative with respect to this nearly
parallel $G_2$-structure
(see \cite[\S4.1.1]{Moore}).

\begin{example}
The primary Cayley cones we will study are as follows.
\begin{enumerate}
 \setlength{\itemsep}{3pt}
    \item The complex surface cones in $\BC^4$
    considered in Section \ref{sec: complex}, including the
    affine cone over the twisted cubic.

    \item The $4$-dimensional special Lagrangian
    cones from Example~\ref{ex: sLag}, regarded as Cayley
    cones in $\BR^8$.
\end{enumerate}
\end{example}

In order to describe the first-order operator
governing infinitesimal Cayley deformations,
let $\Lambda^2(\BR^8)^*$ denote the space of
alternating bilinear forms on $\BR^8$.
The \emph{$\operatorname{Spin}(7)$-structure on $\BR^8$}
induces the orthogonal decomposition 
\[
\Lambda^2(\BR^8)^*
=\Lambda^2_7\oplus\Lambda^2_{21},
\]
where
\begin{align*}
\Lambda^2_7 :=\{\eta:*(\varphi_{\rm{cay}}\wedge\eta)=3\eta\}, \qquad
\Lambda^2_{21} :=\{\eta:*(\varphi_{\rm{cay}}\wedge\eta)=-\eta\}.
\end{align*}
The subscripts denote the dimensions of the
respective subspaces. We write $P_7$ for the
orthogonal projection onto $\Lambda^2_7$,
which is given explicitly by
\[
P_7(\eta)
=\frac14\bigl(\eta+*(\varphi_{\rm{cay}}\wedge\eta)\bigr).
\]

Suppose now that $C^4\subset\BR^8$ is a Cayley
cone. Using the Euclidean metric, we regard
$\Lambda^2(T_p^*C)$ as a subspace of
$\Lambda^2(\BR^8)^*$ by extending its elements
to vanish in the normal directions.
For each $p\in C$, define
\[
(F_C)_p:=
\bigl(P_7(\Lambda^2(T_p^*C))\bigr)^\perp
\cap\Lambda^2_7.
\]
Since $P_7(\Lambda^2(T_p^*C))$ has dimension three,
$F_C$ is a real vector bundle of rank four
over $C$ and we have the orthogonal decomposition
\[
\Lambda^2_7|_C
=P_7(\Lambda^2T^*C)\oplus F_C.
\]
For more on these bundle identifications, the reader should consult \cite[Proposition 2.1 \& eq.~(2.4)]{Moore}.

Define a first-order operator on normal sections $V \in \Gamma(NC)$ by
\[
D_{\rm{cay}}:\Gamma(NC)\longrightarrow\Gamma(F_C), \qquad D_{\rm{cay}}V
:=2\sum_{j=1}^4
P_7\left(e_j^\flat\wedge
(\nabla^\perp_{e_j}V)^\flat\right),
\]
where $\{e_j\}_{j=1}^4$ is a local orthonormal
tangent frame for $C$ and $\flat$ denotes the
metric dual with respect to the Euclidean metric. This is the
Dirac-type operator governing infinitesimal
Cayley deformations, with the normalization
chosen so that its principal symbol is
isometric on unit covectors. For $V\in\Gamma_c(NC)$,
the Cayley second variation identity
\cite[Theorem 4.5 \& Remark 4.6]{LV17} shows
\begin{equation}\label{eq: CAvariation}
Q(V)=\|D_{\rm{cay}}V\|_{L^2(C)}^2,
\qquad
-L=D_{\rm{cay}}^\ast D_{\rm{cay}}.
\end{equation}

\section{Strict stability of calibrated cones}\label{sec: calibrated}
We characterize strict stability for regular cones belonging to each of the five fundamental classes of calibrations identified by Harvey and Lawson. This section generalizes \cite{DL252}. The proof of the strict stability criterion follows the same structure in each case: compute $J_\Sigma$ and identify its invariant subspaces. An important feature of our argument is that it allows us to prove quantitative bounds for $d_0(C)$. We will emphasize the complex, special Lagrangian, and coassociative cases since they are the most delicate and motivate many examples.

\subsection{Complex cones}\label{sec: complex}
We begin our study with the complex cones, since the proofs in this case are relatively simple and the ideas used here will serve as a base for the remaining calibrations. Let $C^n \subset \BC^m$ be a regular complex cone with link $\Sigma \subset \mathbb{S}^{2m-1}$ and complex dimension $n$. Fix $\sigma \in \Sigma$ and let $J$ be the standard complex structure on $\BC^m$. Let $\xi$ be the \emph{Hopf vector field}. As a section, it maps
\[\xi: \Sigma \rightarrow T\Sigma, \qquad \xi(\sigma) = J\sigma \in T_\sigma \Sigma.\]
Then $\xi$ generates the Hopf action $\sigma \mapsto e^{i\theta}\sigma$. For each $\sigma$, we will write
\[\mathcal{H}_\sigma := \{Y \in T_\sigma \Sigma: \langle Y, \xi(\sigma) \rangle = 0\}\]
for the \emph{horizontal space at $\sigma$}. Varying over all $\sigma \in \Sigma$ gives the \emph{horizontal distribution} $\mathcal{H} \subset T\Sigma$. Since $\mathcal{H}_\sigma$ is the orthogonal complement in $T_\sigma C$ of the $J$-invariant subspace $\Span \{\sigma, J\sigma\}$ and $J$ is orthogonal, $\mathcal{H}_\sigma$ is $J$-invariant as well. Furthermore, the tangent space to $C$ at $\sigma$ decomposes as
\[T_\sigma C = \BR\partial_r \oplus \BR \xi(\sigma) \oplus \mathcal{H}_\sigma.\]
The middle space is called the \emph{Hopf space at $\sigma$}.

We compute $J_\Sigma$ following the proof of Theorem \ref{thm: main}. Define two operators on link normal sections by
\[K_\xi: \Gamma(E_\Sigma) \rightarrow \Gamma(E_\Sigma), \qquad K_\xi v := \nabla_\xi^\perp v\]
and
\[ \mathscr{D}_\mathcal{H} : \Gamma(E_\Sigma) \rightarrow \Gamma(\mathcal{H}^\ast \otimes_\BR E_\Sigma), \qquad (\mathscr{D}_\mathcal{H} v)(Y) := \nabla_{JY}^\perp v - J\nabla_Y^\perp v \quad (Y \in \mathcal{H}).\]
Let $a = n-1$, let $v \in \Gamma(E_\Sigma)$ and extend it constantly along rays, and set $V = r^{-a}v$. In cone coordinates, $J \partial_r = r^{-1} \xi$. For $Y \in \mathcal{H}$, write $r^{-1}Y$ for the rescaled product lift of $Y$. The cone metric gives
\[\nabla_{\partial_r}^\perp V = -ar^{-a-1}v, \quad \nabla_{J\partial_r}^\perp V = r^{-a-1}K_\xi v, \quad \nabla_{r^{-1}Y}^\perp V = r^{-a-1} \nabla_Y^\perp v.\]
Thus,
\begin{align*}
    (\mathscr{D} V)(\partial_r) &= r^{-a-1}(K_\xi v + aJv), \\
     (\mathscr{D}V)(J\partial_r) &= - J (\mathscr{D} V)(\partial_r), \\
      (\mathscr{D} V)(r^{-1}Y) &= r^{-a-1}(\mathscr{D}_\mathcal{H}v)(Y).
\end{align*}
Summing over a real orthonormal frame adapted to the radial, Hopf, and horizontal spaces gives
\[\frac{1}{2}r^{2a + 2}|\mathscr{D}(r^{-a}v)|^2 = |K_\xi v + aJv|^2 + \frac{1}{2}|\mathscr{D}_\mathcal{H}v|^2.\]
\begin{lemma}\label{lem: CJsig}
    On $\Gamma(E_\Sigma)$, we have $J_\Sigma = -(K_\xi + aJ)^2 + \frac{1}{2}\mathscr{D}_\mathcal{H}^\ast \mathscr{D}_{\mathcal{H}}$.
\end{lemma}
\begin{proof}
    Applying Theorem \ref{thm: main} to the variation identity \eqref{eq: SimonsQ} and evaluating the preceding equation at $r=1$, we get
    \[\langle J_\Sigma v, v \rangle_{L^2(\Sigma)} =\|K_\xi v + aJv\|_{L^2(\Sigma)}^2 + \frac{1}{2}\|\mathscr{D}_\mathcal{H}v\|_{L^2(\Sigma)}^2.\]
    Polarizing shows
    \[J_\Sigma = (K_\xi+aJ)^\ast(K_\xi + aJ) + \frac{1}{2}\mathscr{D}_\mathcal{H}^\ast \mathscr{D}_{\mathcal{H}}.\]
    Since the Hopf flow acts by isometries of $\Sigma$, we have $\operatorname{div}_\Sigma \xi = 0$. Integration by parts gives $K_\xi^\ast = -K_\xi$. Since $J^\ast = -J$ also, the conclusion follows.
\end{proof}

\subsubsection{Reduction to the Dolbeault Laplacian}\label{sec: Dol}
Let \(C^n \subset \BC^m\) be a regular complex cone of complex dimension \(n\),
and let $\Sigma \subset \mathbb{S}^{2m-1}$ be its link. The Hopf action
\(e^{i\theta}\cdot\sigma=e^{i\theta}\sigma\) is free on \(\Sigma\), since
\(e^{i\theta}\sigma=\sigma\) implies \(e^{i\theta}=1\). Its quotient is
\[
X:=\mathbb P(C)=\Sigma/\mathbb{S}^1\subset\CP^{m-1},
\qquad
\pi:\Sigma\rightarrow X,\quad \pi(\sigma)=[\sigma].
\]
Equip \(X\) with the restriction of the Fubini--Study metric in the
unit-sphere normalization, which we will denote $g_X$. Then \(d\pi_\sigma\) maps the horizontal space $\CH_\sigma$
isometrically and complex linearly onto \(T_{[\sigma]}X\). In an affine
projective chart, the ambient K\"ahler form is
\[\omega_{\mathrm{FS}}=\tfrac i2\partial\dbar\log(1+|z|^2).\]
Set \(\omega_X := \omega_{\mathrm{FS}}|_X\), so
that \(\omega_X(U,V)=g_X(J_XU,V)\). For the standard projective constructions we will use, we refer the reader to \cite[\S\S2.2 and 2.4]{Huy05} and
\cite[Chapter~V, \S15]{De12}.

At \(x=[\sigma]\), let \(\ell_x=\BC\sigma\). The restricted \emph{tautological line bundle}
\[\CO_X(-1) := \CO(-1) \lvert_X\]
has fiber \(\ell_x\). Its dual \(\CO_X(1)\) is the
\emph{hyperplane bundle}. For \(k\in \BZ\), set
\[\CO_X(k) := \CO_X(1)^{\otimes k} \text{ for } k \geq 0, \qquad \CO_X(k) := \CO_X(-1)^{\otimes(-k)} \text{ for } k < 0,\] where \(\CO_X(0) := X \times \BC\) is the trivial
line bundle.
We use the metric on \(\CO_X(-1)\) induced from \(\BC^m\) and the
corresponding dual and tensor product metrics.

For a complex manifold, \(T^{1,0}\) and \(T^{0,1}\) denote the \(+i\) and
\(-i\) eigenspaces of \(J\) on the complexified real tangent bundle. The
\emph{holomorphic normal bundle} is
\[
\CN:=N_{X/\CP^{m-1}}
=\frac{T^{1,0}\CP^{m-1}|_X}{T^{1,0}X}.
\]
Its quotient Hermitian metric measures an equivalence class by the length of its
Fubini--Study orthogonal representative. The canonical identification
\[T^{1,0}_x\CP^{m-1}\simeq\Hom_{\BC}(\ell_x,\BC^m/\ell_x)\]
maps
\(T^{1,0}_xX\) to \(\Hom_{\BC}(\ell_x,T_\sigma C/\ell_x)\) \cite[Chapter~V, \S15, Proposition~(15.7)]{De12}. We thus have
\begin{equation}\label{eq: projective-normal-fiber}
\CN_x\simeq\Hom_{\BC}(\ell_x,\BC^m/T_\sigma C)
\simeq\Hom_{\BC}(\ell_x,N_\sigma C).
\end{equation}
Here, \(T_\sigma C\) and \(N_\sigma C\) are regarded as complex subspaces of
\(\BC^m\), and the second isomorphism uses Euclidean orthogonal projection.
In the chosen normalization, evaluation at a unit \(\sigma\) is an isometry
from the last space in \eqref{eq: projective-normal-fiber} to \(N_\sigma C\).

Recall that \(\xi(\sigma)=J\sigma\) and \(K_\xi=\nabla_\xi^\perp\). We say that a
normal section \(v\) on \(\Sigma\) has \emph{Hopf weight} \(q\in\mathbb Z\) if
\[
v(e^{i\theta}\sigma)=e^{iq\theta}v(\sigma).
\]
Since \(T_{e^{i\theta}\sigma}C=e^{i\theta}T_\sigma C=T_\sigma C\), the
normal space is constant along the Hopf fiber. Differentiation along
that fiber therefore gives the equivalent condition
\[K_\xi v=iqv = qJv.\]
Since the normal space is constant along each Hopf fiber, we may take the Fourier series of a normal section along Hopf fibers. Its weight-$q$ component is
\[v_q(\sigma) := \frac{1}{2\pi} \int_0^{2\pi} e^{-iq\theta}v(e^{i\theta}\sigma) \, d\theta.\]
That $v_q$ has Hopf weight $q$ can be seen from the change of variable $\theta \mapsto \theta + \phi$. By Parseval's identity on the fibers,
\[v = \sum_{q \in \BZ} v_q \text{ in } L^2(E_\Sigma), \qquad v_{q_1} \perp v_{q_2} \text{ for } q_1 \neq q_2.\]
Since $J_\Sigma$ commutes with the Hopf action on normal sections and is complex linear, it preserves each weight space.

For \(x=[\sigma]\), let \(A_\sigma\) be the map in
\eqref{eq: projective-normal-fiber} satisfying \(A_\sigma(\sigma)=v(\sigma)\).
Then \(A_{e^{i\theta}\sigma}=e^{i(q-1)\theta}A_\sigma\). If \(\sigma^*\) is
the unit dual with \(\sigma^*(\sigma)=1\), the tensor
\(A_\sigma\otimes(\sigma^*)^{\otimes(q-1)}\) is independent of the unit
representative, with negative powers interpreted by duality. Thus, the
weight-\(q\) fields correspond to sections of
\[
E_q:=\CN\otimes\CO_X(q-1).
\]
For more on the passage from circle weights to twisted normal bundles in the
complex surface case, see \cite[\S4.1.4, Proposition~4.4]{Moore}.

Let
\[\dbar_q:\Gamma(E_q)\to\Omega^{0,1}(X;E_q)\]
be the \emph{Dolbeault
operator}, where $\Omega^{0,1}(X; E_q)$ is the space of $(0,1)$-forms with values in $E_q$. In a local holomorphic frame, the Dolbeault operator applies \(\dbar\) to the
coefficients of a section. For a Hermitian holomorphic vector bundle $E$ over
$X$, we let $D_E=D_E'+D_E''$ denote its Chern
connection, where $D_E''=\bar\partial_E$.
We denote the curvature of $D_E$ by
\[
\Theta(E):=D_E^2
\in\Omega^{1,1}(X;\operatorname{End}(E)).
\]
For the basic properties of the Chern connection
and its curvature, we refer to
\cite[Chapter V, \S\S11--12]{De12}. The discussion above shows that the Dolbeault operator is the \((0,1)\) part of the
Chern connection for the induced Hermitian metric. To see how this
connection lifts to \(\Sigma\), regard \(\BC^m/T_\sigma C\) as a
holomorphic quotient bundle over \(X\). Its Chern derivative is computed
by differentiating the orthogonal representative in \(\BC^m\) and taking
the normal projection. Along a horizontal lift, the unit tautological
vector \(\sigma\) is parallel for the tautological connection because
its derivative is Hermitian orthogonal to \(\ell_x\). By
\eqref{eq: projective-normal-fiber} and the tensor product rule, the Chern
derivative of the descended section \(s\) along \(U=d\pi_\sigma(Y)\) is
therefore represented by \(\nabla^\perp_Yv\).

For $Y \in \CH_\sigma$, set $U := d\pi_\sigma(Y)$,
and let $U^{0,1}:=\frac{1}{2}(U+iJ_XU)$
denote its $(0,1)$-component. Since
$\bar{\partial}_q=D''_{E_q}$, we have
\[(\bar{\partial}_q s)(U^{0,1})
    = (D_{q})_{U^{0,1}}s = \frac{1}{2}\left((D_{q})_Us
        +i(D_{q})_{J_XU}s\right), \qquad D_q := D_{E_q}.
\]
Under the identification \eqref{eq: projective-normal-fiber}, the right-hand side
corresponds to
\begin{equation}\label{eq: 2box}
    \frac{1}{2}\left(\nabla_Y^\perp v
        +J\nabla_{JY}^\perp v\right) = \frac{1}{2}J\left(\nabla_{JY}^\perp v
        -J\nabla_Y^\perp v\right) = \frac{1}{2}J(\mathscr{D}_{\mathcal{H}}v)(Y).
\end{equation}
In particular, $\mathscr{D}_{\mathcal{H}}v=0$
if and only if $\bar{\partial}_q s=0$.
Compare the corresponding horizontal Dolbeault
calculation for complex surface cones in
\cite[\S4.1.3, equation (4.11)]{Moore}.

Finally, write \(\Box_q=\dbar_q^*\dbar_q\) for the \emph{Dolbeault Laplacian} on
sections of \(E_q\), with the adjoint taken using the induced metrics on
\(X\) and \(E_q\). This is a nonnegative elliptic operator on the compact
projective link. Its kernel is \(H^0(X,E_q)\), the space of global
holomorphic sections, since
\[\langle\Box_qs,s\rangle_{L^2(X)}=\|\dbar_qs\|_{L^2(X)}^2.\]
Taking norms in \eqref{eq: 2box} and summing over a real orthonormal horizontal frame gives 
\[|\mathscr D_{\mathcal H}v|^2=4|\bar\partial_qs|^2.\] Since the Hopf fibers all have length $2\pi$, the same factor $2\pi$ occurs in the two $L^2$ pairings when passing from $X$ to $\Sigma$. Lemma \ref{lem: CJsig} and \eqref{eq: 2box} together show that
\begin{equation}\label{eq: Jq}
J_\Sigma\lvert_{E_q} = (q + a)^2I + 2\Box_q.
\end{equation}
\begin{theorem}\label{thm: complex}
Let $C^n \subset \BC^m$ be a regular complex cone, and let $\lambda_q := \min \Spec \Box_q$ (including zero, when possible). Then
\begin{equation}\label{eq: Cspectrum}
 d_0(C)=\min_{q\in\BZ}
\left\{(q+n-1)^2+2\lambda_q\right\}.
\end{equation}
It is strictly stable if and only if
\begin{equation}\label{eq: Ccriterion}
H^0(X,\CN\otimes\CO_X(-n))=\{0\}.
\end{equation}
Its real critical Jacobi nullity is $2 h^0(X,\CN \otimes \CO_X(-n))$.
\end{theorem}
\begin{proof}
    Taking the least eigenvalue of \eqref{eq: Jq} over the orthogonal decomposition by $E_q$ and applying Theorem \ref{thm: main} implies \eqref{eq: Cspectrum}.  The infimum is achieved since $\lambda_q \geq 0$ for each $q$ and $|q| \rightarrow \infty$ when varying over $\BZ$. Since each summand in \eqref{eq: Jq} has non-negative spectrum,
    \[\ker(J_\Sigma \lvert_{E_q}) \neq \{0\} \Rightarrow q =1-n \text{ } (=-a).\]
    Moreover,
    \[\ker(J_\Sigma \lvert_{E_{1-n}}) = \ker \Box_{1-n} = \ker \dbar_{1-n}.\]
    Applying Theorem \ref{thm: main} once more, we deduce that $C$ is strictly stable if and only if \eqref{eq: Ccriterion} holds.
\end{proof}
\begin{remark}\label{rmk: Cbounds}
A straightforward extension of the argument above allows us to obtain a quantitative estimate in terms of the eigenvalue $\lambda_{1-n}$ for $\Box_{1-n}$. Namely, every regular complex cone $C^n \subset \BC^m$ satisfies
\begin{equation}\label{eq: criticalgap}
\min\{1,2\lambda_{1-n}\} \leq d_0(C)
\leq \min\{(n-1)^2,2\lambda_{1-n}\}.
\end{equation}
Indeed, if $q \neq 1-n$, then $(q+n-1)^2 \ge 1$, and the lower
bound in \eqref{eq: criticalgap} follows from Theorem \ref{thm: complex}. When $q = 1-n$, we get the upper bound $2\lambda_{1-n}$ by \eqref{eq: Jq}, while the upper bound $(n-1)^2 = a^2$ is Lemma \ref{lem: translation}. Both $d_0(C) = 0$ (i.e. $\lambda_{1-n} = 0$) and $d_0(C) = (n-1)^2$ are achieved. If $C$ is a complex plane,  then $d_0= (n-1)^2$ by Example \ref{ex: flatcones}. That $d_0(C) = 0$ can occur when $n = m-1$ for each $m \geq 2$ was proved in \cite[Theorem 4.2]{DL252} (see also Proposition \ref{prop: hypersurface} below). For example, the Fermat cone $C_F^{n,n}$ from Example \ref{ex: Fermat} is not strictly stable for each $n \geq 1$.
\end{remark}

\subsubsection{Complex hypercones}\label{sec: Chyper}
Suppose now that $C^n \subset \BC^{n+1}$ is a regular complex hypercone. By Chow's Theorem, $C$ is the zero set $Z(f)$ of a reduced homogeneous polynomial $f: \BC^{n+1} \rightarrow \BC$ of degree $d \geq 1$ (e.g. see \cite[Chapter 1, \S 3]{GH78}). As before, we let $X$ represent the projectivization of $C$.
\begin{lemma}\label{lem: metric}
Equip \(K_X :=\det(T^{1,0}X)^*\) with the metric induced by \(g_X\).
There is a holomorphic isomorphism
\[
\CN\otimes\CO_X(-n)\simeq K_X\otimes\CO_X(1)
\]
which is isometric up to a positive constant. Furthermore, every positive
eigenvalue of \(\Box_{1-n}\) is at least \(2\).
\end{lemma}
\begin{proof}
With the induced tangent metric and quotient normal
metric, the determinant of the holomorphic tangent--normal
sequence gives an isometric identification
\[
\mathcal N
\simeq K_X\otimes
\left(\det T^{1,0}\mathbb{CP}^{n}\right)|_X.
\]
Here, the determinant map preserves norms by taking
orthogonal lifts, as in the metric splitting of an
exact sequence \cite[Chapter V, \S14]{De12}.
The Fubini--Study determinant metric on
\[
\det T^{1,0}\mathbb{CP}^{n}
\simeq\mathcal O_{\mathbb{CP}^{n}}(n+1)
\]
is proportional to the standard Hermitian metric
on $\mathcal O(n+1)$. This is because the projective tangent
identification is equivariant under $SU(n+1)$, and
both metrics are invariant under this transitive
action (see \cite[Chapter V, Proposition (15.7)
\& \S15.B]{De12}).
Tensoring by $\mathcal O_X(-n)$ gives the asserted
isomorphism. A constant rescaling of the bundle
metric leaves the Dolbeault Laplacian unchanged.

Set $p := n-1$ and $F := \CO_X(1)$. Let
$D_F := D_F'+D_F''$ denote the Chern connection,
where $D_F''=\bar\partial_F$, and write
\[
\Box_F'
=D_F'D_F'{}^*+D_F'{}^*D_F',
\qquad
\Box_F''
=D_F''D_F''{}^*+D_F''{}^*D_F''.
\]
These operators act on $F$-valued differential
forms, and the adjoints are taken with respect
to the induced Hermitian metrics. Let $L_{\omega_X}$ denote exterior multiplication
by $\omega_X$, and let
$\Lambda_{\omega_X}=L_{\omega_X}^*$.
In our normalization,
\[
i\Theta(F)=2\omega_X.
\]
The Bochner--Kodaira--Nakano identity
\cite[Chapter VII, Corollary (1.3)]{De12}
therefore gives
\begin{equation}\label{eq: Bochner}
\Box_F''
=\Box_F'+[i\Theta(F),\Lambda_{\omega_X}]
=\Box_F'+2I
\end{equation}
on $F$-valued $(p,1)$-forms, since
$[L_{\omega_X},\Lambda_{\omega_X}]$
acts by total degree minus $p$.

We now let $s$ be an eigensection of
$K_X\otimes F$ with eigenvalue $\lambda>0$.
Under the natural identification
\[
\Omega^{0,q}(X,K_X\otimes F)
\simeq\Omega^{p,q}(X,F),
\]
the Dolbeault operators and their adjoints agree.
Since $\Box_F''$ commutes with $\bar\partial_F$,
the form $u=\bar\partial_Fs$ satisfies
\[
\Box_F''u=\lambda u.
\]
Moreover, we must have $u\neq0$, for otherwise
$\Box_F''s=\bar\partial_F^*\bar\partial_Fs=0$ thereby contradicting $\lambda>0$. Applying the identity \eqref{eq: Bochner} to $u$ and using that $\Box_F^\prime$ is nonnegative gives
\begin{equation*}
\lambda\|u\|_{L^2}^2 =\langle\Box_F''u,u\rangle_{L^2} =\langle\Box_F'u,u\rangle_{L^2}
  +2\|u\|_{L^2}^2 \ge 2\|u\|_{L^2}^2.
\end{equation*}
We conclude that $\lambda \ge 2$.
\end{proof}

\begin{proposition}\label{prop: hypersurface}
For $n\geq 2$, let $C^n\subset\BC^{n+1}$ be a regular complex
hypercone of degree $d$. Then $C$ is strictly stable if and only
if $d<n$, in which case
\begin{equation}\label{eq: Cbound}
1\leq d_0(C)\leq(n-d)^2,
\qquad
d_0(C)=1\quad\Longleftrightarrow\quad d=n-1.
\end{equation}
The lower bound is sharp in every complex dimension
$n\geq2$.
\end{proposition}
\begin{proof}
The normal bundle sequence for a smooth degree-\(d\) hypersurface yields the holomorphic identification (see \cite[Proposition 2.4.7]{Huy05}).
\[
\mathcal N\simeq\mathcal O_X(d).
\]
We therefore have
\[
E_q\simeq\CO_X(d+q-1),
\qquad
E_{1-n}\simeq\CO_X(d-n).
\]
Since $X$ has positive dimension and $\CO_X(k)$ is
negative for $k<0$, the standard vanishing theorem for
holomorphic sections of negative line bundles\footnote{A holomorphic line bundle $E$ is said to be
\emph{positive} (respectively, \emph{negative}) if it admits a smooth
Hermitian metric whose Chern curvature form is positive definite (respectively, negative definite).
In our normalization, $i\Theta(\CO_X(k))=2k\omega_X$
with respect to the standard Hermitian metric, so
$\CO_X(k)$ is positive for $k>0$ and negative for $k<0$.} gives
\[
H^0(X,\CO_X(k))=\{0\},\qquad k<0.
\]
On the other hand, for $k\geq0$ global holomorphic
sections of $\CO_{\mathbb{CP}^n}(k)$ are identified
with homogeneous polynomials of degree $k$
(see \cite[Chapter V, \S15]{De12}).
Restricting such a polynomial that does not vanish
identically on $X$ gives a nonzero holomorphic section
of $\CO_X(k)$. Thus, for $k\geq0$ we can take a homogeneous
coordinate $z_j$ that does not vanish identically on $X$ since the polynomial $z_j^k$ restricts to a nonzero holomorphic
section of $\CO_X(k)$. We then have
\[
H^0(X,E_{1-n})\neq\{0\}
\quad\Longleftrightarrow\quad d\geq n,
\] 
so $C$ is strictly stable precisely when $d<n$.

Suppose now that $d<n$. Since the critical Dolbeault operator has
trivial kernel, Lemma \ref{lem: metric} shows
$\lambda_{1-n}\geq2$. By the spectral formula in
Theorem \ref{thm: complex}, the critical weight therefore
contributes at least $4$ to $d_0(C)$, while every other weight
satisfies
\[
(q+n-1)^2\geq1.
\]
It follows that $d_0(C)\geq1$.

For the upper bound, take $q=1-d$, for which
$E_q\simeq\CO_X$ and hence $\lambda_q=0$. The corresponding
contribution gives
\[
d_0(C)\leq(q+n-1)^2=(n-d)^2.
\]
If $d=n-1$, these bounds give $d_0(C)=1$. Suppose instead that
$d\leq n-2$. The only weights for which
$(q+n-1)^2=1$ are $q=2-n$ and $q=-n$. Their corresponding
bundles are
\[
E_{2-n}\simeq\CO_X(d-n+1),
\qquad
E_{-n}\simeq\CO_X(d-n-1).
\]
Both are negative, so their Dolbeault Laplacians have strictly
positive least eigenvalues. The critical weight contributes at
least $4$, and all remaining weights contribute at least $4$.
Hence, $d_0(C)>1$. Finally, for each $n\geq2$, the Fermat cone $C_F^{n,n-1}$
realizes equality. For $n\geq3$, we obtain nonflat cones with
an isolated singularity at the origin.
\end{proof}

\begin{remark}\label{ex: Fermat2}
The Fermat cones of Example \ref{ex: Fermat} provide strictly
stable examples in every complex dimension $n\geq2$ and every
degree $d<n$. In particular, those of degree $n-1$ realize
$d_0(C)=1$ and are nonflat when $n\geq3$. More generally, every
nondegenerate complex quadric cone in $\BC^4$ satisfies
$d_0(C)=1$. In contrast, regular complex hypercones of degree
$d\geq n$ are stable but not strictly stable.
The degree-$n$ examples already appear in
\cite[Theorem 4.2]{DL252}, and the extension to
$d\geq n$ was obtained by Cui
\cite[Proposition E.1]{Cui26}.
For $n=2$, the strictly stable complex hypercones
are precisely the flat complex cones.
\end{remark}

We can also prove a Simons-type bound (e.g. see \eqref{eq: Simons bound}) for complex hypercones.
\begin{proposition}[A Simons-type bound]\label{prop: complex-Simons}
For $n\geq2$, let $C^n\subset\BC^{n+1}$ be a regular complex
hypercone which is not a complex hyperplane. Then
\begin{equation}\label{eq: complex-Simons}
d_0(C)\leq(n-2)^2=a^2-(2n-3),
\end{equation}
where $a=n-1$. If $n\geq3$ and equality holds, then $C$ has
degree two. Equality is attained by the standard quadric cone
$C_F^{n,2}$, and by every regular quadric cone when $n=3$.
\end{proposition}
\begin{proof}
Let $d\geq2$ be the degree of $C$. If $d\geq n$, then
$d_0(C)=0$ by Proposition~\ref{prop: hypersurface}. If
$d<n$, the same proposition gives
\[
d_0(C)\leq(n-d)^2\leq(n-2)^2.
\]
Moreover, for $n\geq3$, equality can hold only if $d=2$.
When $n=2$, equality is automatic, and when $n=3$, every regular
quadric cone attains equality by Proposition \ref{prop: hypersurface}.

It remains to consider $C_F^{n,2}$ for $n\geq4$. The identification
$\mathcal N\simeq\CO_X(2)$ is isometric up to a constant in this case.
To see this, note that it is induced by the differential of $\sum_jz_j^2$ and is
$SO(n+1)$-equivariant. The action on $X$ is transitive since the real
and imaginary parts of a unit representative are orthogonal and have
the same length. Hence, the ratio of the two invariant metrics is
constant. Tensoring by $\CO_X(q-1)$, we obtain the
holomorphic identification
$E_q\simeq\CO_X(q+1)$, which is isometric up to a
positive constant with respect to the standard
Hermitian metric on $\CO_X(q+1)$.

For $q\geq-1$, we have $(q+n-1)^2\geq(n-2)^2$ with equality at $q=-1$,
where $\lambda_{-1}=0$. For $q=-1-h$, $h\geq1$, we have
$i\Theta(E_q)=-2h\omega_X$. Applying the Bochner--Kodaira--Nakano
identity to sections, as in
Lemma \ref{lem: metric}, gives $\lambda_q\geq2h(n-1)$. Therefore,
\[
    (q+n-1)^2+2\lambda_q
    \geq(n-2-h)^2+4h(n-1)=(n-2)^2+2nh+h^2.
\]
It follows that the minimum in \eqref{eq: Cspectrum} is achieved
at $q=-1$, and we conclude by \eqref{eq: Cspectrum} that
\[
d_0(C_F^{n,2})=(n-2)^2,\]
as was to be shown.
\end{proof}

A natural question is what, if any, bound on the stability constant can be proved for higher codimension complex submanifolds. Next, we show that no such bound can be proved from strict stability alone, even when $n=m-2$.

\subsubsection{Complex cones of higher codimension}
The \emph{twisted cubic} is the smooth rational
curve in $\mathbb{CP}^3$ given by the image of the
Veronese embedding
\[
\nu_3: \CP^1 \rightarrow \CP^3,
\qquad
[s:t]\longmapsto[s^3:s^2t:st^2:t^3].
\]
\begin{proposition}\label{prop: Cfailure}
Let $C_\varepsilon\subset\C^4$ be the affine cone over the twisted cubic
\begin{equation*}
X_\varepsilon := \{[\varepsilon s^3:s^2t:st^2:t^3]:[s:t]\in\CP^1\}, \qquad \varepsilon>0.
\end{equation*}
Then every $C_\varepsilon$ is regular and strictly stable, while
\[
0<d_0(C_\varepsilon) \rightarrow 0 \text{ as } \varepsilon \downarrow 0.
\]
Thus, strict stability gives no uniform positive lower bound in high
codimension, even among complex surfaces in $\C^4$ of fixed degree and link topology.
\end{proposition}
\begin{remark}\label{rmk: degeneration1}
The mechanism behind Proposition \ref{prop: Cfailure} is that the
cones $C_\varepsilon$ degenerate to a stable but not strictly stable
cone. By cutting off a nontrivial Jacobi field of the limiting cone
near the degeneration set (i.e. where smooth convergence fails), we can push it forward to the links of
the $C_\varepsilon$ in such a way that the Rayleigh quotient of the
resulting sections is arbitrarily small.
\end{remark}

\begin{remark}
    Since the proof is technical and independent of the development of the theory, we leave it to Appendix \ref{app: degenerate} (along with a diagram, Figure \ref{fig: cubic degeneration}). In fact, we will do so for each of the complex and special Lagrangian degenerating examples in Proposition \ref{prop:sharp}.
\end{remark}

We note that Proposition \ref{prop: Cfailure} underscores a, perhaps expected, mechanism by which the stability constants of a family of strictly stable cones can degenerate; namely, a sequence of strictly stable cones converging to a non-strict model. For the special Lagrangian examples found in Section \ref{sec: degenerate}, the degeneracy is more pathological.

\subsection{Special Lagrangian cones}\label{sec: SL}
Suppose $C^n\subset\C^n$ is a regular special Lagrangian cone with link $\Sigma \subset \mathbb{S}^{2n-1}$. Let $\Delta_k$ represent the Hodge Laplacian on $\Omega^k(\Sigma)$, let $S_0$ be the positive spectrum of $\Delta_0$, and let $S_1^{\mathrm{cc}}$ be the spectrum
of $\Delta_1$ restricted to coclosed 1-forms. We assume the convention that the infimum over $S_0$ or $S_1^{\mathrm{cc}}$ is understood as $+\infty$ when they are empty.

The Hodge Decomposition Theorem for 1-forms says that $\Omega^1(\Sigma)$ has the orthogonal decomposition
\[\Omega^1(\Sigma) = d_\Sigma\Omega^0(\Sigma) \oplus d_\Sigma^\ast \Omega^2(\Sigma) \oplus \mathcal{H}^1(\Sigma),\]
where
\[\mathcal{H}^1(\Sigma) := \{\eta: d_\Sigma \eta = 0, \quad d_\Sigma^\ast \eta = 0\} = \ker \Delta_1.\]
Thus, every $\beta \in \Omega^1(\Sigma)$ has a Hodge decomposition
\[\beta = d_\Sigma \eta + d_\Sigma^\ast \gamma + h.\]
The three summands are uniquely determined, though their potentials are not. Since $\ker d_\Sigma^\ast = d_\Sigma^\ast \Omega^2(\Sigma) \oplus \mathcal{H}^1(\Sigma)$, we have
\[\Omega^1(\Sigma) = d_\Sigma \Omega^0(\Sigma) \oplus \ker d_\Sigma^\ast.\]
It follows that every 1-form is the unique sum of an exact form and a coclosed form. Since $\mathcal{H}^1(\Sigma) \simeq H_{\rm dR}^1(\Sigma)$ by the Hodge Theorem, we have $0 \in S_1^{\rm cc}$ precisely when $b_1(\Sigma)>0$ where $b_1(\Sigma)$ is the first Betti number. When $n=2$, each component of the link is a great circle by Example \ref{ex: flatcones}. The normal bundle of each corresponding plane has a parallel frame of rank two, so $J_\Sigma$ has nullity $2b_0(\Sigma)$, as stated in Theorem \ref{thm: strictly-stable}. We therefore consider $n\geq3$ below.
\begin{theorem}\label{thm: SL}
Let $C^n \subset \BC^n$ be a regular special Lagrangian cone, $n \geq 3$. Put $a=(n-2)/2$ and $b=(n-4)/2$. Then
\begin{equation}\label{eq: SLgap}
d_0(C)=\min\left\{
 \inf_{\lambda\in S_0}
       \left(\sqrt{\lambda+a^2}-1\right)^2,\quad
 \inf_{\nu\in S_1^{\rm cc}}(\nu+b^2)\right\}.
\end{equation}
We therefore have the dimensionally dependent necessary and sufficient conditions for strict stability:
\[
\begin{array}{c|l}
 n&\text{Strictly stable}\\ \hline
 3&3/4\notin S_0\\
 4&H^1(\Sigma;\R)=0\\
 n\ge5&\text{Always.}
\end{array}
\]
When $n\ge5$, we have the universal spectral inequality
\begin{equation}\label{eq: SLbound}
 d_0(C) \geq b^2 \iff Q(V) \geq b^2\|V\|_r^2.
\end{equation}
Equality is achieved if and only if $b_1(\Sigma)>0$.
\end{theorem}
\begin{proof}
We split the proof into three steps.

\medskip \noindent \emph{Step 1: Compute $J_\Sigma$.}
The map $I_{\rm{SL}}(V) = \alpha_V$ is an isometry. If $V = r^{-a}v$ has the critical homogeneity, then
\[\alpha_V = r^{-a}(f \,dr + r\beta), \quad f \in \Omega^0(\Sigma) \text{ and } \beta \in \Omega^1(\Sigma).\]
Thus, we can identify a link normal section $v$ with the pair $(f,\beta) \in \Omega^0(\Sigma) \oplus \Omega^1(\Sigma)$. Applying \cite[Lemma A.1]{FHN21} with $k = 1$, $\lambda = -a$, and $u \equiv 1$, we obtain
\begin{align}\label{eq: deltaC}
    \Delta_C \alpha_V = r^{-a-2}\big[((\Delta_0 + n^2/4)f - 2d_\Sigma^\ast \beta)dr + r(-2d_\Sigma f + (\Delta_1 + b^2)\beta)\big].
\end{align}
Under the isometry $I_{\rm{SL}}$, the special Lagrangian second variation identity \eqref{eq: McLeanSL} implies
\[I_{\rm{SL}}(-LV) = \Delta_C \alpha_V.\]
Then the polar Jacobi formula \eqref{eq: Jsigma}, \eqref{eq: deltaC}, and the identification $v \iff (f,\beta)$ show that
\[
J_\Sigma = \begin{pmatrix}
    \Delta_0 + n^2/4 & -2d_\Sigma^\ast \\
    -2d_\Sigma & \Delta_1 + b^2
\end{pmatrix}
\]
as an operator on $\Omega^0(\Sigma) \oplus \Omega^1(\Sigma)$. By Theorem \ref{thm: main}, $d_0(C)$ is the least eigenvalue of $J_\Sigma$ so it suffices to analyze the invariant subspaces of the matrix for $J_\Sigma$.

\medskip \noindent \emph{Step 2: Analyze the invariant subspaces of $J_\Sigma$.}
We now expand the exact part of $\beta$ using differentials of scalar eigenfunctions and the coclosed part using coclosed eigenforms.\footnote{See c.f. \cite[Proposition 1]{Urb03} for a related spectral computation.}  Choose an orthonormal scalar eigenbasis $f_j$ for $\Delta_0$ with corresponding eigenvalues $\lambda_j$:
\[\Delta_0 f_j = \lambda_j f_j.\]
The zero-eigenvalue functions are precisely the locally constant functions. For the positive eigenvalues,
\[\{\lambda_j^{-1/2}d_\Sigma f_j: \lambda_j > 0\}\]
is an orthonormal basis of the exact 1-form subspace. Since the Hodge Laplacian preserves coclosed forms, we can also choose an orthonormal basis $\{\eta_l\}$ of coclosed 1-forms:
\[d_\Sigma^\ast \eta_l = 0, \qquad \Delta_1 \eta_l = \nu_l \eta_l.\]
Thus, every pair $(f,\beta) \in \Omega^0(\Sigma) \oplus \Omega^1(\Sigma)$ expands as convergent series in $L^2(\Sigma)$
\[(f,\beta) = (f_0,0) + \sum_{\lambda_j > 0} \big[c_1^j(f_j,0) + c_2^j(0,\lambda_j^{-1/2}d_\Sigma f_j)\big] + \sum_l c^l_3(0,\eta_l),\]
where $f_0$ is locally constant.

Notice that each summand in this decomposition belongs to an invariant subspace of $J_\Sigma$. Indeed, on locally constant functions we have
\[J_\Sigma (f_0,0) = \frac{n^2}{4}(f_0,0).\]
Since $n^2/4 > a^2 \geq d_0(C)$ by Lemma \ref{lem: translation}, this branch never realizes the least eigenvalue. On a coclosed eigenform,
\[J_\Sigma(0,\eta_l) = (\nu_l + b^2)(0,\eta_l).\]
For each $\lambda_j > 0$, the two dimensional subspace
\[\Span\{(f_j,0), (0, \lambda_j^{-1/2}d_\Sigma f_j)\}\]
is also invariant. To see this, first note that
\[\Delta_0 f_j = d_\Sigma^\ast d_\Sigma f_j = \lambda_j f_j, \qquad \Delta_1 d_\Sigma f_j = \lambda_j d_\Sigma f_j.\]
Relative to the orthonormal basis above, the restriction of $J_\Sigma$ to this subspace is
\begin{equation*}
    \begin{pmatrix}
        \lambda_j + n^2/4 &- 2\sqrt{\lambda_j} \\
        -2\sqrt{\lambda_j} & \lambda_j + b^2
    \end{pmatrix},
\end{equation*}
which has eigenvalues $(\sqrt{\lambda_j + a^2} \pm 1)^2$. Since these invariant subspaces form a complete orthogonal decomposition, taking the least eigenvalue proves \eqref{eq: SLgap}.

\medskip \noindent \emph{Step 3: Read off the strict stability criterion.}
Using \eqref{eq: SLgap}, we can read off the strict stability criterion for each dimension $n \geq 3$. When $n = 3$, only the scalar branch can vanish. This occurs exactly when $3/4 \in S_0$. When $n = 4$, only the coclosed branch can vanish and it does so precisely when $\ker \Delta_1 \neq \{0\}$. Equivalently, $b_1(\Sigma) > 0$. For $n \geq 5$, we have $a > 1$ and $b = a-1 > 0$. Therefore, for $\lambda > 0$ and $\nu \geq 0$
\[\big(\sqrt{\lambda + a^2}-1\big)^2 > b^2, \qquad \nu + b^2 \geq b^2.\]
Hence, $d_0(C) \geq b^2$. Discreteness of the link spectra shows that equality holds if and only if there is a nonzero harmonic 1-form.
\end{proof}
\begin{remark}[Critical nullity]\label{rmk: SLcritical}
By Theorem \ref{thm: main}, the critical normal Jacobi space is identified with $\ker J_\Sigma$, which we can read off from the invariant subspaces in the proof of Theorem \ref{thm: SL}. The locally constant branch contributes nothing since $n^2/4 > 0$, and neither does the larger eigenvalue $(\sqrt{\lambda_j + a^2}+1)^2$ of each $2 \times 2$ block. The coclosed branch $\nu + b^2$ vanishes only when $n = 4$ and $\nu = 0$. The scalar branch $(\sqrt{\lambda + a^2}-1)^2$ vanishes only when
\[\lambda = 1 - a^2 = \frac{n(4-n)}{4},\]
which is positive only when $n = 3$, where $\lambda = 3/4$. Hence, for $n \geq 3$, the real dimension of the critical normal Jacobi space is
\[
\begin{array}{c|l}
 n&\operatorname{nullity}(J_\Sigma)\\ \hline
 3& \dim \ker(\Delta_0 - 3/4)\\
 4&b_1(\Sigma)\\
 n\ge5& 0.
\end{array}
\]
The critical fields are explicit. When $n = 3$, the kernel of the $2 \times 2$ block with $\lambda_j = 3/4$ is spanned by $(f_j, 2d_\Sigma f_j)$. Thus, for $f \in \ker(\Delta_0 - 3/4)$, the corresponding form and normal field are
\[
 \alpha_V = r^{-1/2}(f\,dr + 2r\,d_\Sigma f) = 2\,d(r^{1/2}f),
 \qquad V = -J\alpha_V^\sharp,
\]
so $\alpha_V$ is the differential of the homogeneous harmonic function $2r^{1/2}f$ on $C$. When $n = 4$, we have $a = 1$ and the kernel consists of the pairs $(0,h)$ with $h$ harmonic, so $\alpha_V = h$ is the pullback of a harmonic $1$-form on $\Sigma$ to the cone.
\end{remark}
Next, we study the strict stability of many well known examples of non-flat regular special Lagrangian cones, beginning with some simple applications.

\subsubsection{Applications}
The Harvey--Lawson cones give both an example of special Lagrangian cones with an isolated singularity whose stability is strict, and a non-strict example.
\begin{corollary}[Harvey--Lawson Cones]\label{cor: HLcone}
    For $n \geq 3$, the Harvey--Lawson $\BT^{n-1}$ cones $C_{\rm{HL}}^n \subset \BC^n$ from Example \ref{ex: sLag}(1) satisfy:
    \begin{itemize}
    \setlength{\itemsep}{3pt}
        \item[(i)] $C_{\rm{HL}}^3$ is strictly stable with $d_0(C_{\rm{HL}}^3) = 1/4$.
        \item[(ii)] $C_{\rm{HL}}^4$ is not strictly stable.
        \item[(iii)] $C_{\rm{HL}}^n$ is strictly stable for $n \geq 5$ and achieves the bound \eqref{eq: SLbound}. Thus, \eqref{eq: SLbound} is sharp for $n \geq 5$.
    \end{itemize}
\end{corollary}
\begin{proof}
    Each follows directly from Theorem \ref{thm: SL} and facts recorded in the literature. Haskins' spectral link calculation for $C_{\rm{HL}}^3$ \cite[Example 3.16 \& Proposition 3.17]{Ha04} shows $\lambda_1 = 2$ so that $d_0(C_{\rm{HL}}^3) = 1/4$. To see this, observe that the coclosed branch satisfies $\nu + 1/4 \geq 1/4$ and the constant branch is $9/4$. This proves (i). The statements (ii) and (iii) are immediate from $b_1(\BT^{n-1}) = n-1$ and dimensional considerations.
\end{proof}
\begin{example}[Ohnita's Cone]
    Ohnita's cone provides a 4D strictly stable example, in contrast with the cone $C_{\rm{HL}}^4$ above. The link of the cone $C_{\rm{Oh}}^4 \subset \BC^4$ from Example \ref{ex: sLag}(2) satisfies \[\Sigma \simeq SU(2)/\mathbb{Z}_3 \simeq \mathbb{S}^3/\mathbb{Z}_3,\] so $H^1(\Sigma; \BR) = \{0\}$ and $C_{\rm{Oh}}^4$ is strictly stable by Theorem \ref{thm: SL}.
\end{example}
\begin{example}[Graphical Cones]
By the regularity theory for the special
Lagrangian equation, a graphical regular special
Lagrangian cone with an isolated singularity
must have dimension $n\ge5$
(see \cite{NV13} and \cite[Theorem 3.9]{BD2}), and its link $\Sigma$ is
diffeomorphic to $\BS^{n-1}$ by virtue of being a graph. Hence, $b_1(\Sigma)=0$ and Theorem \ref{thm: SL} shows that every such cone, such as $C_{\rm{BOS}}^5 \subset \BC^5$ from Example \ref{ex: sLag}(3), is strictly stable and the inequality \eqref{eq: SLbound} is strict.
\end{example}

\subsubsection{Failure of a dimensional bound when $n=3,4$.}\label{sec: degenerate}
When $n=3,4$, strict stability alone
is insufficient to obtain such bounds, even when the diffeomorphism type of
the link is fixed. Thus, the dimensional restriction
$n \ge 5$ in Theorem \ref{thm: SL} is sharp. We record these observations below. For their proofs, see Appendix~\ref{app: degenerate}.

When $n=3$, the degenerating family belongs to the class of
cones over the embedded minimal Legendrian tori of
Haskins~\cite{Ha04}. In the local parametrized limit, these
tori approach the Clifford torus, whose associated cone is the strictly
stable Harvey--Lawson cone $C_{\rm HL}^3$. Thus, unlike the
complex case, the degeneration of the stability constants
is not caused by a critical Jacobi field of a non-strictly
stable limiting cone.
\begin{proposition}\label{prop: SL3failure}
There exists a sequence of strictly stable regular
special Lagrangian cones $C_N^3\subset\BC^3$ whose
links are diffeomorphic to $\BT^2$ and which satisfy
\[
0<d_0(C_N)=O(N^{-2}).
\]
As a consequence, there is no uniform positive lower
bound for $d_0(C)$ amongst strictly stable regular
special Lagrangian cones in $\BC^3$.
\end{proposition}
\begin{remark}\label{rmk: degeneration2}
The mechanism of degeneration here is quite different
from that in the complex case. Although the tori become
locally close to the Clifford torus, they wind around
the ambient torus directions increasingly many times
before closing up. This is represented by the period in one
direction tending to infinity, allowing the admissible
Fourier frequencies to become increasingly dense.
This gives rise to scalar Laplace eigenvalues
approaching the critical value $3/4$, despite the
fact that the cone over the Clifford torus is itself
strictly stable.
\end{remark}

When $n=4$, we make use of a family of projective
linear images of the twisted cubic. In this case,
however, we require that the curves be Legendrian
with respect to the standard holomorphic contact
structure on $\mathbb{CP}^3$.
\begin{proposition}\label{prop: SL4failure}
There exists a family of strictly stable regular
special Lagrangian cones $C_\kappa^4\subset\mathbb C^4$,
$\kappa>1$, whose links are diffeomorphic to
$\BS^3/\mathbb Z_3$ and which satisfy
\[
0<d_0(C_\kappa)
=O((\log\kappa)^{-2})
\]
as $\kappa\to\infty$. Hence, there is no
uniform positive lower bound for $d_0(C)$ amongst
strictly stable regular special Lagrangian cones
in $\mathbb C^4$.
\end{proposition}
\begin{remark}\label{rmk: degeneration3}
Once again, we observe a new mechanism of degeneration. Here, degeneration is caused by the formation of
a long conformal neck in the projective curves,
separating two regions whose areas remain bounded
away from zero. One can therefore construct functions
which take different constant values on these regions
and transition between them with arbitrarily small
Dirichlet energy. Lifting these functions to the links
shows that their first positive scalar Laplace
eigenvalues, and hence the stability constants of
the cones, approach zero.
\end{remark}

\noindent We are ready to study coassociative cones.

\subsection{Coassociative cones.}\label{sec: coassociative}
In the case of a regular coassociative cone
$C^4\subset\BR^7$ with link $\Sigma\subset\BS^6$,
strict stability is governed by the curl operator
\[
\operatorname{curl}_\Sigma:=*_\Sigma d_\Sigma
\]
acting on coclosed $1$-forms on the link
(see also \cite[\S6]{DL252}).
Similar to the special Lagrangian case, we will
make use of the Hodge decomposition for $1$-forms
on $\Sigma$. Notice that, since
\[
d_\Sigma^\ast\operatorname{curl}_\Sigma
=-*_\Sigma d_\Sigma^2=0,
\]
every eigenform of $\operatorname{curl}_\Sigma$
corresponding to a nonzero eigenvalue is coclosed.

\begin{theorem}\label{thm: coassoc}
Every regular coassociative cone $C^4\subset\BR^7$
satisfies
\begin{equation}\label{eq: coassoc-gap}
d_0(C)=\dist\bigl(-1,
\Spec(\operatorname{curl}_\Sigma
|_{\ker d_\Sigma^\ast})\bigr)^2,
\qquad 0\le d_0(C)\le1.
\end{equation}
Furthermore, the critical normal Jacobi space
can be identified with
$\ker(I+\operatorname{curl}_\Sigma)$.
\end{theorem}
\begin{proof}
We split the proof into three steps, as in the proof of Theorem \ref{thm: SL}.

\medskip \noindent \emph{Step 1: Compute $J_\Sigma$.}
The map $I_{\rm{co}}(V)=\alpha_V$ is an isomorphism
satisfying $|\alpha_V|^2=2|V|^2$.
If $V=r^{-1}v$ has the critical homogeneity,
then the corresponding anti-self-dual $2$-form
takes the form
\[
\alpha_V=dr\w\beta-r*_\Sigma\beta,
\qquad \beta\in\Omega^1(\Sigma).
\]
Since
\[
|\alpha_V|^2=2r^{-2}|\beta|_\Sigma^2
=2r^{-2}|v|_\Sigma^2,
\]
the correspondence $v\iff\beta$
is an isometry on $\Sigma$.
Under the isomorphism $I_{\rm{co}}$, the
coassociative second variation identity \eqref{eq: COvariation} implies
\[
I_{\rm{co}}(-LV)=\Delta_C\alpha_V.
\]
We again apply \cite[Lemma A.1]{FHN21}, this time with $n=4$, $k=2$, $\lambda=-1$, and $u\equiv1$,
to get
\begin{equation}\label{eq: coLaplace}
\Delta_C\alpha_V=r^{-2}\big[
dr\w(\Delta_1+2\operatorname{curl}_\Sigma+I)\beta
-r*_\Sigma(\Delta_1+2\operatorname{curl}_\Sigma
+I)\beta\big].
\end{equation}
As in the proof of Theorem \ref{thm: SL},
the polar Jacobi formula, \eqref{eq: coLaplace},
and the identification $v\iff\beta$
show that
\[
J_\Sigma=\Delta_1+2\operatorname{curl}_\Sigma+I
\]
as an operator on $\Omega^1(\Sigma)$.
By Theorem \ref{thm: main}, $d_0(C)$ is the
least eigenvalue of $J_\Sigma$.

\medskip \noindent \emph{Step 2: Analyze the invariant subspaces of $J_\Sigma$.}
By the Hodge Decomposition Theorem, we have
\[
\Omega^1(\Sigma)
=d_\Sigma\Omega^0(\Sigma)\oplus\ker d_\Sigma^\ast,
\]
and both subspaces are preserved by $J_\Sigma$.
On an exact eigenform $\eta=d_\Sigma f$, where
$\Delta_0f=\lambda f$ for some $\lambda>0$,
we have $\operatorname{curl}_\Sigma\eta=0$,
and hence
\[
J_\Sigma\eta=(1+\lambda)\eta.
\]
On the other hand, since
$\Delta_1=\operatorname{curl}_\Sigma^2$
on coclosed $1$-forms, we have
\[
J_\Sigma=(I+\operatorname{curl}_\Sigma)^2
\]
on $\ker d_\Sigma^\ast$. Thus, if $\gamma$
is a coclosed curl eigenform with corresponding
eigenvalue $\nu$, then
\[
J_\Sigma\gamma=(1+\nu)^2\gamma.
\]
By Lemma \ref{lem: translation} with $a = 1$, we have $d_0(C)\le1$, while the eigenvalues of $J_\Sigma$ on the
exact subspace are strictly greater than $1$. Hence the least eigenvalue of $J_\Sigma$ is attained
on the coclosed subspace. This proves
\eqref{eq: coassoc-gap}.

\medskip \noindent \emph{Step 3: Identify the critical normal Jacobi space.}
By Step 2,
\[
\ker J_\Sigma
=\ker(I+\operatorname{curl}_\Sigma),
\]
where we have used the fact that every curl
eigenform with nonzero eigenvalue is coclosed.
By Theorem \ref{thm: main}, this identifies the critical normal Jacobi space.
\end{proof}

Next, we show how to compute $d_0(C)$ in
\eqref{eq: coassoc-gap} for certain regular
coassociative cones.

\subsubsection{Applications.}
Our first application is a classification of
$d_0(C)$ for regular coassociative cones
$C^4\subset\BR^7$ having connected \emph{homogeneous
links}; i.e., the link is an orbit of a closed
subgroup of $G_2$ in $\BS^6$.
Such cones have been classified by Mashimo \cite[Theorem 4.4]{Ma85}.
Precisely, there are five such models:
coassociative planes, the Lawson--Osserman cone,
the standard complex quadric cone, and the two
$SO(3)$-invariant cones with links diffeomorphic
to $SO(3)/S_3$ and $SO(3)/A_4$.

\begin{corollary}[Homogeneous links]\label{cor: homo}
Suppose $C^4\subset\BR^7$ is a regular coassociative
cone with connected homogeneous link. Then
\[
\begin{array}{c|c}
\text{Model}&d_0(C)\\ \hline
\text{Plane}&1\\
\text{Lawson--Osserman}&1/4\\
\text{Complex quadric}&0\\
\text{Link }SO(3)/S_3&0\\
\text{Link }SO(3)/A_4&1/4.
\end{array}
\]
Thus, the bounds in
\eqref{eq: coassoc-gap} are sharp, and every
strictly stable coassociative cone in $\BR^7$
with an isolated singularity and homogeneous
link satisfies $d_0(C)=1/4$.
\end{corollary}
\begin{proof}
The corollary follows directly from Theorem
\ref{thm: coassoc}, Mashimo's classification,
and Lotay's computations of the curl spectra
of the homogeneous links \cite[Corollaries 5.7, 5.8,
5.12, 5.14 \& Proposition 5.16]{Lo12} (see also \cite[\S VI.C]{Bar19} for the curl spectrum
of the tetrahedral link as a spherical space form),
after accounting for the opposite
link-orientation convention.
\end{proof}

\begin{remark}
For the Lawson--Osserman cone $C_{\rm{LO}}$, the
value $d_0(C_{\rm{LO}})=1/4$ in Corollary
\ref{cor: homo} also follows from the recent
computation of the spectrum of the spherical
Jacobi operator by Ding and Zhang \cite[Theorem 1.1]{DZ26},
after accounting for the shift in our definition
of $J_\Sigma$.
\end{remark}

Another class of examples is obtained from the
complex cones studied in Section \ref{sec: complex}.
Under the identification
$\BR^7\simeq\BR\oplus\BC^3$, every complex
surface in $\{0\}\times\BC^3$ is coassociative. Thus:
\begin{corollary}\label{cor: Fermat-coassoc}
Let $C^2\subset\BC^3$ be a regular complex
hypercone of degree $d$, regarded as a
coassociative cone in $\BR\oplus\BC^3$.
Then
\[
d_0(C)=
\begin{cases}
1 & \text{if }d=1,\\
0 & \text{if }d\ge2.
\end{cases}
\]
Such a cone is strictly stable
if and only if it is a plane.
\end{corollary}

\begin{proof}
When $d=1$, the cone is a plane and the conclusion
follows from Example \ref{ex: flatcones}.
Suppose instead that $d\ge2$. By Proposition \ref{prop: hypersurface}, we have $d_0(C)=0$ when $C$ is
regarded as a complex cone in $\BC^3$.
Since the inclusion $\BC^3\hookrightarrow\BR^7$
is totally geodesic, Lemma \ref{lem: inclusion}
implies that the stability constant of $C$,
regarded as a coassociative cone in $\BR^7$,
is at most zero. Since $C$ is coassociative calibrated,
the conclusion now follows.
\end{proof}
For example, for each integer $d\ge2$, the Fermat cone
\[
C_F^{2,d}:=
\{z\in\BC^3:z_1^d+z_2^d+z_3^d=0\},
\]
regarded as a coassociative cone in $\BR^7$,
has an isolated singularity at the origin
and satisfies $d_0(C_F^{2,d})=0$.
When $d=2$, this recovers the standard complex
quadric $C_F^{2,2}$ in Corollary \ref{cor: homo}.

\begin{remark}
In contrast to the special Lagrangian case when $n=4$, the strict stability of a regular coassociative cone is not determined by the first Betti number of its link. To see this, observe that the link of the complex quadric $C_F^{2,2}$ is $\Sigma \simeq SO(3)$, so $b_1(\Sigma)=0$ but $d_0(C_F^{2,2})=0$ by Corollary \ref{cor: homo}. On the other hand, the link of a coassociative plane also satisfies $b_1(\Sigma)=0$ but has $d_0(C)=1$.
\end{remark}

\subsection{Associative and Cayley cones}\label{sec: AC}
Suppose $C^3\subset\BR^7$ is a regular associative
cone with link $\Sigma\subset\BS^6$. Recall from Section \ref{sec: as-co} that $\Sigma$ is
pseudoholomorphic with respect to the nearly
K\"ahler structure on $\BS^6$. Thus,
the almost complex structure $J_\sigma$ preserves
both $T_\sigma\Sigma$ and $(E_\Sigma)_\sigma$. For $v\in\Gamma(E_\Sigma)$, define
\[
Hv:=\sum_{j=1}^2 e_j\times\nabla^\perp_{e_j}v,
\]
where $\{e_j\}_{j=1}^2$ is a local orthonormal
tangent frame for $\Sigma$. We will write
\[
T_\Sigma:=I+JH,
\qquad J_\sigma v:=\sigma\times v.
\]
The operator $T_\Sigma$ is the operator denoted
by $\bar\partial_\Sigma$ in
\cite[Definition 5.5 \& the subsequent discussion]{Lo11}, and it is elliptic and formally self-adjoint.
We use the notation $T_\Sigma$ to distinguish
it from the Dolbeault operators introduced in
Section \ref{sec: complex}.

\begin{theorem}\label{thm: associative}
Every regular associative cone $C^3\subset\BR^7$
satisfies
\begin{equation}\label{eq: ASgap}
d_0(C)=
\dist\left(\frac12,\Spec(T_\Sigma)\right)^2,
\qquad 0\le d_0(C)\le\frac14.
\end{equation}
In particular, $C$ is strictly stable if and only
if $\frac12\notin\Spec(T_\Sigma)$. Furthermore,
the critical normal Jacobi space can be identified
with $\ker(T_\Sigma-\frac12 I)$.
\end{theorem}
\begin{proof}
We argue as in the preceding cases. By \eqref{eq: ASvariation}, Theorem \ref{thm: main} applies with $\mathcal{D}_C=D_{\rm{as}}$. Since $a=1/2$, the polar form of $D_{\rm{as}}$ \cite[\S5, eq. (22)]{Lo11} gives
\[
D_{\rm{as}}(r^{-1/2}v)=r^{-3/2}J\left(\frac12 I-T_\Sigma\right)v,
\]
so the critical indicial operator is $B=J(\frac12 I-T_\Sigma)$. Since $J$ is a fiberwise isometry and $T_\Sigma$ is elliptic and formally self-adjoint, we have
\[
J_\Sigma=B^\ast B=\left(T_\Sigma-\frac12 I\right)^2,
\]
whose least eigenvalue is $\dist(\frac12,\Spec(T_\Sigma))^2$ and whose kernel is $\ker(T_\Sigma-\frac12 I)$. The upper bound $d_0(C)\le1/4$ is Lemma \ref{lem: translation}.
\end{proof}

Suppose now that $C^4\subset\BR^8$ is a regular Cayley
cone with link $\Sigma\subset\BS^7$. From Section \ref{sec: cayley}, $\Sigma$ is associative
with respect to the standard nearly parallel
$G_2$-structure on $\BS^7$. Again, strict
stability is governed by the spectrum of
a first-order operator on the link. For
$v\in\Gamma(N\Sigma)$, define
\[
D_\Sigma v:=
\sum_{j=1}^3 e_j\times_\sigma
\nabla^\perp_{e_j}v,
\]
where $\{e_j\}_{j=1}^3$ is a local orthonormal
tangent frame for $\Sigma$ and $\times_\sigma$
is the cross product introduced in Section~\ref{sec: cayley}.
The operator $D_\Sigma$ is elliptic and
formally self-adjoint \cite[Lemma 3.7]{Ka17}.

\begin{theorem}\label{thm: Cayley}
Every regular Cayley cone $C^4\subset\BR^8$
satisfies
\begin{equation}\label{eq: Cayleygap}
d_0(C)=\dist(1,\Spec(D_\Sigma))^2,
\qquad 0\le d_0(C)\le1.
\end{equation}
Thus, $C$ is strictly stable if and
only if $1\notin\Spec(D_\Sigma)$. Furthermore,
the critical normal Jacobi space can be
identified with $\ker(D_\Sigma-I)$.
\end{theorem}
\begin{proof}
By \eqref{eq: CAvariation}, Theorem \ref{thm: main} applies with $\mathcal{D}_C=D_{\rm{cay}}$. Define the bundle map
\[
S:N\Sigma\longrightarrow F_C|_\Sigma,
\qquad
Sv:=2P_7(\sigma^\flat\wedge v^\flat).
\]
Due to the formula for $P_7$ in Section \ref{sec: calibrations}, $S$ is a fiberwise isometry:
\[
|Sv|^2=4\langle P_7(\sigma^\flat\wedge v^\flat),\sigma^\flat\wedge v^\flat\rangle
=|\sigma^\flat\wedge v^\flat|^2+\varphi_{\rm{cay}}(\sigma,v,\sigma,v)=|v|^2.
\]
Since $a=1$, the polar form of $D_{\rm{cay}}$ can be obtained directly (compare \cite[Proposition 4.1, eqs.~(4.5)--(4.6)]{Moore}). Indeed, for $e\in T_\sigma\Sigma$ and $w,z\in N_\sigma\Sigma$,
\[
 \langle 2P_7(e^\flat\wedge w^\flat),Sz\rangle
 =\varphi_{\rm cay}(e,w,\sigma,z)
 =\langle e\times_\sigma w,z\rangle.
\]
Both $2P_7(e^\flat\wedge w^\flat)$ and $S(e\times_\sigma w)$ lie in $(F_C)_\sigma$, so they agree. The radial derivative contributes $-Sv$ at $r=1$. Thus,
\[
D_{\rm{cay}}(r^{-1}v)=r^{-2}S(D_\Sigma-I)v,
\]
so the critical indicial operator is $B=S(D_\Sigma-I)$. Using again that $S$ is a fiberwise isometry and $D_\Sigma$ is elliptic and formally self-adjoint, we have
\[
J_\Sigma=B^\ast B=(D_\Sigma-I)^2,
\]
whose least eigenvalue is $\dist(1,\Spec(D_\Sigma))^2$ and whose kernel is $\ker(D_\Sigma-I)$. The upper bound $d_0(C)\le1$ is again due to Lemma \ref{lem: translation}.
\end{proof}

We bundle applications of Theorem \ref{thm: associative} and Theorem \ref{thm: Cayley} together.

\subsubsection{Applications.}
Recall from Section \ref{sec: as-co} that a special Lagrangian
cone $C^3\subset\BC^3$ with phase zero is also
associative when regarded as a cone in
$\BR\oplus\BC^3$. By Lemma \ref{lem: inclusion}
and Theorem \ref{thm: SL}, such a cone is strictly
stable if and only if $3/4$ is not an eigenvalue
of the scalar Laplacian on its link. Hence,
the Harvey--Lawson cone $C_{\rm{HL}}^3$ regarded
as an associative cone satisfies
\[
d_0(C_{\rm{HL}}^3) = 1/4.
\]
This shows us that the upper bound in \eqref{eq: ASgap} is
sharp, even amongst regular associative cones
with isolated singularities.

\begin{remark}
The relationship between the scalar spectrum
of the link of a special Lagrangian cone
$C^3\subset\BC^3$ and the spectrum of $T_\Sigma$
can also be seen from the computations in
\cite[Corollary 3.31]{Be26}.
At the critical homogeneity $\lambda = -a = -1/2$, Bera's formula identifies $\ker(T_\Sigma - \frac{1}{2})$
with the scalar eigenspace at $(1-a)(2-a) = 3/4$.
\end{remark}

Another class of strictly stable regular
associative cones is obtained from
pseudoholomorphic curves in $\BS^6$ with
null torsion (see
\cite[\S3.3]{Mad22}).\footnote{A pseudoholomorphic curve in $\BS^6$ is said
to have null torsion if its torsion, in the sense of
Bryant, vanishes identically. Equivalently, its
binormal Gauss map into the complex quadric in
$\mathbb{CP}^6$ is holomorphic
(e.g. see \cite[Proposition 3.1]{Mad22}).}

\begin{corollary}\label{cor: ASnulltorsion}
Let $C^3\subset\BR^7$ be a regular associative
cone whose link $\Sigma\subset\BS^6$ has null
torsion. Then $C$ is strictly stable and
$d_0(C)=1/4$.
\end{corollary}
\begin{proof}
By \cite[\S1.3, immediately before eq.
(1.4)]{Mad22}, which extends a result of Ejiri \cite{Ej83}, the least eigenvalue of the
spherical normal Jacobi operator of $\Sigma$
is $-2$. Since $a=1/2$ in the associative
case, the least eigenvalue of $J_\Sigma$ is
therefore
\[
d_0(C)=-2+2+ 1/4= 1/4.
\]
The strict stability conclusion follows from
Theorem \ref{thm: main}.
\end{proof}
\begin{remark}\label{cor: AS-curvature}
Let $C^3\subset\BR^7$ be a regular associative
cone with connected link $\Sigma\subset\BS^6$ of
genus zero. By a theorem of Bryant
\cite[Theorem 4.6]{Bry82}
(see also \cite[\S3.2.3]{Mad22}), every
pseudoholomorphic curve of genus zero in $\BS^6$
is either totally geodesic or has null torsion.
Thus, Example \ref{ex: flatcones} and Corollary
\ref{cor: ASnulltorsion} show that $C$ is strictly
stable and $d_0(C)=1/4$. By the Gauss--Bonnet
Theorem, this holds, for example, if
$\int_\Sigma K_\Sigma\,d\vol_\Sigma>0$.
\end{remark}

\begin{remark}
Note that the existence of a non-strictly stable regular associative cone is unclear (see Question \ref{q: n3}). However, the stability constants of strictly stable
regular associative cones can be arbitrarily
small (see Corollary \ref{cor: ASfailure}).
\end{remark}

From Section \ref{sec: cayley}, complex surfaces
and special Lagrangian submanifolds with phase
zero in $\BC^4$ are Cayley. Moreover, under
the identification $\BR^8\simeq\BR\oplus\BR^7$,
a coassociative submanifold of $\BR^7$ can be
regarded as a Cayley submanifold of $\BR^8$.
Thus, many examples of strictly stable and
non-strictly stable regular Cayley cones can
be obtained from the preceding sections, as in the associative case.

\begin{corollary}\label{cor: Cayley-inclusions}
The following hold:
\begin{itemize}
\setlength{\itemsep}{3pt}
    \item[(i)] A regular complex cone
    $C^2\subset\BC^4$, regarded as a Cayley
    cone, is strictly stable if and only if
    \[
    H^0(X,\mathcal N\otimes\CO_X(-2))=\{0\},
    \]
    where $X$ is the projectivization of $C$
    and $\mathcal N$ is its holomorphic normal
    bundle in $\mathbb{CP}^3$.

    \item[(ii)] A regular special Lagrangian cone
    $C^4\subset\BC^4$, regarded as a Cayley
    cone after fixing its constant phase,
    is strictly stable if and only if
    $b_1(\Sigma)=0$.

    \item[(iii)] The inclusion of a regular
    coassociative cone $C^4\subset\BR^7$
    in $\BR\oplus\BR^7$, regarded as a
    Cayley cone, preserves its stability
    constant.
\end{itemize}
\end{corollary}
\begin{proof}
Since the second variation of the area
integral is independent of the calibration,
the first two conclusions follow from the
corresponding results in Sections \ref{sec: complex} and \ref{sec: SL}.
The third conclusion follows directly from
Lemma \ref{lem: inclusion}.
\end{proof}

\begin{example}
The following are consequences of Corollary
\ref{cor: Cayley-inclusions}:
\begin{enumerate}
\setlength{\itemsep}{3pt}
    \item The affine cone over the twisted cubic in
    $\mathbb{CP}^3$ is strictly stable as a Cayley cone.

    \item The Harvey--Lawson cone $C_{\rm HL}^4$
    is not strictly stable as a Cayley cone.

    \item The Lawson--Osserman cone $C_{\rm{LO}}$ satisfies
    $d_0(C_{\rm LO})=1/4$ as a Cayley cone.

    \item The standard complex quadric cone
    $C_F^{2,2}$ satisfies $d_0(C_F^{2,2})=0$
    as a Cayley cone.
\end{enumerate}
Both bounds in \eqref{eq: Cayleygap} are sharp:
the upper bound is attained by a Cayley plane, while
the lower bound is attained by the standard complex
quadric cone $C_F^{2,2}$. Moreover, although $b_1(\Sigma)=0$ characterizes strict
stability for Cayley cones arising from special Lagrangian
cones in $\mathbb C^4$, it is not sufficient for general
Cayley cones.
\end{example}

\subsubsection{Failure of a lower bound.}
Due to the degenerating 3D special Lagrangian examples, we cannot obtain a uniform positive
lower bound for $d_0(C)$ amongst strictly stable
regular associative cones with fixed link topology.

\begin{corollary}\label{cor: ASfailure}
There exists a sequence of strictly stable
regular associative cones $C_N^3\subset\BR^7$
with links diffeomorphic to $\mathbb T^2$
such that
\[
0<d_0(C_N)=O(N^{-2}).
\]
\end{corollary}

\begin{proof}
Let $C_N^3\subset\BC^3$ denote the sequence
of strictly stable regular special Lagrangian
cones constructed in Section \ref{sec: degenerate}. After
fixing their constant phases, we regard these
cones as associative cones in $\BR\oplus\BC^3$.
By Lemma \ref{lem: inclusion}, the stability
constants are unchanged under this inclusion.
Thus, the conclusion follows from the
corresponding result in the special Lagrangian
case.
\end{proof}

Likewise, we cannot obtain a
uniform positive lower bound for $d_0(C)$
amongst strictly stable regular Cayley
cones with fixed link topology.
\begin{corollary}\label{cor: Cayleyfailure}
There exists a family of strictly stable
regular Cayley cones $C_\kappa^4\subset\BR^8$
with links diffeomorphic to $\BS^3/\BZ_3$
such that
\[
0<d_0(C_\kappa)=O((\log\kappa)^{-2})
 \text{ as } \kappa\rightarrow\infty.\]
\end{corollary}

\begin{proof}
Let $C_\kappa^4\subset\BC^4$ denote the
family of strictly stable regular special
Lagrangian cones from the proof of 
Proposition \ref{prop: SL4failure}. After fixing their constant
phases, we regard these cones as Cayley
cones in $\BR^8$. Since the second variation
of the area integral is independent of the
calibration, the conclusion follows from
the corresponding estimate in the special
Lagrangian case.
\end{proof}

\begin{remark}
Alternatively, the failure of a uniform
positive lower bound for $d_0(C)$ in the
Cayley case follows by regarding the family
of strictly stable complex cones over
projective linear images of the twisted
cubic constructed in Section \ref{sec: complex} as Cayley
cones. 
\end{remark}

\subsection{General ambients}\label{sec: general ambients}
We briefly discuss the extent to which the results of this
section hold in more general ambients. Suppose that
$M=C(Y)$ is a metric cone equipped with a parallel
calibration $\varphi$ belonging to one of the five classes
considered above. The natural ambients in these settings
are K\"ahler, Calabi--Yau, $G_2$, and $\operatorname{Spin}(7)$ cones
(see \cite{Joyce07,Bar93}).
Set $X:= r \partial_r$. Since $\nabla^M X=I$, a parallel $k$-form
$\varphi$ on $M$ satisfies
\[
    \mathcal{L}_{X}\varphi=k\varphi \qquad \Longrightarrow \qquad
    \delta_\mu^*\varphi=\mu^k\varphi,
\]
where $\mathcal{L}_X$ is the Lie derivative in the direction $X$ and homogeneity follows by solving the ODE. Thus, by Theorem~\ref{thm: excess} every regular
$\varphi$-calibrated cone in $M$ has a Mellin
representation.

\subsubsection{Complex cones}
Suppose $M^{2m}=C(Y)$ is a K\"ahler cone and
$C^n\subset M$ is a regular complex cone, where $n$
denotes the complex dimension. The computation in
Lemma~\ref{lem: CJsig} is unchanged,
where $\xi:=JX|_{r=1}$ is now the Reeb
field of the Sasakian manifold $Y$. Setting $a=n-1$, we obtain
\[
    J_\Sigma=-(K_\xi+aJ)^2+\frac12 \mathscr{D}_\mathcal{H}^*\mathscr{D}_\mathcal{H}.
\]
Therefore, the critical normal Jacobi space is
identified with
\[
    \ker(K_\xi+aJ)\cap\ker \mathscr{D}_{\mathcal{H}}.
\]
This characterization does not require the Reeb flow
to be periodic.

If the Sasakian structure is regular or quasi-regular,
the arguments of Section~\ref{sec: Dol}
carry over upon replacing the Hopf projection by the
projection onto the K\"ahler quotient of $Y$
(cf.\ \cite{BG08}). More precisely, suppose the Reeb
flow has common period $P$, let $X$ denote the quotient
of $\Sigma$, and let $\mathcal{L}$ denote the
holomorphic line bundle whose unit circle bundle is
$\Sigma$ (interpreted in the orbifold sense when
necessary). Writing $\mathcal{N}$ for the holomorphic
normal bundle of $X$ in the quotient of $Y$, the weight-$q$ fields (of weight $q-1$ with respect
to the induced circle action) correspond to sections of
\[
    E_q:=\mathcal{N}\otimes\mathcal{L}^{1-q},
    \qquad q\in\mathbb Z.
\]
Since
\[
    K_\xi=\mathcal{L}_\xi^\perp+J,
\]
the restriction of $J_\Sigma$ to this weight space is
\[
    J_\Sigma|_{E_q}
    =\left(n+\frac{2\pi(q-1)}{P}\right)^2I
      +2\Box_q.
\]
This implies that, when $P=2\pi$, strict stability is
equivalent to the vanishing of $H^0(X,\mathcal{N}\otimes\mathcal{L}^{n})$,
as in the Euclidean setting. The estimates for complex
hypercones in Section~\ref{sec: Chyper}
depend on the geometry of the projective space and
require additional hypotheses in this generality.

\subsubsection{Special Lagrangian and coassociative cones}
The second variation identities of McLean
\cite{Mc98} hold for special Lagrangian submanifolds
of Calabi--Yau manifolds and coassociative submanifolds
of manifolds with torsion-free $G_2$-structures.
Under the corresponding identifications of normal
sections with differential forms, the computations
in Sections~\ref{sec: SL} and~\ref{sec: coassociative}
are intrinsic to the metric on the cone. Thus, for
special Lagrangian cones the formula
\[
    d_0(C)=\min\left\{
        \frac{n^2}{4},
        \inf_{\lambda\in S_0}
            \big(\sqrt{\lambda+a^2}-1\big)^2,
        \inf_{\nu\in S_1^{cc}}(\nu+b^2)
    \right\}
\]
holds, where $a=(n-2)/2$ and $b=(n-4)/2$.
In particular, the strict stability characterizations
for $n\geq3$, as well as the dimensional lower bound
and its equality case for $n\geq5$, remain valid.

Likewise, for coassociative cones we have
\[
    d_0(C)=\min\left\{
        1+\lambda_1(\Sigma),
        \dist\big(-1,\Spec(\operatorname{curl}_\Sigma)\big)^2
    \right\},
\]
where $\lambda_1(\Sigma)$ is the least positive
eigenvalue of the scalar Laplacian and the curl
operator acts on coclosed $1$-forms, with the
orientation convention of Section~\ref{sec: coassociative}.
Hence, the characterization of strict
stability and the critical nullity are unaffected.
\begin{remark}
Note that the Euclidean upper bound
$d_0(C)\leq a^2$ was used in Sections~\ref{sec: SL}
and~\ref{sec: coassociative} to discard the spectral
contributions $n^2/4$ and $1+\lambda_1(\Sigma)$,
respectively. This accounts for the slightly different
formulas above. In general, the availability of such
an upper bound depends on the geometry of the ambient cone.
\end{remark}

\subsubsection{Associative and Cayley cones}
In the associative and Cayley settings, $Y$ carries a nearly K\"ahler or
nearly parallel $G_2$-structure, respectively
(cf.\ \cite{Bar93}). The second variation identities
of L\^e--Van\v{z}ura \cite{LV17} still hold,
and the computations of the critical indicial
operators in Section~\ref{sec: AC}
carry over upon using the cross products induced
by the corresponding parallel structures on $M$.
Precisely, for associative cones we replace
$\sigma\times(\cdot)$ by its intrinsic counterpart
$\partial_r\times(\cdot)$ at $r=1$ in the definition
of $T_\Sigma$, since $\sigma=\partial_r$ in the
Euclidean setting. For Cayley cones, we use the cross product of the
nearly parallel $G_2$-structure on $Y$ in the
definition of $D_\Sigma$
(cf. \cite[Proposition 4.1, eq. (4.6)]{Moore}).
The corresponding identities
\[
    J_\Sigma=(T_\Sigma-\tfrac12 I)^2,
    \qquad
    J_\Sigma=(D_\Sigma-I)^2,
\]
continue to hold. This means that the strict stability criteria,
critical nullities, and spectral distance formulas
hold in these settings as well.

\section{A uniform gap for minimal hypercones}\label{sec: gap}

To conclude, we prove Theorem \ref{thm: uniform gap intro}. Throughout this section,
$C^n\subset\BR^{n+1}$ is a regular minimal hypercone with link
$\Sigma^{n-1}\subset\BS^n$, $n\geq3$. We do not assume that $C$ is stable.
By Frankel's theorem \cite{Fra66}, $\Sigma$ is connected. Moreover, since
$\Sigma$ is embedded, it separates $\BS^n$ into two components. Fix one
such component $\Omega$ and let $\nu$ be the outward unit normal to
$\Sigma=\partial\Omega$. We write $x$ for the position vector,
$A:=A_\Sigma$ for the shape operator with respect to $\nu$, and
$S:=|A|^2$. Thus, $D_X\nu=-AX$, where $D$ is the Euclidean connection.

Identifying normal sections with functions via $\nu$, we have
\[
    -L_\Sigma=-\Delta_\Sigma-S,\qquad
    d_0(C)=a^2+\mu_1,\qquad
    \delta(C)=-(n-1)-\mu_1,
\]
where $\mu_1$ is the least eigenvalue of $-L_\Sigma$. Recall that
$\delta(C)\geq0$ unless $C$ is a hyperplane \cite[Lemma 6.1.7]{Sim68},
and equality holds precisely for the Lawson cones \cite{Wu93,Per02}.

We begin by proving the two identities stated in the introduction.
The second gives an estimate for the average of $|\nabla A|^2$ in terms
of $\delta(C)$. As we will see, this also gives an estimate for the
average of $(S-(n-1))^2$. The difficulty is that the links in question
need not satisfy any a priori area bound. To obtain such a bound, we
first show that when $\delta(C)$ is small, the unit normal to $\Sigma$
is close in an averaged sense to the restriction of a linear map.
The choice of this map is motivated by the following observation.
On the Clifford hypersurface $\Sigma_{p,q}$ of Example \ref{ex: lawsoncones},
we may choose
\[
    \nu(x_1,x_2)=\left(\sqrt{q/p}\,x_1,-\sqrt{p/q}\,x_2\right).
\]
The normal extends linearly to $\BR^{n+1}$, and the
associated foliation of the sphere allows us to compare the area
of $\Sigma$ with that of a single Clifford hypersurface.

\subsection{The gap identities}\label{subsec: gap-formula}
Let $\phi_1$ be a positive first eigenfunction of $-L_\Sigma$.
Such a function exists and is unique up to scaling, by the simplicity of the first eigenvalue.
We write \[\fint_\Sigma f:=|\Sigma|^{-1}\int_\Sigma f\]
for the average of $f$ over $\Sigma$.

\begin{proposition}\label{prop: gap-identities}
We have
\begin{equation}\label{eq: gap-formula}
    \delta(C)=\fint_\Sigma(S-(n-1))+\fint_\Sigma|\nabla\log\phi_1|^2
\end{equation}
and
\begin{equation}\label{eq: gap-simons}
    \delta(C)\int_\Sigma S
    =\int_\Sigma\big(|\nabla A|^2-|\nabla|A||^2\big)
    +\int_\Sigma\phi_1^2\big|\nabla(|A|/\phi_1)\big|^2.
\end{equation}
\end{proposition}

\begin{proof}
Writing $v=\phi_1 w$ and using that
\[|\nabla v|^2 = \langle \nabla \phi_1, \nabla(\phi_1 w^2) \rangle + \phi_1^2 |\nabla w|^2,\]
 along with integration  by parts and that $\phi_1$ solves the eigenvalue equation for $\mu_1$, we obtain
\begin{align}\label{eq: gsi-link}
    \int_\Sigma\big(|\nabla v|^2-Sv^2\big)
    &= \int_\Sigma -L_\Sigma \phi_1 \cdot \phi_1 w^2 + \int_\Sigma \phi_1^2|\nabla w|^2 \nonumber \\
    &=\mu_1\int_\Sigma v^2+\int_\Sigma\phi_1^2|\nabla w|^2.
\end{align}
By approximation,
\eqref{eq: gsi-link} holds for every $v\in W^{1,2}(\Sigma)$. Since $\phi_1 > 0$, we may take $w = \phi_1^{-1}$ (so $v \equiv 1$). Substituting into \eqref{eq: gsi-link}, we get 
\[-\int_\Sigma S = \mu_1|\Sigma| + \int_\Sigma |\nabla \log \phi_1|^2.\]
Now, $\mu_1 = -(n-1) - \delta(C)$, so we may substitute this value for $\mu_1$ in the preceding identity, re-arrange terms, and divide by $|\Sigma|$ to obtain \eqref{eq: gap-formula}. This is Perdomo's
identity \cite[\S3, eq.~(3.1)]{Per02}, obtained there by integrating
$\Delta_\Sigma\log\phi_1$.\footnote{Note that the least eigenvalue considered
in \cite{Per02} is that of $\mathcal J_{\Sigma\subset\BS^n}$, and
hence equals $\mu_1-(n-1)$ in our notation.}

Next, taking $v=|A|$ in \eqref{eq: gsi-link} gives
\begin{equation}\label{eq: sub1}
      \int_\Sigma|\nabla|A||^2-\int_\Sigma S^2
    =\mu_1\int_\Sigma S+
    \int_\Sigma\phi_1^2\big|\nabla(|A|/\phi_1)\big|^2.
\end{equation}
On the other hand, integrating Simons' identity
$\frac12\Delta_\Sigma S=|\nabla A|^2+(n-1)S-S^2$
\cite[\S5]{Sim68}, using the divergence theorem on the Laplace term, we have
\begin{equation}\label{eq: simons-avg}
    \int_\Sigma S^2=\int_\Sigma|\nabla A|^2+(n-1)\int_\Sigma S.
\end{equation}
Substituting this into \eqref{eq: sub1}, expressing $\mu_1$ in terms of $\delta(C)$, and re-arranging terms proves \eqref{eq: gap-simons}.
\end{proof}

\begin{remark}
The last term in \eqref{eq: gap-formula} vanishes if and only if
$S$ is constant. 
\end{remark}

We will use the refined Kato inequality of Schoen, Simon, and Yau
\cite{SSY75} and the first eigenvalue estimate of Choi and Wang
\cite{CW83}. In our notation, these read
\begin{equation}\label{eq: link-estimates}
    |\nabla A|^2\geq\frac{n+1}{n-1}|\nabla|A||^2
    \quad\text{a.e. on }\Sigma,\qquad
    \lambda_1(-\Delta_\Sigma)\geq\frac{n-1}{2},
\end{equation}
where $\lambda_1(-\Delta_\Sigma)$ denotes the first positive eigenvalue.
The first inequality uses only that $A$ is a trace-free Codazzi tensor.
It is important for the second that $\Sigma$ is embedded.

\begin{corollary}[Simons, Wu, Perdomo]\label{cor: swp}
If $C$ is not a hyperplane, then $\delta(C)\geq0$ with equality
if and only if $C$ is a Lawson cone.
\end{corollary}
\begin{proof}
By \eqref{eq: gap-simons} and \eqref{eq: link-estimates},
\begin{equation}\label{eq: cor5.3}
    \delta(C)\int_\Sigma S\geq\frac{2}{n+1}\int_\Sigma|\nabla A|^2.
\end{equation}
Since \[\int_\Sigma S>0,\] we divide by this term to get $\delta(C)\geq0$. If $\delta(C) = 0$,
then $A$ is parallel. It follows that $S$ is constant and
\eqref{eq: simons-avg} gives $S=n-1$. Hence, $\Sigma$ is a Clifford
hypersurface by the rigidity theorem of Chern, do Carmo, and Kobayashi
and, independently, Lawson \cite{CdCK70,Law69}. The converse is Example \ref{ex: lawsoncones}.
\end{proof}

\begin{lemma}\label{lem: pinching}
Suppose $C$ is not a hyperplane and $\delta(C)\leq1$. Then
\[
    \fint_\Sigma|\nabla A|^2\leq\frac{n(n+1)}2\,\delta(C),\qquad
    \mathcal E(\Sigma):=\fint_\Sigma(S-(n-1))^2\leq6n^2\,\delta(C).
\]
\end{lemma}
\begin{proof}
Set 
\[\delta:=\delta(C), \qquad \gamma:=\fint_\Sigma S.\] By
\eqref{eq: gap-formula}, we know $0<\gamma\leq n-1+\delta\leq n$. Then \eqref{eq: cor5.3} and the refined Kato inequality in \eqref{eq: link-estimates} give
\begin{equation}\label{eq: bound2}
    \fint_\Sigma|\nabla A|^2\leq\frac{n+1}{2}\delta\gamma,\qquad
    \fint_\Sigma|\nabla|A||^2\leq\frac{n-1}{2}\delta\gamma.
\end{equation}
Since $\gamma \leq n$, the first target estimate is proved. To prove the second, observe that by
\eqref{eq: simons-avg}
\begin{align}
    \mathcal E(\Sigma)&=\fint_\Sigma|\nabla A|^2+(n-1)(n-1-\gamma),
         \label{eq: mean-error}\\
    \fint_\Sigma(S-\gamma)^2&=\fint_\Sigma|\nabla A|^2+\gamma(n-1-\gamma).
         \label{eq: variance}
\end{align}
Subtracting \eqref{eq: mean-error} and \eqref{eq: variance}, we obtain
\[\CE(\Sigma) = \fint_\Sigma (S - \gamma)^2  + (n-1-\gamma)^2.\]
It follows that, since
\begin{equation}\label{eq: divide}
    \gamma(n-1 - \gamma) \leq \fint_\Sigma(S-\gamma)^2,
\end{equation}
it suffices to prove the desired bound for the variance of $S$ (i.e. the LHS of \eqref{eq: variance}).

Set $h:=\fint_\Sigma|A|$ and $f:=|A|-h$. Since $f$ has mean zero, the Poincar\'e inequality, the eigenvalue bound \eqref{eq: link-estimates}, and the second inequality in \eqref{eq: bound2} show
\[
    \fint_\Sigma f^2\leq\frac2{n-1}\fint_\Sigma|\nabla f|^2
    \leq\delta\gamma.
\]
Using $f$ as a test function in \eqref{eq: gsi-link}, together with $\mu_1=-(n-1)-\delta$ and $\delta\leq1$, we also have
\[
    \fint_\Sigma Sf^2\leq\fint_\Sigma|\nabla f|^2
    +(n-1+\delta)\fint_\Sigma f^2\leq\frac{3n-1}{2}\delta\gamma.
\]
Since $\gamma$ is the average of $S$, $S-h^2=(|A|+h)f$, and $h^2\leq\gamma$, we have
\[
    \fint_\Sigma(S-\gamma)^2\leq\fint_\Sigma(S-h^2)^2
    \leq2\fint_\Sigma Sf^2+2\gamma\fint_\Sigma f^2
    \leq(5n-1)\delta\gamma.
\]
Dividing by $\gamma$ in \eqref{eq: variance} shows
$n-1-\gamma\leq(5n-1)\delta$. Substituting this into \eqref{eq: mean-error} yields the desired estimate.
\end{proof}

\subsection{The normal to a Clifford hypersurface}\label{subsec: cartan}
For $p,q\geq1$ with $p+q=n-1$, let $K$ be a symmetric endomorphism
of $\BR^{n+1}$ with eigenvalues
\[
    \kappa_1=-\sqrt{q/p},\qquad \kappa_2=\sqrt{p/q}
\]
of multiplicities $p+1$ and $q+1$, respectively. We will call $K$ a
\emph{Clifford matrix of type $(p,q)$}. Since
$p\kappa_1+q\kappa_2=0$ and $\kappa_1\kappa_2=-1$, we have
\begin{equation}\label{eq: clifford-matrix}
    \tr K=\kappa_1+\kappa_2,\qquad K^2=(\tr K)K+I.
\end{equation}
Decomposing $\BR^{n+1}$ orthogonally by the eigenspaces of $K$, we see that 
\[
    P_K:=\{x\in\BS^n:\langle Kx,x\rangle=0\} = \Sigma_{p,q}.
\]
By \eqref{eq: clifford-matrix},
$|Kx|=1$ on $P_K$. Choosing $\nu=-Kx$ (so that $\nu\perp P_K$), we obtain
\[
    K|_{TP_K}=A,\qquad Kx=-\nu,\qquad K\nu=-x+(\tr K)\nu.
\]
Since \[A^2=(\tr K)A+I \text{ on } TP_K,\] multiplying by $A$ and taking
the trace gives $\tr K=\tr(A^3)/S$. Thus, we can recover $K$ at any
point of $P_K$ from $x$, $\nu$, and $A$ alone.

Suppose now that $\Sigma \subset \BS^n$ is a closed minimal hypersurface (not necessarily Clifford) with $A$ its shape operator and $\nu$ its outward unit normal in $\BS^n$. At each $x \in \Sigma$, we have the orthogonal decomposition
\begin{equation}\label{eq: orthogonal}
    \BR^{n+1} = T_x\Sigma \oplus \BR x \oplus \BR \nu_x.
\end{equation}

Then every ambient vector field $W$ in $\BR^{n+1}$ along $\Sigma$ can be written 
\[W = Y + c_1 x + c_2 \nu, \qquad Y \in T \Sigma,\]
where the $c_i$ are functions on $\Sigma$. We can therefore extend $A$ to ambient vector fields $W$ along $\Sigma$ by setting 
$AW := AY$. We again let $S = |A|^2$ and set $\tau := \tr(A^3)/S$ on $\{S > 0\}$. Define the matrices
\[
    \mathcal M:=A-x\otimes\nu-\nu\otimes x+\tau\,\nu\otimes\nu,
    \qquad
    \mathcal U := A^2-\tau A-I_{T\Sigma}.
\]
Here, $(u\otimes v)w=\langle v,w\rangle u$ and $I_{T\Sigma}$ is
extended by zero on $\Span\{x,\nu\}$. We use the induced
Hilbert--Schmidt norms. If $\Sigma$ is a Clifford hypersurface $P_K$ with
unit normal $\nu=-Kx$, then the preceding identities
give $\mathcal M\equiv K$ and $\mathcal U\equiv0$.

The purpose of introducing $\mathcal M$ is to recover
the constant matrix defining a Clifford hypersurface
from its local geometric data. The construction allows us to study the proximity of a minimal submanifold in $\BS^n$ to a Clifford
hypersurface by estimating the variation of
$\mathcal M$. This is achieved by its relation to $\mathcal{U}$, which measures the failure of the principal curvatures for $\Sigma$ to satisfy the Clifford quadratic equation
\[\kappa^2 - \tau \kappa - 1 = 0\]
determined by the identity for $K^2$.
\begin{lemma}\label{lem: clifford-matrix}
Let $\Sigma \subset \BS^n$ be a closed minimal hypersurface. On $\{S>0\}$, we have 
\[\mathcal Mx=-\nu, \qquad \tr\mathcal M=\tau, \qquad \mathcal M^2-(\tr\mathcal M)\mathcal M-I= \mathcal U.\]
Furthermore,
\[
    |D\mathcal M|^2=|\nabla A|^2+2|\mathcal U|^2+|\nabla\tau|^2.
\]
\end{lemma}
\begin{proof}
The first three identities follow from writing $\mathcal{M}$ as a matrix with respect to an orthonormal frame adapted to the decomposition \eqref{eq: orthogonal}. To see this, write 
\begin{equation*}
    \mathcal{M} = \begin{pmatrix}
                    A\lvert_{T\Sigma} & 0 & 0 \\
                    0 & 0 & -1 \\
                    0 & -1 & \tau
                \end{pmatrix},
                \qquad A = \begin{pmatrix}
                                A \lvert_{T\Sigma} & 0 & 0 \\
                                0 & 0 & 0 \\
                                0 & 0 & 0
                            \end{pmatrix}.
\end{equation*}
The first set of identities can now be computed directly using the matrix representations above, so we focus on computing the norm squared of $D \mathcal{M}$. 

Let $X\in T\Sigma$.
Differentiating $\mathcal Mx=-\nu$ and
$\mathcal M\nu=-x+\tau\nu$, using the product rule and that $D_X x = X$ and $D_X \nu = - AX$, we obtain
\[
    (D_X\mathcal M)x=0,\qquad
    (D_X\mathcal M)\nu = \mathcal U X+(X\tau)\nu.
\]
For $Y\in T\Sigma$, the tangential part of $(D_X\mathcal M)Y$
is $(\nabla_X A)Y$. Since $D_X\mathcal M$ is symmetric, this gives
\[
    D_X\mathcal M=\nabla_X A+ \mathcal UX\otimes\nu
    +\nu\otimes \mathcal U X+(X\tau)\nu\otimes\nu,
\]
where $\nabla_X A$ is extended by zero to $\Span\{x, \nu\}$. The result now follows easily, as the four summands are
orthogonal.
\end{proof}

We need to estimate $\mathcal U$. Recall that
the Ricci identity for the shape operator gives 
\begin{equation}\label{eq: ricci}
    (\nabla^2_{X,Y}A-\nabla^2_{Y,X}A)Z
    = [R(X,Y),A]Z, \qquad X,Y,Z \in \Gamma(T\Sigma),
\end{equation}
where $R$ is the curvature tensor of $\Sigma$ and
\[\nabla^2_{X,Y}A:=\nabla_X\nabla_Y A
-\nabla_{\nabla_XY}A.\] 
Let $R_A(X,Y)$ represent the operator on the LHS of \eqref{eq: ricci}. On the other hand, the Gauss equation for a hypersurface in $\BS^n$ gives
\begin{equation}\label{eq: Gauss}
    R(X,Y)=X\wedge Y+AX\wedge AY, \qquad u\wedge v:=u\otimes v-v\otimes u,
\end{equation}
where $u \wedge v$ is the
skew-symmetric endomorphism given by
\[
    (u\wedge v)Z
    =\langle v,Z\rangle u-\langle u,Z\rangle v.
\]
Choosing an orthonormal frame
$\{e_i\}_{i=1}^{n-1}$ for which $Ae_i=\kappa_i e_i$ (i.e. $A$ is diagonal), we obtain
\[
    R(e_i,e_j)e_j=(1+\kappa_i\kappa_j)e_i,
    \qquad i\neq j.
\]
Plugging this into the Ricci identity \eqref{eq: ricci}, we get
\[
    R_A(e_i,e_j)e_j
    =(\kappa_j-\kappa_i)(1+\kappa_i\kappa_j)e_i.
\]
If $A$ is parallel, the left-hand side vanishes so that
\[
    (\kappa_i-\kappa_j)(1+\kappa_i\kappa_j)=0, \qquad \forall i,j.
\]
This is the
relation occurring in Cartan's identity for
hypersurfaces with two distinct principal curvatures
\cite{Car38}. 

Note that, in our setting, we cannot assume that $A$ is
parallel. Thus, the strategy is to use the Ricci identity to
obtain an integral estimate for $\mathcal U$ in
terms of $\nabla A$. This will allow us to argue by contradiction in the proof of Theorem \ref{thm: uniform gap intro} using Lemma \ref{lem: pinching}. To obtain the estimate, we localize to the region where $S$
is bounded above and away from zero. Fix
\[
    \chi\in C_c^\infty
    \left(\frac{n-1}{2},2(n-1)\right)
\]
with $0\leq\chi\leq1$ and $\chi=1$ on
$[\frac34(n-1),\frac32(n-1)]$. By abuse of notation,
we will write $\chi$ for $\chi(S)$ and extend products
involving this cutoff by zero across $\{S=0\}$.
Throughout the proof, $c_n$ denotes a positive
constant depending only on $n$, which may change
from line to line.

\begin{lemma}\label{lem: cartan}
Let $\Sigma \subset \BS^n$ be a closed minimal hypersurface. We have
\[
    \int_\Sigma \chi^2|\mathcal U|^2
    +\int_\Sigma |D(\chi\mathcal M)|^2
    \leq c_n\int_\Sigma|\nabla A|^2.
\]
\end{lemma}
\begin{proof}
We show that each quantity in the LHS of the sum is bounded by the RHS. By the Ricci identity \eqref{eq: ricci} and the Gauss equation \eqref{eq: Gauss},
\begin{equation}\label{eq: commutator}
    R_A(X,Y)=[X\wedge Y+AX\wedge AY,A].
\end{equation}
In a principal frame $e_i$ we have $Ae_i=\kappa_i e_i$, so 
\[
    |R_A|^2=2\sum_{i,j}(\kappa_i-\kappa_j)^2(1+\kappa_i\kappa_j)^2.
\]
To see how this expression is related to $\mathcal U$, set
$s_k:=\tr(A^k)$. Expanding and using $s_1=0$ (since $\Sigma$ is minimal) and $s_2=S$, on $\{S > 0\}$ we obtain
\begin{align*}
    \tfrac14|R_A|^2&=Ss_4-s_3^2-2S^2+(n-1)S,\\
    |\mathcal U|^2&=\sum_i(\kappa_i^2-\tau\kappa_i-1)^2
    =s_4-s_3^2/S-2S+n-1.
\end{align*}
Thus, 
\begin{equation}\label{eq: R_Aequals}
    |R_A|^2=4S|\mathcal U|^2 \text{ on } \{S > 0\}.
\end{equation}

Set $\Phi:=\chi^2R_A$. By the commutator formula
\eqref{eq: commutator}, $R_A$ is polynomial in $A$. Since
$\chi=\chi(|A|^2)$ and $|A|$ is bounded on the
support of $\chi$, the chain rule gives
\begin{equation}\label{eq: phibound}
    |\nabla\Phi|\leq c_n|\nabla A|.
\end{equation}
Write $\Phi_{ij}:=\Phi(e_i,e_j)$ and observe that
$\Phi_{ij}=-\Phi_{ji}$. Thus, by the Ricci identity
and interchanging the indices $i,j$, we obtain
\begin{equation}\label{eq: symmetric}
    \langle\Phi,R_A\rangle
    =\sum_{i,j}\langle\Phi_{ij},
        \nabla_i\nabla_j A-\nabla_j\nabla_i A\rangle =2\sum_{i,j}
        \langle\Phi_{ij},\nabla_i\nabla_j A\rangle.
\end{equation}
Since $\Sigma$ is closed, \eqref{eq: R_Aequals}, \eqref{eq: symmetric}, \eqref{eq: phibound}, and integration by
parts together show
\begin{align*}
    4\int_\Sigma\chi^2 S|\mathcal U|^2
    =\int_\Sigma\langle\Phi,R_A\rangle =-2\int_\Sigma
        \langle\nabla_i\Phi_{ij},\nabla_j A\rangle \leq c_n\int_\Sigma|\nabla A|^2.
\end{align*}
Since $S>(n-1)/2$ on $\operatorname{supp}\chi$,
this proves the first estimate.

To prove the second estimate, recall that
\[|\mathcal M|^2=S+2+\tau^2, \qquad \tau^2\leq S.\]
Thus, $|\mathcal M|$ is bounded on
$\operatorname{supp}\chi$. Moreover, differentiating
$\tau=\tr(A^3)/S$ and $\chi=\chi(S)$ gives
\[
    |\nabla\tau|+|\nabla\chi|
    \leq c_n|\nabla A|
\]
on this set. By Lemma \ref{lem: clifford-matrix}, the previous estimate, and the product rule, we have
\begin{align*}
    |D(\chi\mathcal M)|^2 \leq 2|\nabla\chi|^2|\mathcal M|^2
        +2\chi^2|D\mathcal M|^2 \leq c_n|\nabla A|^2
        +4\chi^2|\mathcal U|^2.
\end{align*}
Integrating and applying the first estimate gives
\[
    \int_\Sigma|D(\chi\mathcal M)|^2
    \leq c_n\int_\Sigma|\nabla A|^2,
\]
as was to be shown.
\end{proof}
\begin{remark}
The way we will use Lemma \ref{lem: cartan} can be summarized as
follows:
\[
\underbrace{\int_\Sigma|\nabla A|^2\ll1}
_{\text{Almost parallel shape operator}}
\quad\Longrightarrow\quad
\underbrace{\int_\Sigma\chi^2|\mathcal U|^2\ll1}
_{\text{Approximate Clifford identity}}
\quad\Longrightarrow\quad
\underbrace{\int_\Sigma|D(\chi\mathcal M)|^2\ll1}
_{\text{Almost constant matrix}}.
\]
The key point is that the estimates will allow us to approximate
$\mathcal M$ by a constant Clifford matrix.
\end{remark}

We next turn to the geometric consequences of the
integral estimates in Lemma \ref{lem: cartan}. Precisely, we will see how
the decay of the excess relative to a suitable
Clifford hypersurface yields a uniform area bound
for the links, which is needed in the subsequent
compactness argument.

\subsection{An area estimate}\label{subsec: clifford-calibration}
Fix a Clifford matrix $K$ of type $(p,q)$ and write $P:=P_K$.
Decomposing $\BR^{n+1}$ orthogonally by the eigenspaces of $K$, we may write
\[x=(\cos\theta\,y_1,\sin\theta\,y_2), \qquad |y_1|=|y_2|=1, \qquad 0 \leq \theta \leq \pi/2.\]
The hypersurfaces
\[
    P_\theta=\BS^p(\cos\theta)\times\BS^q(\sin\theta),
    \qquad 0<\theta<\pi/2,
\]
foliate the complement of the two focal spheres, given by 
\[\BS^p \times \{0\} \quad (\theta = 0), \qquad \{0\} \times \BS^q \quad (\theta = \pi/2).\]
For $\theta_0 = \arctan \sqrt{q/p}$, we recover the Clifford hypersurface $P$ (i.e. $P = P_{\theta_0}$). Set
\[
    \Omega_P:=\{\theta>\theta_0\},\qquad N:=-\partial_\theta.
\]
Then $N|_P=-Kx$ is the outward unit normal to $P$. In the provided proof, the flux--excess decomposition of area plays a prominent role.
\begin{lemma}\label{lem: clifford-calibration}
Let $\Omega\subset\BS^n$ be a domain with smooth boundary $\Sigma$
and outward unit normal $\nu$. Then
\begin{equation}\label{eq: clifford-flux}
    |\Sigma|+\int_{\Omega\triangle\Omega_P}|\operatorname{div}N|
    =|P|+\frac12\int_\Sigma|\nu-N|^2.
\end{equation}
In particular,
\begin{equation}\label{eq: clifford-area}
    |\Sigma|\leq |P|+2\int_\Sigma|\nu+Kx|^2.
\end{equation}
\end{lemma}
\begin{proof}
The volume element of $\BS^n$ in these coordinates is
$\cos^p\theta\sin^q\theta\,d\theta\,d\vol_{\BS^p}\,d\vol_{\BS^q}$. Hence,
\[
    \operatorname{div}N=-\partial_\theta\log(\cos^p\theta\sin^q\theta)=p\tan\theta-q\cot\theta,
\]
which vanishes exactly at $\theta_0=\arctan\sqrt{q/p}$. Since
\[
    \partial_\theta \operatorname{div}N
    =p\sec^2\theta+q\csc^2\theta>0
\]
and $\operatorname{div}N=0$ at $\theta=\theta_0$, away from the focal spheres, the divergence is positive in $\Omega_P$ and
negative in the complement of $\overline{\Omega}_P$. Since the $P_\theta$ are a foliation by hypersurfaces in $\BS^n$, the flux--excess decomposition yields
\begin{align*}
    |\Sigma|-\frac12\int_\Sigma|\nu-N|^2
    &=\int_\Sigma\langle\nu,N\rangle
      =\int_\Omega\operatorname{div}N\\
    &=\int_{\Omega_P}\operatorname{div}N
      -\int_{\Omega\triangle\Omega_P}|\operatorname{div}N|\\
    &=|P|-\int_{\Omega\triangle\Omega_P}|\operatorname{div}N|.
\end{align*}
To justify the use of the divergence theorem, we first
apply it to
$\Omega\cap\{\varepsilon<\theta<\pi/2-\varepsilon\}$
along a sequence $\varepsilon\to0$ for which both
$\varepsilon$ and $\pi/2-\varepsilon$ are regular
values of $\theta|_\Sigma$. The additional boundary terms along the leaves
$P_\varepsilon$ and $P_{\pi/2-\varepsilon}$
vanish as $\varepsilon\to0$, since their areas
are $O(\varepsilon^q)$ and $O(\varepsilon^p)$,
respectively, and $|N|=1$. Since $\operatorname{div}N$ is
integrable, $|N| = 1$, and the focal spheres have zero $(n-1)$-dimensional measure, dominated convergence gives the value of the integral above. This proves \eqref{eq: clifford-flux}.

We now let \[G=-Kx+\langle Kx,x\rangle x\]
be the projection of
$-Kx$ onto $T_x\BS^n$. A direct computation in the chosen coordinates gives
\[
    G=(\kappa_2-\kappa_1)\sin\theta\cos\theta\,N = |G|N.
\]
Since $|G| \neq 0$, it follows that
$N=G/|G|$ away from the focal spheres. Repeated application of the triangle inequality shows
\[
    |\nu-N|\leq|\nu-G|+\big||G|-1\big|
    \leq2|\nu-G|\leq2|\nu+Kx|,
\]
where the last inequality follows from the fact that orthogonal projection is norm decreasing. Together with \eqref{eq: clifford-flux}, this proves
\eqref{eq: clifford-area}.
\end{proof}

The last ingredient needed is a rigidity result for Clifford hypersurfaces.

\subsection{Rigidity of the Clifford hypersurfaces}\label{subsec: rigidity}
The rigidity lemma stated below follows from the local rigidity theorem of Al\'ias and Piccione \cite[\S1.2, Proposition 4.4(b), \&  Remark 4.5]{AP13}. It says that small minimal perturbations in the sphere of Clifford hypersurfaces are rotations of the surface.
\begin{lemma}\label{lem: clifford-rigidity}
Fix $0<\alpha<1$. Every minimal normal graph over
$\Sigma_{p,q}$ with sufficiently small
$C^{2,\alpha}$-norm is a rotation of $\Sigma_{p,q}$.
\end{lemma}

\noindent Theorem \ref{thm: uniform gap intro} now follows from a simple compactness argument.

\subsection{Proof of Theorem \ref{thm: uniform gap intro}}\label{subsec: proof-gap}
Suppose, to the contrary, that there is a sequence of regular minimal
hypercones $C_j^n\subset\BR^{n+1}$, neither hyperplanes nor Lawson
cones, such that $\delta(C_j)\to0$. Denote their links by $\Sigma_j$,
and write $\fint_j$ for $\fint_{\Sigma_j}$. By Lemma \ref{lem: pinching},
\[
    \fint_j|\nabla A_j|^2\to0,\qquad \mathcal E(\Sigma_j)\to0.
\]

\medskip \noindent \emph{Step 1: Determine the limiting matrix.}
Set $M_j:=\chi(S_j)\mathcal M_j$ and $\overline M_j:=\fint_j M_j$.
Applying the Poincar\'e inequality along with the estimate of Choi and Wang in \eqref{eq: link-estimates} to each entry of $M_j$ and
using Lemma \ref{lem: cartan} gives
\[
    \fint_j|M_j-\overline M_j|^2
    \leq\frac2{n-1}\fint_j|DM_j|^2
    \leq c_n\fint_j|\nabla A_j|^2\to0.
\]
Since $|M_j|$ is uniformly bounded (due to the cut-off), after passing to a subsequence,
$\overline M_j\to K$ for some symmetric matrix $K$. Hence,
\[\fint_j|M_j-K|^2\to0.\] 
Since $\chi_j=1$ whenever
$S_j\in[\frac34(n-1),\frac32(n-1)]$, we have
$|S_j-(n-1)|\geq(n-1)/4$ wherever $\chi_j\neq1$.
As $0\leq 1 - \chi_j\leq1$, it follows that
\[
    \fint_j(1-\chi_j)
    \leq\frac{16}{(n-1)^2}\mathcal E(\Sigma_j)
    \to0.
\]
Since $M_jx=-\chi_j\nu_j$, we conclude that
\begin{align}\label{eq: rho-j}
    \rho_j:=\fint_j|\nu_j+Kx|^2 &= \fint_j|(1-\chi_j)\nu_j + (K - \chi_j\mathcal{M}_j)x|^2 \notag\\
    &\leq2\fint_j|M_j-K|^2+2\fint_j(1-\chi_j)^2\to0.
\end{align}
We claim that $K$ is a Clifford matrix. 

By Lemma \ref{lem: clifford-matrix},
\[
    M_j^2-(\tr M_j)M_j-I
    =\chi_j^2\mathcal U_j-(1-\chi_j^2)I.
\]
The Cauchy--Schwarz inequality and Lemma \ref{lem: cartan} together
imply that the average of the pointwise Hilbert--Schmidt norm
on the RHS tends to zero. Write
\[p(M) := M^2 - (\tr M)M - I.\]
Since the cut-off matrices $M_j$ are uniformly bounded, there is a constant $c_n$ such that 
\[|p(K) - p(M_j)| \leq c_n|K - M_j|.\]
Since $K$ is constant, the triangle inequality, previous estimate, and dominated convergence theorem gives
\[|p(K)| \leq c_n\fint_j |K - M_j| + \fint_j |p(M_j)| \rightarrow 0.\]
We therefore have
\[K^2 - (\tr K)K - I = 0.\]
Since $K$ is diagonalizable, this implies the eigenvalues of $K$ are roots
$\kappa_1, \kappa_2$ of $t^2-(\tr K)t-1$. 
Then
\[
    \kappa_1+\kappa_2=\tr K,
    \qquad \kappa_1\kappa_2=-1
\]
so the roots are distinct, non-zero, and have opposite sign. If only one root occurs, say $\kappa_1$,
we reach a contradiction since
\begin{equation}\label{eq: quadric-concentration}
    \fint_j\langle Kx,x\rangle^2
    =\fint_j\langle Kx+\nu_j,x\rangle^2
    \leq\rho_j\to0
\end{equation}
and $\langle Kx,x\rangle=\kappa_1$ in this case (indeed, in this case we must have $K = \kappa_1 I$). Writing the multiplicities as $p+1$ and $q+1$ and comparing traces,
we have $p\kappa_1+q\kappa_2=0$. Since $\kappa_1 \kappa_2 = -1$, we must have $p,q\geq1$,
$\kappa_1=-\sqrt{q/p}$, and $\kappa_2=\sqrt{p/q}$. This proves the claim.

\medskip \noindent \emph{Step 2: Identify $P$ with an integral varifold.}
Set $P=P_K$. By \eqref{eq: clifford-area} and \eqref{eq: rho-j},
\[
    (1-2\rho_j)|\Sigma_j|\leq |P|.
\]
Since $\rho_j \rightarrow 0$, we have $\limsup_j|\Sigma_j|\leq |P|$. We also have
$|\Sigma_j|\geq|\BS^{n-1}|$ by monotonicity. To see this, note that the density of $C_j$ at a regular
point is one, while the density at infinity is
$|\Sigma_j|/|\BS^{n-1}|$. 

Regarded as varifolds in $\BR^{n+1}$, the $\Sigma_j$ have mean
curvature vector $-(n-1)x$. Thus, by Allard's compactness theorem
\cite[\S6]{All72}, a subsequence converges to a nonzero integral
varifold $V$ which is stationary in $\BS^n$. The area bound and
\eqref{eq: quadric-concentration} give
\[
    \int_{\BS^n}\langle Kx,x\rangle^2\,d\|V\|
    =\lim_{j\to\infty}\int_{\Sigma_j}\langle Kx,x\rangle^2=0.
\]
Hence, $\operatorname{spt}\|V\|\subset P$. By rectifiability,
$V$ has tangent plane $T_xP$ at $\|V\|$-almost every $x$. Writing
$\|V\|=\vartheta\,d\vol_P$, stationarity gives
\[\int_P\vartheta\operatorname{div}_P X=0\] for every smooth vector
field $X$ tangent to $P$, by extending $X$ to $\BS^n$.
Since $P$ is connected, $\vartheta$ is constant almost everywhere.
This constant is a positive integer by integrality, and
\[
    \vartheta |P|=\lim_{j\to\infty}|\Sigma_j|\leq|P|.
\]
We have thus shown that $V$ is the multiplicity one varifold associated with $P$.

\medskip \noindent \emph{Step 3: Apply local rigidity.}
By monotonicity and the uniform bound on the mean curvature vectors,
the convergence is also Hausdorff. Indeed, a sequence of points of
$\Sigma_j$ staying a fixed distance from $P$ would give a uniform
positive lower bound for the mass away from $P$. The reverse inclusion
follows from varifold convergence. By Allard's regularity theorem
\cite[\S8]{All72}, the convergence to $P$ is locally graphical in
$C^{1,\alpha}$ for some $0<\alpha<1$. Since the limit has multiplicity
one, these local graphs agree on overlaps under nearest point projection
onto $P$. Compactness of $P$ then gives a single normal graph over $P$
for all sufficiently large $j$. Interior Schauder estimates for the
minimal surface equation \cite{GT01} give convergence in $C^{2,\beta}$
for $0<\beta<\alpha$. By Lemma \ref{lem: clifford-rigidity}, $\Sigma_j$
is a rotation of $P$ for all sufficiently large $j$, contrary to our
choice of $C_j$. This proves Theorem \ref{thm: uniform gap intro}. \qed

We close with some remaining questions.

\section{Open questions}\label{sec: questions}
This work leaves us with many questions regarding the strict stability of regular minimal cones. We list some of the most interesting.
\begin{question}\label{q: n3}
    Does there exist a regular special Lagrangian cone in $\BC^3$ that is not strictly stable? Likewise, does there exist a regular associative cone in $\BR^7$ that is not strictly stable? Equivalently, does there exist a closed embedded
pseudoholomorphic curve $\Sigma\subset\BS^6$
such that $\frac12\in\Spec(T_\Sigma)$?
\end{question}

By Corollary \ref{cor: ASnulltorsion} and Remark \ref{cor: AS-curvature}, at least one component of the link of such an associative cone must have positive genus and fail to have null torsion. Due to Gauss--Bonnet, this component is either flat or has negative curvature somewhere.

\begin{question}\label{q: coassociative}
    Is there a uniform positive lower bound for $d_0(C)$ amongst strictly stable regular coassociative cones $C^4 \subset \BR^7$?
\end{question}
A positive answer to Question \ref{q: coassociative} seems unlikely given the degenerating special Lagrangian examples provided in this work. However, finding such a family is challenging since there are comparatively less examples of coassociative cones than special Lagrangian cones recorded in the literature. With Proposition \ref{prop: complex-Simons} in mind, we can also pose a spectral gap problem for complex hypercones in the spirit of Simons.
\begin{question}\label{q: Simons}
For $n\ge4$, does every regular quadric cone $C^n\subset\BC^{n+1}$ satisfy $d_0(C)=(n-2)^2$? Is there a constant $\delta>0$, depending only on dimension, such that \[d_0(C)\le a^2-\delta\] for every non-flat regular complex cone of higher codimension, and for every non-flat regular coassociative or Cayley cone?
\end{question}

Another point of interest is that, so far, there is no known graphical area-minimizing regular cone which is not strictly stable. 
\begin{question}
    Must a graphical area-minimizing regular cone be strictly stable? Likewise, must a graphical stable regular cone be strictly stable?
\end{question}
Note that Lipschitz solutions to the minimal surface equation are smooth in the interior, so an example necessarily has higher codimension. Moreover, by Theorem~\ref{thm: SL} and the discussion of graphical cones in Section~\ref{sec: SL}, such an example cannot be special Lagrangian calibrated as strict stability is forced when the dimension is $\geq 5$, which is mildly suggestive. It would be particularly interesting to know if such an example can be four dimensional, since this is the lowest dimension for which graphical minimal cones can exist. We point out that the existence of unstable graphical cones is known (e.g. see \cite{NZ24}). Our last pair of questions concerns classification of stable hypercones.
\begin{question}\label{q: hypercone}
    Do there exist non-flat stable minimal hypercones that are not strictly stable?
\end{question}
\begin{remark}\label{rmk: hypercone-partial}
Some classes of cones are excluded from
Question \ref{q: hypercone}.
For non-planar cones with isoparametric links,
stability and strict stability are equivalent
\cite[Proposition 6.3]{Cui26}.
Moreover, Perdomo \cite[Theorem 3.1]{Per02b}
showed that every stable regular minimal hypercone
in $\BR^8$ or $\BR^9$ whose link has constant
$|A_\Sigma|$ is either flat or quadratic.
Hence, such cones are strictly stable.
\end{remark}

\begin{question}\label{q: R8}
Is every stable regular minimal hypercone in $\BR^8$ either flat
or one of the Lawson cones $C_{1,5}$, $C_{2,4}$, $C_{3,3}$? By
Remark~\ref{rmk: R8}, it suffices to show that the optimal constant
in Corollary~\ref{cor: R8} satisfies $\varepsilon>1/4$. More
generally, what is the optimal value of $\varepsilon_n$ in
Theorem~\ref{thm: uniform gap intro}?
\end{question}

\appendix
\makeatletter
\g@addto@macro\normalsize{%
  \setlength\abovedisplayskip{3pt plus 2pt minus 2pt}%
  \setlength\belowdisplayskip{3pt plus 2pt minus 2pt}%
  \setlength\abovedisplayshortskip{0pt plus 2pt}%
  \setlength\belowdisplayshortskip{3pt plus 2pt minus 1pt}}
\makeatother\normalsize

\section{\texorpdfstring{Proofs of the results of Section \ref{sec: framework}}{Proofs of the framework results}}\label{app: framework}
We prove the results from Section \ref{sec: framework}, listed in order.
\subsection{Proof of Theorem \ref{thm: main}}\label{app: main}
Write $V(r,\sigma) = r^{-a}w(t,\sigma)$. First, we prove the identities $J_\Sigma = B^\ast B$ and $A^\ast A = I$. The assumed second variation identity \eqref{eq: factor} and the cylindrical formula therefore give two expressions for the same quadratic form:
\begin{equation}\label{eq: 2identities}
Q(r^{-a}w) = \int_\BR \|Aw_t + Bw\|_{L^2(\Sigma)}^2 \, dt = \int_{\mathbb R}\bigl(\|w_t\|_{L^2(\Sigma)}^2+
       \langle J_\Sigma w,w\rangle_{L^2(\Sigma)}\bigr)\,dt.
\end{equation}
Fix $v \in \Gamma(E_\Sigma)$ and choose a real non-zero $\chi \in C_c^\infty(\BR)$. For $T > 0$, set
\[w_T(t,\sigma) := \chi(t/T)v(\sigma).\]
Plugging $w_T$ into the first expression in \eqref{eq: 2identities} yields
\begin{align*}
    Q(r^{-a}w_T) &= T\|\chi\|_{L^2(\BR)}^2 \|Bv\|_{L^2(\Sigma)}^2 + \frac{1}{T}\|\chi^\prime\|_{L^2(\BR)}^2\|Av\|_{L^2(\Sigma)}^2.
\end{align*}
The mixed term vanishes since $\int_{\BR} \chi \cdot \chi^\prime = 0$. On the other hand, the second expression in \eqref{eq: 2identities} gives
\begin{align*}
   Q(r^{-a}w_T)= T\| \chi\|_{L^2(\BR)}^2 \langle J_\Sigma v,v \rangle + \frac{1}{T} \|\chi^\prime\|_{L^2(\BR)}^2\|v\|_{L^2(\Sigma)}^2.
\end{align*}
Equating these expressions, dividing by $T\|\chi\|_{L^2(\BR)}^2$, and letting $T \rightarrow \infty$, we obtain
\[\langle J_\Sigma v,v \rangle = \|Bv\|_{L^2(\Sigma)}^2.\]
The remaining terms then give $\|Av\|_{L^2(\Sigma)} = \|v\|_{L^2(\Sigma)}$ for every $v$. Since $A$ is a bundle map, this forces $|Av| = |v|$ pointwise, so $A^\ast A = I$.
Moreover, since $J_\Sigma$ is formally self-adjoint, polarization thus gives
\begin{align*}
    \langle J_\Sigma u,v\rangle &= \frac{1}{4}\big(\langle J_\Sigma(u+v), u+v\rangle - \langle J_\Sigma(u-v), u-v \rangle\big) \\
    &= \langle Bu, Bv \rangle \\
    &= \langle B^\ast B u,v\rangle \text{ for all } u,v \in \Gamma(E_\Sigma).
\end{align*}
Hence, $J_\Sigma = B^\ast B$.

Next, we show that $A^\ast B$ is formally self-adjoint. Expanding the first expression in \eqref{eq: 2identities} and using $A^\ast A = I$ and $J_\Sigma = B^\ast B$ leaves
\[\int_\BR \langle w_t, A^\ast B w\rangle_{L^2(\Sigma)} \, dt = 0\]
for every $w$. Take $w = \chi(t)u + \eta(t)v$ for real $\chi, \eta \in C_c^\infty(\BR)$ and $u, v \in \Gamma(E_\Sigma)$. The diagonal terms vanish since $\int_\BR \chi\chi^\prime = \int_\BR \eta\eta^\prime = 0$, and $\int_\BR \eta^\prime\chi = -\int_\BR \chi^\prime\eta$, so
\[0 = \Big(\int_\BR \chi^\prime\eta\Big)\big(\langle u, A^\ast B v\rangle - \langle A^\ast B u, v\rangle\big).\]
Choosing $\chi, \eta$ with $\int_\BR \chi^\prime\eta \neq 0$ shows $A^\ast B = B^\ast A$.

Extending all operators complex-linearly, we find $\widehat{w_t} = i\xi\hat w$ so Plancherel in $t$ applied to the first expression in \eqref{eq: 2identities} gives
\[Q(r^{-a}w) = \frac{1}{2\pi}\int_\BR \big\|(B + i\xi A)\hat w(\xi)\big\|_{L^2(\Sigma)}^2 \, d\xi = \frac{1}{2\pi}\int_\BR \big\|\mathcal{D}(-a+i\xi)\hat w(\xi)\big\|_{L^2(\Sigma)}^2 \, d\xi,\]
since $\mathcal{D}(-a+i\xi) = B + i\xi A$. In addition,
\[\mathcal{D}(-a+i\xi)^\ast\mathcal{D}(-a+i\xi) = B^\ast B + i\xi(B^\ast A - A^\ast B) + \xi^2 A^\ast A = B^\ast B + \xi^2.\]
This proves (i).

Suppose now that $\lambda_0$ is the least eigenvalue for $J_\Sigma$. Then \eqref{eq: cylinder} shows
\[Q(r^{-a}w) \geq \lambda_0 \int_\BR \|w\|_{L^2(\Sigma)}^2 \, dt = \lambda_0 \int_C r^{-2}|r^{-a}w|^2.\]
In particular, $d_0(C) \geq \lambda_0$. Conversely, if $v$ is a $\lambda_0$-eigensection, we may define $w_T$ as before for this $v$ to find
\[\frac{Q(r^{-a}w_T)}{\int_Cr^{-2}|r^{-a}w_T|^2} = \lambda_0 + \frac{\|\chi^\prime\|_{L^2(\BR)}^2}{T^2\|\chi\|_{L^2(\BR)}^2} \rightarrow \lambda_0 \text{ as } T \rightarrow \infty.\]
This proves $d_0(C) \leq \lambda_0$, so we have equality. Since $\langle J_\Sigma v, v\rangle = \|Bv\|_{L^2(\Sigma)}^2$, we have $\lambda_0 = \sigma_{\min}(B)^2$, and by (i) \[\sigma_{\min}(\mathcal{D}(-a+i\xi))^2 = \sigma_{\min}(B)^2 + \xi^2,\] so the infimum over the critical line is attained at $\xi = 0$. This proves (ii).

For (iii), since $J_\Sigma = B^\ast B$ is non-negative and elliptic on the compact link $\Sigma$, $d_0(C) > 0$ precisely when
\[\{0\} = \ker(J_\Sigma) = \ker B.\]
The polar Jacobi formula gives
\begin{equation}\label{eq: Jsigma}
    -L(r^{-a}v) = r^{-a-2}J_\Sigma v,
\end{equation}
while the definition of $B$ shows
\[\mathcal{D}_C(r^{-a}\tilde{v}) = r^{-a-1}\widetilde{Bv}.\]
Hence, the Jacobi fields homogeneous of degree $-a$ are exactly $r^{-a}\tilde{v}$ with $v \in \ker J_\Sigma = \ker B$, and these are precisely the elements of $\ker \mathcal{D}_C$ homogeneous of degree $-a$. This proves (iii).

Finally, suppose $\operatorname{rank}F = \operatorname{rank}E$. Then the fiberwise isometry $A$ is orthogonal since $AA^\ast = I$. Hence $\mathcal{T} := A^\ast B$ is first-order and formally self-adjoint, $B = AA^\ast B = A\mathcal{T}$, and $J_\Sigma = B^\ast B = \mathcal{T}^\ast A^\ast A \mathcal{T} = \mathcal{T}^2$. Moreover,
\[\mathcal{D}(\lambda) = \lambda A + \mathcal{D}_\Sigma = B + (\lambda + a)A = A(\mathcal{T} + \lambda + a),\]
so $\mathcal{D}_C(r^\lambda \tilde{v}) = r^{\lambda-1}\widetilde{A(\mathcal{T}+\lambda+a)v}$ vanishes if and only if $\mathcal{T}v = -(\lambda+a)v$, since $A$ is injective. This proves (iv), completing the proof. \qed

\subsection{Proof of Theorem \ref{thm: excess}}
Choose a compact domain $\Omega \Subset \mathscr{L}$ with smooth boundary containing
\(\operatorname{supp}V\) in its interior relative to $\mathscr{L}$.
Suppose that $F_t=I$ on $\partial\Omega$.
Let \(\mathcal A(t)\)
denote the area of \(F_t(\Omega)\). For \(|t|\) small, the maps \(F_t\) are immersions, so the area formula gives
\[
    \mathcal A(t)=\int_{\Omega}|dF_t(\xi_x)|\,d\operatorname{vol}_{\mathscr{L}}.
\]
Since \(\mathscr{L}\) is minimal, \(\mathcal A'(0)=0\), and \(\mathcal A''(0)=Q(V)\) is independent of the choice of
variation with initial velocity \(V\).

Set \(G(s,x):=F_s(x)\) on \([0,t]\times\Omega\). Since $F_s=I$ on $\partial\Omega$,
the restriction of \(G^*\varphi\) to \([0,t]\times\partial\Omega\) factors
through the \((n-1)\)-manifold \(\partial\Omega\) and therefore vanishes.
By the fundamental theorem of calculus and Stokes' theorem, we have
\begin{align*}
    \int_{\Omega} F_t^*\varphi-\int_{\Omega} F_0^*\varphi
    &= \int_{[0,t]\times\Omega}G^*d\varphi = \int_0^t m(s) \, ds \\
    m(s) &:= \int_{\Omega} d\varphi_{F_s(x)}\bigl(\partial_sF_s,\,dF_s(\xi_x)\bigr)\,d\operatorname{vol}_{\mathscr{L}},
\end{align*}
where we have applied Fubini's theorem in the second equality. Since \(\varphi|_{\mathscr{L}}=\operatorname{vol}_{\mathscr{L}}\), we have
\[
    \int_{\Omega}F_0^*\varphi= \operatorname{vol}(\Omega) = \mathcal{A}(0).
\]
On the other hand, by the linearity of \(\varphi_y\) we have
\[
    |dF_t(\xi_x)|-\varphi_{F_t(x)}(dF_t(\xi_x))=|dF_t(\xi_x)|\,\hat e(\gamma_x(t)).
\]
Combining these, we obtain
\begin{equation}\label{eq: excess-identity}
    \mathcal A(t)- \mathcal A(0)=\int_{\Omega} |dF_t(\xi_x)|\,\hat e(\gamma_x(t))\,d\operatorname{vol}_{\mathscr{L}}
              +\int_0^t m(s)\,ds .
\end{equation}

The next step is to differentiate \eqref{eq: excess-identity} twice at \(t=0\). Since
\(\varphi\) has comass at most one, \(\hat e\) is nonnegative and attains its minimum of zero at
\(\gamma_x(0)= (x,T_x\mathscr{L})\). It follows that \(d\hat e\) vanishes
there and that \(\Hess\hat e\) at \(\gamma_x(0)\) is well defined and nonnegative. Writing
\[
    f_x(t):=|dF_t(\xi_x)|\,\hat e(\gamma_x(t)),
\]
we therefore have \(f_x(0)=f_x'(0)=0\) and
\[
    f_x''(0)= (\hat e\circ\gamma_x)''(0)=\Hess\hat e\,(\dot\gamma_x,\dot\gamma_x),
\]
since $|\xi_x|=1$ and \(d\hat e=0\). Using $f_x^\prime(0) = 0$, we see that the first
term on the right of \eqref{eq: excess-identity} has vanishing first derivative at
\(t=0\). Furthermore, since \(\mathcal A'(0)=0\) we know that \(m(0)=0\) for every compactly supported
normal \(V\). Thus, \(d\varphi(N,\xi_x)=0\) for every \(N\in N_x\mathscr{L}\). Since we also know
\(d\varphi(X,\xi_x)=0\) for each \(X\in T_x\mathscr{L}\), the term of \(m'(0)\) involving
\(\partial_t^2F_t\) vanishes. This implies that \(W\) depends only on \(V(x)\) and \(\nabla^\perp V(x)\).
The second derivative of the last term is therefore
\[
    \frac{d^2}{dt^2}\Big|_{t=0}\int_0^t m(s)\,ds=m'(0)=\int_{\Omega} W(x,\nabla^\perp V(x),V(x))\,d\operatorname{vol}_{\mathscr{L}}.
\]
Differentiating twice at \(t=0\) under the integral sign, we obtain
\[
    Q(V)=\mathcal A''(0)
    =\int_{\mathscr{L}}\Hess\hat e\,(\dot\gamma_x,\dot\gamma_x)\,d\operatorname{vol}_{\mathscr{L}}
    +\int_{\mathscr{L}} W(x,\nabla^\perp V(x),V(x))\,d\operatorname{vol}_{\mathscr{L}}.
\]
If \(d\varphi=0\), then \(m\equiv0\) forcing \(W=0\). Finally, \(\dot\gamma_x\) has
horizontal component \(V(x) \in N_x\mathscr{L}\) and vertical component
\(\nabla^\perp V(x)\in\Hom(T_x\mathscr{L},N_x\mathscr{L})\). Hence, \(\dot\gamma_x\) depends linearly on
\(V(x)\) and \(\nabla^\perp V(x)\).

Suppose now that $\mathscr{L}=C$ is a regular minimal cone in
$M=\mathbf C(Y)$ and $\varphi$ is closed with
$\delta_\mu^*\varphi=\mu^n\varphi$. Then $W=0$.
Under the horizontal--vertical splitting induced by
the Levi-Civita connection, we have
\[
    F_x:=(\gamma^*T\operatorname{Gr}_n^+(M))_x
    \simeq T_xM\oplus\Hom(T_xC,N_xC).
\]
We equip $F$ with the metric
\[
    |(X,P)|_F^2:=r^{-2}|X|^2+|P|^2,
\]
and let $H_x$ denote the nonnegative self-adjoint
endomorphism of $F_x$ associated with $\Hess\hat e$
at $\gamma(x)=(x,T_xC)$. Since
\[
    |H_x^{1/2}(\dot\gamma_x(0))|_F^2
    =\Hess\hat e\,(\dot\gamma_x(0),\dot\gamma_x(0)),
\]
we have
\[
    Q(V)=\|\mathcal D_C V\|^2_{L^2(C)},\qquad
    \mathcal D_C V(x):=H_x^{1/2}(\dot\gamma_x(0)).
\]
Under the above splitting,
\[
    \dot\gamma_x(0)
    =\big(V(x),\nabla^\perp V(x)\big).
\]
Since $H_x^{1/2}$ is a linear endomorphism independent
of $V$, the operator $\mathcal D_C$ is a first-order
linear differential operator. Moreover, since
$x\mapsto H_x$ is continuous and the square root is
continuous on nonnegative self-adjoint endomorphisms,
the coefficients of $\mathcal D_C$ are continuous.

Let $\Delta_\mu$ denote the map on the oriented
Grassmannian bundle induced by $\delta_\mu$.
Identifying oriented planes with unit simple
$n$-vectors, we have
\[
    \Delta_\mu(y,\xi)
    =\left(\delta_\mu (y),
    \mu^{-n} d\delta_\mu(\xi)\right).
\]
Since $\delta_\mu^*\varphi=\mu^n\varphi$, we have
\[
\begin{aligned}
    \hat e(\Delta_\mu(y,\xi))
    &=1-\mu^{-n}\varphi_{\delta_\mu (y)}(d\delta_\mu(\xi))\\
    &=1-\varphi_y(\xi) \\
    &=\hat e(y,\xi).
\end{aligned}
\]
Thus,
\begin{equation}\label{eq: ehat}
    \hat e\circ\Delta_\mu=\hat e.
\end{equation}
Moreover, $d\Delta_\mu$ scales horizontal lengths
by $\mu$ and preserves vertical lengths. Hence,
with our choice of metric on $F$,
\[
    d\Delta_\mu:F_x\longrightarrow F_{\delta_\mu (x)}
\]
is an isometry. Differentiating \eqref{eq: ehat} twice, using the fact that
$d\hat e$ vanishes along $\gamma(C)$ and that $d\Delta_\mu$ is an isometry, we obtain
\[
    H_{\delta_\mu (x)}\circ d\Delta_\mu
    =d\Delta_\mu\circ H_x.
\]
By the spectral theorem, the same identity holds
for the nonnegative square roots.

Now, given a normal variation $F_t$ of $C$ with
initial velocity $V$, consider the rescaled variation
\[
    \widetilde F_t
    :=\delta_\mu\circ F_{t/\mu}\circ\delta_\mu^{-1}.
\]
Its initial velocity is the normal section
$\widetilde V$ given by
\[
    \widetilde V(\delta_\mu (x))
    =\mu^{-1}d\delta_\mu V(x),
\]
and the corresponding curves in the Grassmannian
bundle satisfy
\[
    \widetilde\gamma_{\delta_\mu (x)}(t)
    =\Delta_\mu(\gamma_x(t/\mu)).
\]
Differentiating at $t=0$ gives
\[
    \dot{\widetilde\gamma}_{\delta_\mu (x)}(0)
    =\mu^{-1}d\Delta_\mu\dot\gamma_x(0).
\]
We therefore have
\[
\begin{aligned}
    \mathcal D_C\widetilde V(\delta_\mu (x)) =\mu^{-1}H_{\delta_\mu x}^{1/2}
      (d\Delta_\mu\dot\gamma_x(0)) =\mu^{-1}d\Delta_\mu
      H_x^{1/2}(\dot\gamma_x(0)) =\mu^{-1}d\Delta_\mu\mathcal D_C V(x).
\end{aligned}
\]
Under the dilation-invariant isometric identifications
of the normal bundle and $F$ with the pullbacks of
their restrictions to $\Sigma$, this is precisely
the homogeneity of degree $-1$ condition in
Theorem~\ref{thm: main}. This completes the proof of the theorem. \qed

\subsection{Proof of Corollary \ref{cor:applies}}
We split the proof into the two cases.

\medskip \noindent \emph{Proof of (i).}
Since $\varphi$ is parallel, it is
closed. Moreover, if $X:=r\partial_r$ is the radial
vector field on $M=C(Y)$ we compute $\nabla^M X=I$. Let $\CL_X$ be the Lie derivative in the direction $X$. Since $\varphi$ is a parallel $n$-form
\[
    \mathcal{L}_X\varphi
    =\nabla^M_X\varphi+n\varphi
    =n\varphi.
\]
Solving this ODE shows that 
$\delta_\mu^*\varphi=\mu^n\varphi$.
Using Theorem~\ref{thm: excess}, we conclude that
$\mathcal D_C=(\Hess\hat e)^{1/2}\circ\dot\gamma$
satisfies the hypotheses of Theorem~\ref{thm: main}; that is, $C$ has a Mellin representation.

Since $\varphi$ is parallel, parallel transport identifies
the calibrated planes at different points of $M$,
preserving the calibration excess.
Upon trivializing the Grassmannian bundle
locally by parallel transport along geodesics starting at
$x$, we see that the excess $\hat e(y,\xi)$ depends only on the plane
$\xi$. It follows that, at $(x,T_xC)$, the horizontal and mixed
components of $\Hess\hat e$ vanish, and $\mathcal D_C$
is determined by the family of vertical Hessians
\[
    H_\xi:=\Hess\hat e\big|_\xi,\qquad \xi=T_xC,
\]
which depends smoothly on $x$. The coefficients of
$\mathcal D_C$ are continuous by the same argument used
in the proof of Theorem~\ref{thm: excess}.

Suppose now that $\operatorname{Aut}(\varphi_x)$ acts
transitively on the $\varphi_x$-calibrated planes in
$T_xM$. For $g\in\operatorname{Aut}(\varphi_x)$, we have
$\hat e(x,g\xi)=\hat e(x,\xi)$, implying that $H_{g\xi}$
and $H_\xi$ are conjugate by an isometry. By transitivity
and the fact that $\varphi$ is parallel, the distinct
eigenvalues $\mu_1,\dots,\mu_k$ of $H_\xi$ are locally
independent of $x$ and $\xi_x = T_xC$. Choose a real
polynomial $p$ such that
\[
    p(\mu_j)=\sqrt{\mu_j},\qquad j=1,\dots,k.
\]
The spectral theorem gives $H_\xi^{1/2}=p(H_\xi)$.
Thus, $x\mapsto H_{T_xC}^{1/2}$ is smooth, and hence
so are the coefficients of $\mathcal D_C$. This proves (i).

\medskip \noindent \emph{Proof of (ii).}
Write $u:= u_+$, which is
positive. Since
$L_\Sigma\phi_1=(a^2-d_0(C))\phi_1$, the polar form
of $L$ gives $L(u\nu) = 0$ since $\gamma_+ + a = \sqrt{d_0(C)}$. Going forward, we identify
the normal Jacobi operator with its scalar realization.

Since $u>0$, the hypersurfaces
\[
    \{x+s\,u(x)\nu(x):x\in C\}
\]
locally foliate a neighborhood of $C$ for sufficiently
small $s$. Since $u$ is homogeneous of degree $\gamma_+$,
the dilations $\delta_\mu$ permute these leaves, sending
$s$ to $\mu^{1-\gamma_+}s$. By restricting to
$|s|u(x)<\varepsilon r$ for sufficiently small
$\varepsilon>0$, we obtain a foliation of a conical
neighborhood of $C$. Let $N$ be the unit normal to the
leaves with $N|_C=\nu$, and set
$\varphi:=\iota_N\vol$.
Then $\varphi$ has comass one,
$\varphi|_C=\vol_C$, and
$\delta_\mu^*\varphi=\mu^n\varphi$ so that $\varphi$ is a homogeneous
semicalibration of $C$.

At the point $x+s\,u\nu$, the leaf has unit normal
\[
    N=\nu-s\nabla u+O(s^2).
\]
Linearizing the mean curvature, using that $C$ is minimal, we get
\[
    \operatorname{div}N(x+s\,u\nu)
    =-s\,Lu(x)+O(s^2).
\]
Since $Lu=0$ and $u>0$, both
$\operatorname{div}N$ and its normal derivative
vanish along $C$. Its tangential derivatives also
vanish, and hence, since
$d\varphi=(\operatorname{div}N)\vol$, we have
\[
    d\varphi=0,\qquad
    \nabla d\varphi=0\quad\text{along }C.
\]

Set $F_t(x) := x+tf(x)\nu(x)$. Then $F_t(x)$ lies on the
leaf with $s=tf/u$, and the unit normal of $F_t(C)$
is given by \[\nu_t=\nu-t\nabla f+O(t^2).\] Since
\[\hat e(\nu_t) = 1-\langle\nu_t,N\rangle
=\tfrac12|\nu_t-N|^2\]
on the unit normals, we obtain
\begin{align*}
    \Hess\hat e\,(\dot\gamma_x,\dot\gamma_x)
    =
    \Big|\frac{d}{dt}\Big|_{t=0}
    \big(\nu_t-N(F_t(x))\big)\Big|^2 =
    \big|-\nabla f+(f/u)\nabla u\big|^2 = u^2\big|\nabla(f/u)\big|^2.
\end{align*}
Since $d\varphi$
and $\nabla d\varphi$ vanish along $C$, the defect
term $W$ vanishes identically.
Theorem~\ref{thm: excess} therefore gives
\[
    Q(f\nu)=\|\mathcal D_C(f\nu)\|^2_{L^2(C)},
    \qquad
    \mathcal D_C(f\nu)
    =u\nabla(f/u)=\nabla f-f\nabla\log u.
\]
The operator $\mathcal D_C$ is first order with smooth
coefficients since $u$ is smooth and positive. It is homogeneous of degree $-1$ since
\[
    \nabla\log u
    =\gamma_+r^{-1}\partial_r
    +r^{-1}\nabla_\Sigma\log\phi_1,
\]
where the link gradient is identified with its parallel extension to $C$ along radial paths. Finally, for
$v\in C^\infty(\Sigma)$ we have
$r^{-a}v/u=r^{-\sqrt{d_0(C)}}\,v/\phi_1$ implying
\[
    \mathcal D_C(r^{-a}v\nu)
    =r^{-a-1}\Big(
        -\sqrt{d_0(C)}\,v\,\partial_r
        +\phi_1\nabla_\Sigma(v/\phi_1)
    \Big).
\]
Evaluating at $r=1$ gives the formula for $B$.

Conversely, if $C$ admits a homogeneous
semicalibration with vanishing defect, then by
Theorem~\ref{thm: excess} its second variation is
given entirely by the excess term, which is
nonnegative. We conclude that $C$ is stable.
\qed

\section{The Simons second variation identity}\label{app: simons}

We show how to derive \eqref{eq: SimonsQ} using Theorem \ref{thm: excess}.
\begin{example}[The complex calibration]
\label{ex: complexpointwise}
Consider the complex calibration
$\varphi=\omega^n/n!$ on $\BC^m$. Let $\xi$ be a complex
$n$-plane, so that $\xi^\perp$ is complex as well.
Recall that the vertical tangent space to the oriented
Grassmannian bundle at $\xi$ is identified with
$\Hom_{\BR}(\xi,\xi^\perp)$. Every
$L\in\Hom_{\BR}(\xi,\xi^\perp)$
splits orthogonally as $L=L'+L''$, where
\[
    L':=\tfrac12(L-JLJ),\qquad
    L'':=\tfrac12(L+JLJ)
\]
are the complex-linear and conjugate-linear parts of
$L$, respectively.

Choose an orthonormal basis $\{e_i\}_{i=1}^{2n}$ of
$\xi$ with $e_{2j}=Je_{2j-1}$ for $j=1,\ldots,n$,
and set
\[
    v_i:=e_i+Le_i,\qquad
    w_L:=v_1\wedge\cdots\wedge v_{2n}.
\]
The plane $\xi_L$ represented by the unit simple
$2n$-vector $w_L/|w_L|$ is the graph of $L$ over $\xi$.
Since $\varphi$ has constant coefficients, the excess
depends only on the plane, and we have
\[
    \hat e(\xi_L)=1-\frac{\varphi(w_L)}{|w_L|}.
\]
We compute its Hessian at $L=0$.

Since $\xi$ and $\xi^\perp$ are orthogonal complex
subspaces, both $\langle e_i,Le_j\rangle$ and
$\omega(e_i,Le_j)$ vanish. Thus, the Gram matrix of
the $v_i$ is $I+L^tL$, and hence
\[
    |w_L|=\det(I+L^tL)^{1/2}
    =1+\tfrac12|L|^2+O(|L|^4).
\]
On the other hand, expanding $\varphi=\omega^n/n!$
and using $\omega(u,w)=\langle Ju,w\rangle$, we obtain
\begin{align*}
    \varphi(w_L)
    &=1+\sum_{j=1}^n
    \omega(Le_{2j-1},Le_{2j})+O(|L|^4)\\
    &=1+\tfrac12\langle JL,LJ\rangle+O(|L|^4)\\
    &=1+\tfrac12\big(|L'|^2-|L''|^2\big)+O(|L|^4).
\end{align*}
It follows that
\[
    \hat e(\xi_L)=|L''|^2+O(|L|^4).
\]
Writing $H_\xi$ for the endomorphism
associated with the vertical Hessian of $\hat e$ at
$\xi$, we have
\[
    \langle H_\xi (L),L\rangle=2|L''|^2.
\]
Thus, $H_\xi$ is twice the orthogonal projection onto
the conjugate-linear maps and
\[
    \ker H_\xi=\Hom_{\BC}(\xi,\xi^\perp)
    =T_\xi G_\varphi,
\]
where $G_\varphi$ denotes the Grassmannian of
$\varphi$-calibrated planes.

Suppose now that $C$ is a regular complex cone and let
$V\in\Gamma(NC)$. By the construction of $\mathcal D_C$
in Corollary~\ref{cor:applies}(i), we have
\[
    \mathcal D_CV
    =H_{T_xC}^{1/2}\nabla^\perp (V)
    =\sqrt{2}\,(\nabla^\perp V)''.
\]
On the other hand, writing $L:=\nabla^\perp V$, the
operator $\mathscr{D}$ in \eqref{eq:SimonsD} is given by
\[
    (\mathscr{D}V)(Y)=L(JY)-JL(Y)=-2JL''(Y).
\]
Since $J$ is orthogonal, we obtain
\[
    |\mathcal D_CV|^2
    =2|L''|^2=\tfrac12|\mathscr{D}V|^2.
\]
Thus, the excess term in Theorem~\ref{thm: excess}
agrees pointwise with the integrand in Simons'
second variation identity. Moreover, $\mathcal D_CV=0$
if and only if $V$ is a holomorphic section of the
normal bundle. Notice that the computation does
not rely on the flatness of the ambient.
\end{example}

\begin{remark}[The other fundamental calibrations]
\label{rmk: constant-general}
The computation in Example~\ref{ex: complexpointwise}
can be carried out for each of the other fundamental
calibrations. Indeed, given a parallel calibration
$\varphi$ and a $\varphi$-calibrated plane $\xi$,
one can compute the vertical Hessian of $\hat e$
by expanding
\[
    1-\frac{\varphi(w_L)}{|w_L|}
\]
to second order in $L\in\Hom_\R(\xi,\xi^\perp)$.
The resulting nonnegative quadratic form determines
$\mathcal D_C$ upon taking its square root and
composing with $\nabla^\perp$.
\end{remark}

\section{Calibrated cones with degenerating stability constants}\label{app: degenerate}
We record the proofs of Propositions \ref{prop: Cfailure}, \ref{prop: SL3failure}, and \ref{prop: SL4failure} below. Schematic figures demonstrating the degeneration in each proposition can be found in Appendix \ref{app: figures}.
\subsection{Proof of Proposition \ref{prop: Cfailure}}
For $\varepsilon>  0$, consider the twisted cubic
\begin{equation*}
X_\varepsilon := \{[\varepsilon s^3:s^2t:st^2:t^3]:[s:t]\in\CP^1\}, \qquad \varepsilon>0,
\end{equation*}
and let $C_\varepsilon$ be the cone over $X_\varepsilon$. The curve $X_\varepsilon$
is a projective linear image of the standard
twisted cubic. It is smooth and
embedded, and hence so is $C_\varepsilon$ away
from the origin. Under the identification
$X_\varepsilon\simeq\mathbb{CP}^1$, its normal
bundle satisfies (e.g. see \cite[Corollary 4.4(1)]{Pan17})
\[
\mathcal N_{X_\varepsilon}
\simeq\CO_{\mathbb{CP}^1}(5)^{\oplus2}.
\]
Since the restriction of the hyperplane bundle
to $X_\varepsilon$ is $\CO_{\mathbb{CP}^1}(3)$,
we have
\[
\mathcal N_{X_\varepsilon}
\otimes\CO_{X_\varepsilon}(-2)
\simeq\CO_{\mathbb{CP}^1}(-1)^{\oplus2}.
\]
Thus,
\[
H^0\left(X_\varepsilon,
\mathcal N_{X_\varepsilon}
\otimes\CO_{X_\varepsilon}(-2)\right)=\{0\},
\]
and strict stability follows from Theorem \ref{thm: complex}.
Moreover, the link $\Sigma_\varepsilon$ of
$C_\varepsilon$ is diffeomorphic to the unit
circle bundle of $\CO_{\mathbb{CP}^1}(-3)$,
namely $\BS^3/\mathbb Z_3$.

As $\varepsilon\downarrow0$, the curves
$X_\varepsilon$ degenerate to the union of
the conic
\[
Q:=\{z_0=0,\ z_1z_3=z_2^2\}
\]
and the line
\[
\ell:=\{z_2=z_3=0\},
\]
which meet at $p=[0:1:0:0]$.
Indeed, the defining equations of
$X_\varepsilon$ are
\[
z_0z_2=\varepsilon z_1^2,\qquad
z_0z_3=\varepsilon z_1z_2,\qquad
z_1z_3=z_2^2.
\]
Let $C_Q$ denote the affine cone over $Q$,
let $\Sigma_Q$ denote its link, and set
\[
K:=\{(0,e^{i\theta},0,0):\theta\in\mathbb R\}
\subset\Sigma_Q.
\]
Away from the complex line $C_p$ over $p$,
the cone $C_\varepsilon$ is parametrized by
the homogeneous graph
\[
G_\varepsilon(z)
=(\varepsilon h(z),z_1,z_2,z_3),
\]
where
\[
h(z)=
\begin{cases}
z_1z_2/z_3 & \text{on }\{z_3\neq0\},\\
z_1^2/z_2 & \text{on }\{z_2\neq0\}.
\end{cases}
\]
The two expressions agree on their overlap
by the defining equation of $C_Q$ and cover
$C_Q\setminus C_p$. Thus, the maps
\[
\Phi_\varepsilon(z)
:=\frac{G_\varepsilon(z)}
{|G_\varepsilon(z)|},
\qquad z\in\Sigma_Q\setminus K,
\]
give smooth identifications with their images
in $\Sigma_\varepsilon$ and converge smoothly
to the inclusion on compact subsets of
$\Sigma_Q\setminus K$.

Since the conic $Q$ lies in the plane
$\{z_0=0\}$ and $H^1(Q,\CO_Q(1))=0$, its normal
bundle in $\CP^3$ splits as
$\mathcal N_Q\simeq\CO_Q(2)\oplus\CO_Q(1)$. Under
the identification $Q\simeq\CP^1$, we have
$\CO_Q(1)\simeq\CO_{\CP^1}(2)$, and hence
\[
\mathcal N_Q\otimes\CO_Q(-2)\simeq
\CO_{\CP^1}\oplus\CO_{\CP^1}(-2).
\]
Thus, $h^0(Q,\mathcal N_Q\otimes\CO_Q(-2))=1$.
By Theorem \ref{thm: complex}, the cone $C_Q$ is
not strictly stable, and by Theorem \ref{thm: main}
there is a nonzero normal section $v_0$ on
$\Sigma_Q$ satisfying
\[
Bv_0=0,\qquad J_{\Sigma_Q}v_0=0.
\]

For sufficiently small $\delta>0$, choose
smooth Hopf-invariant logarithmic cutoff
functions\footnote{For example, set
$\chi_\delta(\sigma)
:= \eta\left(\frac{\log(\rho/\delta^2)}{|\log\delta|}\right)$,
where $\eta\in C^\infty(\mathbb R;[0,1])$ is identically
zero on $(-\infty,0]$ and identically one on $[1,\infty)$.
Hopf invariance follows from that of $\rho$, since
$K$ is invariant under the Hopf action.} $\chi_\delta$ satisfying
$0\le\chi_\delta\le1$ and
\[
\chi_\delta=
\begin{cases}
0 & \text{if }\rho\le\delta^2,\\
1 & \text{if }\rho\ge\delta,
\end{cases}
\]
where $\rho$ denotes the distance to $K$
in $\Sigma_Q$. We may choose the cutoffs
such that
\[
|\nabla_\Sigma\chi_\delta|
\le\frac{c}{\rho|\log\delta|}
\]
on the transition annulus. Since $K$ is a
smooth embedded submanifold of real
codimension 2 in $\Sigma_Q$, integration gives
\[\int_{\Sigma_Q}
|\nabla_\Sigma\chi_\delta|^2 \le
\frac{c}{|\log\delta|^2}
\int_{\delta^2}^{\delta}\frac{d\rho}{\rho}
\le \frac{c}{|\log\delta|}.
\]
By the first-order product rule and the
identity $Bv_0=0$, we obtain
\[\langle J_{\Sigma_Q}(\chi_\delta v_0),
\chi_\delta v_0\rangle_{L^2(\Sigma_Q)} =\|B(\chi_\delta v_0)\|_{L^2(\Sigma_Q)}^2 \le c\int_{\Sigma_Q}
|\nabla_\Sigma\chi_\delta|^2|v_0|^2 \le \frac{c}{|\log\delta|},
\]
where we used Theorem \ref{thm: main} and the boundedness
of $v_0$. On the other hand, by dominated
convergence we have
\[
\|\chi_\delta v_0\|_{L^2(\Sigma_Q)}^2
\rightarrow
\|v_0\|_{L^2(\Sigma_Q)}^2>0 \text{ as } \delta \downarrow 0.
\]

Fix $\delta>0$. Using the maps
$\Phi_\varepsilon$ and Euclidean orthogonal
projection onto the normal bundle of
$C_\varepsilon$, transfer $\chi_\delta v_0$
to a normal section $v_{\varepsilon,\delta}$
on $\Sigma_\varepsilon$, extending it by zero.
Since the support of $\chi_\delta v_0$ is
compactly contained in $\Sigma_Q\setminus K$,
smooth convergence of the links on this
support gives
\[\lim_{\varepsilon \rightarrow 0^+}
\frac{\langle J_{\Sigma_\varepsilon}
v_{\varepsilon,\delta},
v_{\varepsilon,\delta}\rangle_{L^2}}
{\|v_{\varepsilon,\delta}\|_{L^2}^2} =
\frac{\langle J_{\Sigma_Q}(\chi_\delta v_0),
\chi_\delta v_0\rangle_{L^2}}
{\|\chi_\delta v_0\|_{L^2}^2}.
\]
By the spectral characterization of $d_0$
in Theorem \ref{thm: main}, it follows that
\[
0\le\limsup_{\varepsilon\downarrow0}
d_0(C_\varepsilon)
\le\frac{c}{|\log\delta|}
\]
for all sufficiently small $\delta>0$.
Letting $\delta\downarrow0$ gives the
desired conclusion. \qed

\begin{remark}
The
first-order representation $J_\Sigma=B^*B$ established
in Theorem \ref{thm: main} plays an important role in the preceding proof. Since $Bv_0=0$,
the error introduced by cutting off the critical Jacobi
field involves only first derivatives of the cutoff.
As the degeneration set has real codimension two in the
link, logarithmic cutoffs suffice to make this error
arbitrarily small. This allows us to transfer the
critical Jacobi field of the limiting cone to the
approximating cones, thereby obtaining normal sections
whose Rayleigh quotients tend to zero.
\end{remark}

\subsection{Proof of Proposition \ref{prop: SL3failure}}
For each integer $N\ge2$, set \[\alpha=\alpha_N:=(N-1)/N\]
and let \[\Sigma_N:=T_{N-1,N}\subset\BS^5\] be the embedded
minimal Legendrian tori constructed by Haskins
\cite[Theorem 5.4]{Ha04}. Since $N(N-1)$ is even,
the period lattice is rectangular with generators
$(2\pi N,0)$ and $(0,L_\alpha)$. By
\cite[\S6, eq. (6.3)--(6.4) \& (6.9)--(6.12)]{Ha04},
the induced metric is given by
\[
g_{\Sigma_N}=y_\alpha(t)(ds^2+dt^2),
\]
where
\begin{gather*}
y_\alpha(t)=1+\alpha-(1-\alpha^2)
\operatorname{sn}^2(r_\alpha t,k_\alpha),\\
L_\alpha=\frac{4K(k_\alpha)}{r_\alpha},
\qquad r_\alpha^2=1+2\alpha,\qquad
k_\alpha^2=\frac{1-\alpha^2}{1+2\alpha}.
\end{gather*}
Here, $\operatorname{sn}(\cdot,k)$ denotes the Jacobi
elliptic sine function with modulus $k$, and $K(k)$
denotes the complete elliptic integral of the first
kind (see \cite[Appendix A]{Ha04} for the definition and its relevant properties). Let $C_N$ be the special Lagrangian cone over
$\Sigma_N$, after fixing its constant phase.

Since $y_\alpha$ depends only on $t$, separation
of variables reduces the scalar eigenvalue problem
on $\Sigma_N$ to
\begin{equation}\label{eq: SL3 Fourier}
-h''+(j/N)^2h=\lambda y_\alpha h,
\qquad j\in\BZ,
\end{equation}
where $h$ is $L_\alpha$-periodic.
Choose $j_N$ to be an integer nearest to
$N\sqrt{3/2}$ and let $\lambda_N$ be the least
eigenvalue of \eqref{eq: SL3 Fourier} with $j=j_N$.
Since $y_\alpha=2+O(N^{-1})$ uniformly, the Rayleigh
principle gives
\[
\frac{(j_N/N)^2}{\max y_\alpha}
\le\lambda_N\le
\frac{(j_N/N)^2}{\min y_\alpha}.
\]
Hence, $\lambda_N=3/4+O(N^{-1})$, and
\eqref{eq: SLgap} with $n=3$ gives
\begin{equation}\label{eq: SL3 upper}
d_0(C_N)\le
\left(\sqrt{\lambda_N+\frac14}-1\right)^2
=O(N^{-2}).
\end{equation}

It remains to show that $C_N$ is strictly stable
along a subsequence. By Theorem \ref{thm: SL},
we just need to exclude $3/4$ from the scalar spectrum
of $\Sigma_N$. Set $\epsilon:=1/N$ and introduce
the $2\pi$-periodic coordinate $\theta:=2\pi t/L_\alpha$.
By \eqref{eq: SL3 Fourier}, $3/4\in S_0$ if and
only if for some
$j\in\BZ$ we have that $-(j/N)^2$ is an eigenvalue of the operator
\[
H_\epsilon:=-\nu_\epsilon^2\partial_\theta^2
-\frac34y_\alpha,
\qquad
\nu_\epsilon:=\frac{2\pi}{L_\alpha}.
\]
Since $\nu_\epsilon^2=3+O(\epsilon)$ and
$y_\alpha=2+O(\epsilon)$ uniformly, the min--max
principle shows that $H_\epsilon$ has precisely
one nonpositive eigenvalue $e_0(\epsilon)$ for
$\epsilon$ sufficiently small. Thus,
\begin{equation}\label{eq: SL3 critical}
3/4\in S_0
\quad\Longleftrightarrow\quad
N\sqrt{-e_0(1/N)}\in\BZ.
\end{equation}

We compute the first-order asymptotics of
$e_0(\epsilon)$. Since $k_\alpha^2=O(\epsilon)$,
the standard small-modulus expansions of the
elliptic integral and the Jacobi elliptic sine give
\[
\operatorname{sn}(r_\alpha t,k_\alpha)
=\sin\theta+O(\epsilon),
\]
uniformly in $\theta$. Therefore,
\[
y_\alpha=2-2\epsilon+\epsilon\cos(2\theta)
+O(\epsilon^2).
\]
In particular, denoting period averages by an
overline, we have
\[\overline{y_\alpha}=2-2\epsilon+O(\epsilon^2), \qquad
M_\epsilon:=\|y_\alpha-\overline{y_\alpha}\|_{L^\infty}
=O(\epsilon).\]

Equip $\BS^1$ with the normalized measure
$(2\pi)^{-1}d\theta$. Writing a unit test function
as $c+w$, where $c$ is constant and $\overline w=0$,
the Poincar\'e inequality gives
\begin{align*}
&\left\langle
\left(H_\epsilon+\frac34\overline{y_\alpha}\right)
(c+w),c+w\right\rangle_{L^2}\\
&\qquad\ge
\left(\nu_\epsilon^2-\frac34M_\epsilon\right)
\|w\|_{L^2}^2
-\frac32M_\epsilon\|w\|_{L^2}
\ge-O(\epsilon^2).
\end{align*}
On the other hand, testing with a constant
function gives the reverse bound up to
$O(\epsilon^2)$. Hence,
\[
-e_0(\epsilon)
=\frac34\overline{y_\alpha}+O(\epsilon^2)
=\frac32(1-\epsilon)+O(\epsilon^2).
\]
It follows that
\[
N\sqrt{-e_0(1/N)}
=\sqrt{\frac32}\left(N-\frac12\right)+O(N^{-1}).
\]
Since $\sqrt{3/2}$ is irrational, there exists
a subsequence of integers $N\to\infty$ for which
\[
\dist\left(\sqrt{\frac32}
\left(N-\frac12\right),\BZ\right)\ge\frac14.
\]
Along this subsequence,
$N\sqrt{-e_0(1/N)}\notin\BZ$ for sufficiently
large $N$. By \eqref{eq: SL3 critical} and
Theorem \ref{thm: SL}, the corresponding cones
are strictly stable. Combining this with
\eqref{eq: SL3 upper}, we conclude that
\[
0<d_0(C_N)=O(N^{-2})
\]
along the desired subsequence. \qed

\begin{remark}
   The proof of Proposition \ref{prop: SL3failure} suggests the following geometric mechanism by which the stability constants degenerate:
\[
\underbrace{\text{Increasing period}}_{\text{Geometry}}
\quad\Longrightarrow\quad
\underbrace{\text{Denser frequencies}}_{\text{Spectral clustering near } 3/4}
\quad\Longrightarrow\quad
\underbrace{d_0(C_N)\to0}_{\text{Stability degenerates}}.
\]
\end{remark}

\subsection{Proof of Proposition \ref{prop: SL4failure}}
Regard $\BR^8$ as a flat hyperk\"ahler space with
complex structures $I,J$, and $K:=IJ$, and choose
$I$-holomorphic coordinates in which
\[
\Omega_I=dz_0\wedge dz_1+dz_2\wedge dz_3
=\omega_J+i\omega_K.
\]
For $\kappa>1$, consider the twisted cubic
$X_\kappa\subset\mathbb{CP}^3$ given by
\begin{equation}\label{eq: Legendrian cubic}
X_\kappa:=
\left\{
[s^3:t^3:\kappa s^2t:-3\kappa^{-1}st^2]:
[s:t]\in\mathbb{CP}^1
\right\}.
\end{equation}
In the affine coordinate $u=t/s$, the holomorphic
lift $P(u)=(1,u^3,\kappa u,-3\kappa^{-1}u^2)$
satisfies
\[
\Omega_I(P,P')=3u^2-6u^2+3u^2=0.
\]
Thus, $X_\kappa$ is Legendrian with respect to the
holomorphic contact structure induced by $\Omega_I$
(see \cite{Bry82b} and \cite[\S2]{Kalinin}), or, equivalently, the
affine cone $C_\kappa$ over $X_\kappa$ is complex
Lagrangian with respect to $I$. By hyperk\"ahler
rotation (see \cite[\S3]{Hitchin}), $C_\kappa$ is
special Lagrangian with respect to $J$ after
fixing its constant phase. As in the proof of Proposition \ref{prop: Cfailure},
the link $\Sigma_\kappa$ of $C_\kappa$ is diffeomorphic
to the unit circle bundle of
$\CO_{\mathbb{CP}^1}(-3)$, which can be identified with $\BS^3/\BZ_3$.
In particular, we have $b_1(\Sigma_\kappa)=0$ so
$C_\kappa$ is strictly stable for every $\kappa>1$
by Theorem \ref{thm: SL}.

We now prove the upper bound for $d_0(C_\kappa)$.
Equip $X_\kappa$ with the restriction of the
Fubini--Study metric, normalized as in
Section \ref{sec: Dol}. Since the restriction of
the Hopf projection
$\pi:\Sigma_\kappa\to X_\kappa$ is a Riemannian
submersion with fibers of constant length $2\pi$,
the Rayleigh quotients of $f$ and $f\circ\pi$
agree for every nonzero mean-zero function $f$
on $X_\kappa$. Hence,
\begin{equation}\label{eq: Hopf eigenvalue}
\lambda_1(\Sigma_\kappa)\le\lambda_1(X_\kappa).
\end{equation}
We claim that
\begin{equation}\label{eq: cubic eigenvalue}
\lambda_1(X_\kappa)=O((\log\kappa)^{-1}).
\end{equation}
Indeed, making the changes of coordinates
$u=x/\kappa$ and $v:=s/t=y/\sqrt{\kappa}$ in
\eqref{eq: Legendrian cubic}, respectively, gives
\begin{align*}
[1:\kappa^{-3}x^3:x:-3\kappa^{-3}x^2]
&\longrightarrow[1:0:x:0],\\
[\kappa^{-3/2}y^3:1:y^2:-3\kappa^{-3/2}y]
&\longrightarrow[0:1:y^2:0],
\end{align*}
smoothly on compact subsets of $\BC$. Since the
limiting parametrizations are immersive on
$\{|x|\le1\}$ and $\{1/2\le|y|\le1\}$,
there exists a constant $c>0$,
independent of $\kappa$, such that
\[
\operatorname{Area}(\{|u|\le\kappa^{-1/2}\})\ge c,
\qquad
\operatorname{Area}(\{|u|\ge1\})\ge c
\]
for all sufficiently large $\kappa$.

Consider the logarithmic cutoff function
\[
F_\kappa(u):=
\begin{cases}
1 & |u|\le\kappa^{-1/2},\\[2pt]
-\dfrac{2\log|u|}{\log\kappa}
& \kappa^{-1/2}<|u|<1,\\[6pt]
0 & |u|\ge1.
\end{cases}
\]
By conformal invariance of the Dirichlet energy,
\[
\int_{X_\kappa}|\nabla F_\kappa|^2
=\frac{8\pi}{(\log\kappa)^2}
\int_{\kappa^{-1/2}}^1\frac{d\rho}{\rho}
=\frac{4\pi}{\log\kappa}.
\]
On the other hand, denoting the average of
$F_\kappa$ by $\overline{F_\kappa}$, the preceding
area estimates give
\[
\int_{X_\kappa}|F_\kappa-\overline{F_\kappa}|^2
\ge c\left((1-\overline{F_\kappa})^2+
\overline{F_\kappa}^{\,2}\right)\ge c/2.
\]
Using $F_\kappa-\overline{F_\kappa}$ as a test
function in the Rayleigh quotient for
$\lambda_1(X_\kappa)$ proves
\eqref{eq: cubic eigenvalue}. Finally, by \eqref{eq: SLgap} with $n=4$,
\eqref{eq: Hopf eigenvalue}, and
\eqref{eq: cubic eigenvalue}, we have
\begin{align*}
0<d_0(C_\kappa) \le\left(\sqrt{1+\lambda_1(\Sigma_\kappa)}-1\right)^2 \le\frac14\lambda_1(\Sigma_\kappa)^2
=O((\log\kappa)^{-2}),
\end{align*}
as desired. \qed

\begin{remark}
In this case, the stability constants degenerate by the following mechanism:
\[
\underbrace{\text{Long conformal neck}}_{\text{Geometry}}
\quad\Longrightarrow\quad
\underbrace{\lambda_1(\Sigma_\kappa)\to0}_{\text{Spectral degeneration}}
\quad\Longrightarrow\quad
\underbrace{d_0(C_\kappa)\to0}_{\text{Stability degenerates}}.
\]
In contrast to the three-dimensional special Lagrangian
examples, where the increasing period allows scalar
Laplace eigenvalues to approach a positive critical
value, the degeneration here is caused by the first
positive scalar Laplace eigenvalue approaching zero.
The conformal invariance of the Dirichlet energy in
real dimension two is particularly useful in the
preceding proof, as it allows us to construct test
functions of arbitrarily small energy without
estimating the induced metric along the neck.
\end{remark}

\clearpage
\section{Figures}\label{app: figures}
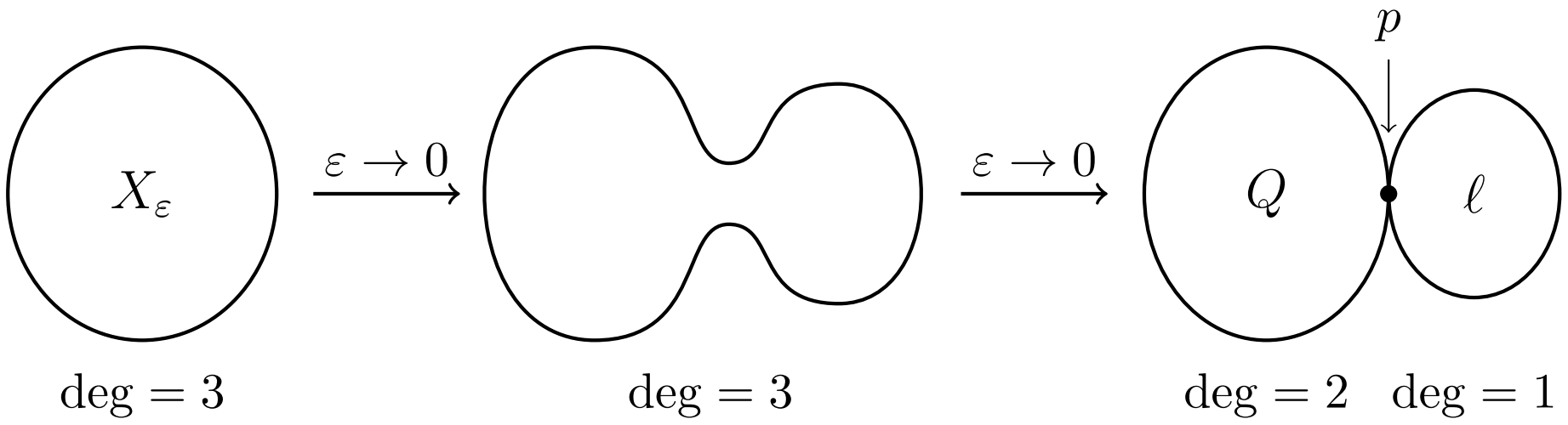
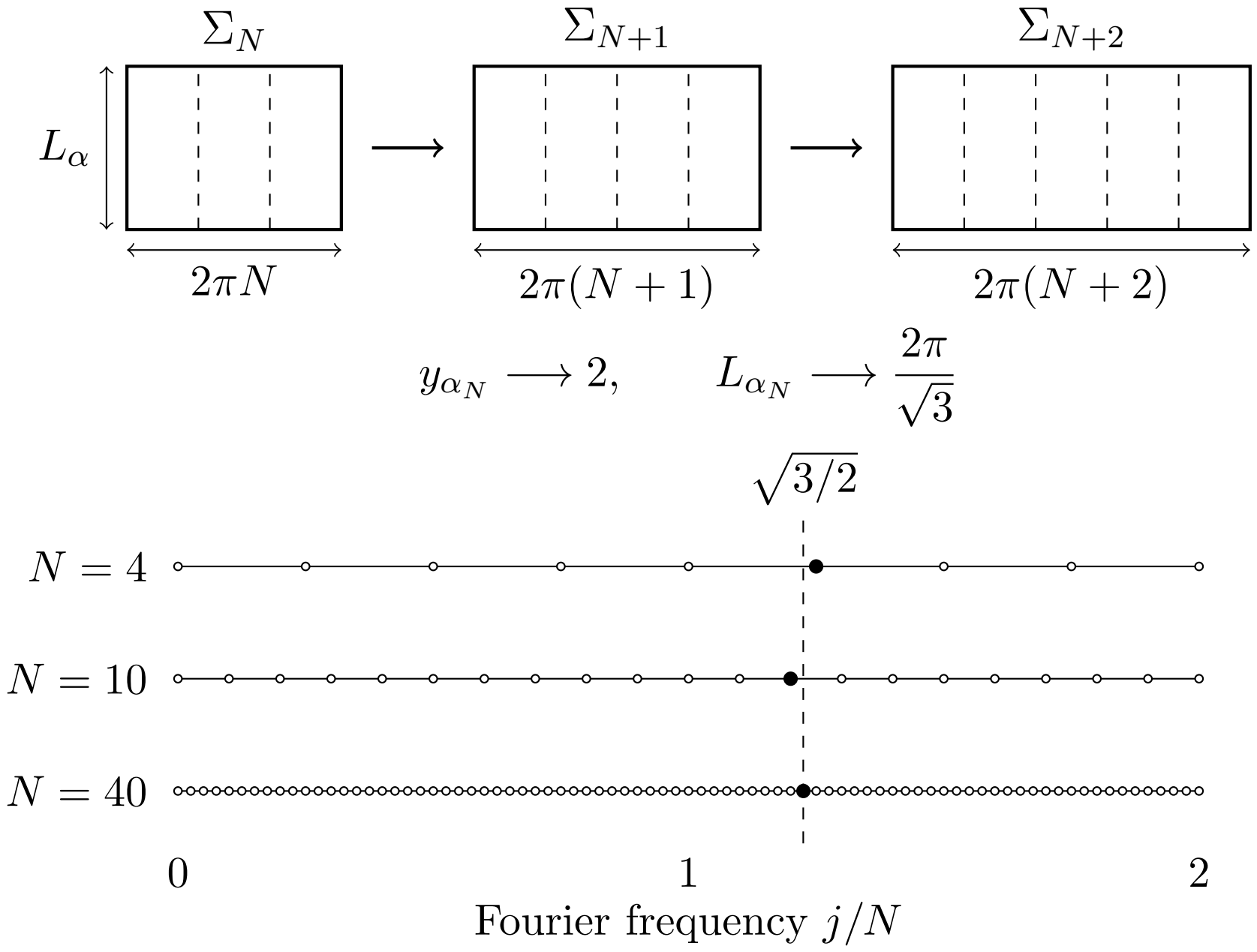
\begin{figure}[H]
\centering
\begin{tikzpicture}[scale=0.95, thick]

\draw (0,0) ellipse (1.1 and 1.2);
\node[font=\large] at (0,0) {$X_{\varepsilon}$};
\node at (0,-1.65) {$\deg=3$};

\draw[->] (1.4,0) -- (2.6,0)
    node[midway,above] {$\varepsilon\rightarrow0$};

\begin{scope}[shift={(4.5,0)}]
\draw
    (0.3,0.25)
    .. controls (-0.1,0.25) and (0.1,1.2)
        .. (-0.8,1.2)
    .. controls (-2.0,1.2) and (-2.0,-1.2)
        .. (-0.8,-1.2)
    .. controls (0.1,-1.2) and (-0.1,-0.25)
        .. (0.3,-0.25)
    .. controls (0.7,-0.25) and (0.5,-0.9)
        .. (1.2,-0.9)
    .. controls (2.1,-0.9) and (2.1,0.9)
        .. (1.2,0.9)
    .. controls (0.5,0.9) and (0.7,0.25)
        .. (0.3,0.25)
    -- cycle;
\node at (0.15,-1.65) {$\deg=3$};
\end{scope}

\draw[->] (6.7,0) -- (7.9,0)
    node[midway,above] {$\varepsilon\rightarrow0$};

\draw (9.2,0) ellipse (1 and 1.2);
\node[font=\large] at (9.2,0) {$Q$};
\node at (9.2,-1.65) {$\deg=2$};

\draw (10.9,0) ellipse (0.7 and 0.85);
\node[font=\large] at (10.9,0) {$\ell$};
\node at (10.9,-1.65) {$\deg=1$};

\fill (10.2,0) circle (2pt);
\draw[->,thin] (10.2,1.1) -- (10.2,0.5);
\node[above] at (10.2,1.1) {$p$};

\end{tikzpicture}
\caption{Schematic depicting the degeneration of the
twisted cubic $X_{\varepsilon}$ to $Q\cup\ell$, where the conic $Q$ and the
projective line $\ell$ meet at $p$.}
\label{fig: cubic degeneration}
\end{figure}

We have collected Figures \ref{fig: cubic degeneration}, \ref{fig: Haskins degeneration}, and \ref{fig: Legendrian degeneration} below to provide the reader with intuition for how spectral degeneracy can occur.

\begin{figure}[H]
\centering
\begin{tikzpicture}[scale=0.9]

\foreach \x/\w/\m/\lab/\per in
    {0/2.1/3/N/N,3.4/2.8/4/{N+1}/(N+1),
     7.5/3.5/5/{N+2}/(N+2)} {

    \draw[thick] (\x,0) rectangle ++(\w,1.6);

    \pgfmathtruncatemacro{\last}{\m-1}
    \foreach \j in {1,...,\last} {
        \draw[dashed,thin]
        ({\x+\j*\w/\m},0) --
        ({\x+\j*\w/\m},1.6);
    }

    \node[above,font=\large] at ({\x+\w/2},1.6)
        {$\Sigma_{\lab}$};

    \draw[<->,thin] (\x,-0.2) --
        ({\x+\w},-0.2)
        node[midway,below] {$2\pi\per$};
}

\draw[<->,thin] (-0.2,0) -- (-0.2,1.6)
    node[midway,left] {$L_\alpha$};

\draw[->,thick] (2.4,0.8) -- (3.1,0.8);
\draw[->,thick] (6.5,0.8) -- (7.2,0.8);

\node at (5.5,-1.45)
    {$y_{\alpha_N}\longrightarrow2,\qquad
      L_{\alpha_N}\longrightarrow
      \dfrac{2\pi}{\sqrt3}$};

\begin{scope}[shift={(0.5,-3.3)}]

\pgfmathsetmacro{\target}{5*sqrt(3/2)}

\draw[dashed,thin]
    (\target,0.45) -- (\target,-2.8);

\node[above] at (\target,0.45)
    {$\sqrt{3/2}$};

\foreach \n/\y in {4/0,10/-1.1,40/-2.2} {

    \draw[thin] (0,\y) -- (10,\y);

    \node[left] at (-0.15,\y) {$N=\n$};

    \pgfmathtruncatemacro{\last}{2*\n}
    \pgfmathtruncatemacro{\nearest}
        {round(\n*sqrt(3/2))}

    \foreach \j in {0,...,\last} {
        \ifnum\j=\nearest
            \fill ({5*\j/\n},\y) circle (2pt);
        \else
            \filldraw[fill=white,thin] ({5*\j/\n},\y) circle (1.1pt);
        \fi
    }
}

\foreach \k in {0,1,2} {
    \node at ({5*\k},-3) {$\k$};
}

\node at (5,-3.5) {Fourier frequency $j/N$};

\end{scope}
\end{tikzpicture}

\[
\frac{j_N}{N}\longrightarrow\sqrt{\frac32}
\quad\Longrightarrow\quad
\lambda_N\longrightarrow\frac34
\quad\Longrightarrow\quad
d_0(C_N)\longrightarrow0.
\]

\caption{Depiction of the spectral degeneration
in Proposition~\ref{prop: SL3failure}. The upper diagram depicts the
fundamental rectangles of successive tori, with opposite
sides identified and dashed lines subdividing the symmetry
direction into intervals of length $2\pi$. The lower
diagram depicts the admissible Fourier frequencies $j/N$.
The vertical dashed line marks the target frequency
$\sqrt{3/2}$, corresponding in the limit to the critical
scalar Laplace eigenvalue $3/4$. The filled dots indicate
the nearest admissible frequencies, while the open dots
represent the remaining admissible frequencies in the
displayed interval. Here, $y_{\alpha_N}$ is the conformal
factor of the induced metric
$g_{\Sigma_N}=y_{\alpha_N}(t)(ds^2+dt^2)$ from the proof of
Proposition~\ref{prop: SL3failure}.}
\label{fig: Haskins degeneration}
\end{figure}

\begin{figure}[H]
\centering
\begin{tikzpicture}[scale=0.95]

\draw[thick] (0,0) ellipse (0.85 and 1);
\node[font=\large] at (0,0) {$X_\kappa$};

\draw[->,thick] (1.1,0) -- (2.3,0)
    node[midway,above] {$\kappa\to\infty$};

\draw[thick]
    (4.1,0.25)
    .. controls (3.7,0.25) and (3.9,1)
        .. (3.2,1)
    .. controls (2.2,1) and (2.2,-1)
        .. (3.2,-1)
    .. controls (3.9,-1) and (3.7,-0.25)
        .. (4.1,-0.25)
    -- (7.5,-0.25)
    .. controls (7.9,-0.25) and (7.7,-1)
        .. (8.4,-1)
    .. controls (9.4,-1) and (9.4,1)
        .. (8.4,1)
    .. controls (7.7,1) and (7.9,0.25)
        .. (7.5,0.25)
    -- cycle;

\draw[dashed,thin] (4.1,-0.25) -- (4.1,0.25);
\draw[dashed,thin] (7.5,-0.25) -- (7.5,0.25);

\node at (3.2,0) {$F_\kappa=1$};
\node at (8.4,0) {$F_\kappa=0$};

\node[below,font=\small] at (3.2,-1.1)
    {$\operatorname{Area}\geq c$};
\node[below,font=\small] at (8.4,-1.1)
    {$\operatorname{Area}\geq c$};

\node[above] at (5.8,0.3) {Conformal neck};

\draw[thick] (0,-2.8) circle (0.9);
\draw[thick] (0,-2.8) circle (0.25);
\draw[dashed,thin] (0.25,-2.8) -- (0.9,-2.8);

\node[below] at (0,-3.85)
    {$\kappa^{-1/2}<|u|<1$};

\draw[->,thick] (1.2,-2.8) -- (3.6,-2.8)
    node[midway,above] {$t=\log|u|$};

\draw[thick] (4.1,-2.2) -- (7.5,-2.2);
\draw[thick] (4.1,-3.4) -- (7.5,-3.4);
\draw[thick] (4.1,-2.8) ellipse (0.25 and 0.6);
\draw[thick] (7.5,-2.8) ellipse (0.25 and 0.6);

\draw[<->,thin] (4.1,-3.65) -- (7.5,-3.65)
    node[midway,below]
    {$L_\kappa=\frac12\log\kappa$};

\draw[->,thin] (3.1,-5.8) -- (9,-5.8)
    node[right] {$t$};
\draw[->,thin] (3.1,-5.8) -- (3.1,-4.3)
    node[above] {$F_\kappa$};

\draw[dashed,thin] (4.1,-4.3) -- (4.1,-5.8);
\draw[dashed,thin] (7.5,-4.3) -- (7.5,-5.8);

\draw[thick] (3.1,-4.6) -- (4.1,-4.6)
    -- (7.5,-5.8) -- (8.7,-5.8);

\node[left] at (3.1,-4.6) {$1$};
\node[left] at (3.1,-5.8) {$0$};
\node[below] at (4.1,-5.8)
    {$-\frac12\log\kappa$};
\node[below] at (7.5,-5.8) {$0$};

\end{tikzpicture}

\[
\int_{X_\kappa}|\nabla F_\kappa|^2
=\frac{2\pi}{L_\kappa}
=\frac{4\pi}{\log\kappa}\longrightarrow0.
\]

\caption{Formation of a long conformal neck separating
two regions whose areas remain uniformly bounded away
from zero. The dashed lines in the upper diagram mark
the ends of the neck. The transition annulus
\[\{\kappa^{-1/2}<|u|<1\}\] is conformally equivalent to a flat
cylinder of length $L_\kappa=\frac12\log\kappa$ via the logarithmic coordinate $t=\log|u|$.
The lower graph depicts the cutoff $F_\kappa$, which
is constant on the two regions and varies linearly
along the conformal cylinder. As the conformal length
increases, the cutoff transitions between its two
constant values with increasingly small Dirichlet
energy, while its mean-zero part retains a uniformly
positive $L^2$ norm. This forces the associated
Rayleigh quotients, and hence the stability constants
of the cones, to tend to zero.}
\label{fig: Legendrian degeneration}
\end{figure}

\clearpage

\printbibliography

@article{All72,
    AUTHOR = {Allard, William K.},
     TITLE = {On the first variation of a varifold},
   JOURNAL = {Ann. of Math. (2)},
  FJOURNAL = {Annals of Mathematics. Second Series},
    VOLUME = {95},
      YEAR = {1972},
     PAGES = {417--491},
      ISSN = {0003-486X},
   MRCLASS = {49F20},
  MRNUMBER = {307015},
MRREVIEWER = {M.\ Klingmann},
       DOI = {10.2307/1970868},
       URL = {https://doi.org/10.2307/1970868},
}

@article{Urb03,
    AUTHOR = {Urbano, Francisco},
     TITLE = {Second variation of compact minimal {L}egendrian submanifolds
              of the sphere},
   JOURNAL = {Michigan Math. J.},
  FJOURNAL = {Michigan Mathematical Journal},
    VOLUME = {51},
      YEAR = {2003},
    NUMBER = {2},
     PAGES = {437--447},
      ISSN = {0026-2285,1945-2365},
   MRCLASS = {53C42},
  MRNUMBER = {1992956},
MRREVIEWER = {Bang-yen\ Chen},
       DOI = {10.1307/mmj/1060013206},
       URL = {https://doi.org/10.1307/mmj/1060013206},
}

@unpublished{HLS26,
  author = {Halavati, Aria and Lihn, Zachary
            and Spolaor, Luca},
  title = {The singular set of an area minimizing
           hypersurface in nine dimensions},
  year = {2026},
  note = {Research draft (computer-assisted), version of December 14, available at \url{https://ariahala.github.io/projects/r9.html}},
  url = {https://ariahala.github.io/projects/r9.html}
}

@article{Per02b,
    AUTHOR = {Perdomo, Oscar},
     TITLE = {Stable minimal cones in {$\Bbb R^8$} and {$\Bbb R^9$} with
              constant scalar curvature},
   JOURNAL = {Rev. Colombiana Mat.},
  FJOURNAL = {Revista Colombiana de Matem\'{a}ticas},
    VOLUME = {36},
      YEAR = {2002},
    NUMBER = {2},
     PAGES = {97--106},
      ISSN = {0034-7426,2357-4100},
   MRCLASS = {53C42},
  MRNUMBER = {2049712},
MRREVIEWER = {Qing\ Ming\ Cheng},
}

@article{Maz91,
    AUTHOR = {Mazzeo, Rafe},
     TITLE = {Elliptic theory of differential edge operators. {I}},
   JOURNAL = {Comm. Partial Differential Equations},
  FJOURNAL = {Communications in Partial Differential Equations},
    VOLUME = {16},
      YEAR = {1991},
    NUMBER = {10},
     PAGES = {1615--1664},
      ISSN = {0360-5302,1532-4133},
   MRCLASS = {58G03 (35J99 47G30 47N20 58G18)},
  MRNUMBER = {1133743},
MRREVIEWER = {J\"{u}rgen\ Eichhorn},
       DOI = {10.1080/03605309108820815},
       URL = {https://doi.org/10.1080/03605309108820815},
}

@article{MV14,
    AUTHOR = {Mazzeo, Rafe and Vertman, Boris},
     TITLE = {Elliptic theory of differential edge operators, {II}:
              {B}oundary value problems},
   JOURNAL = {Indiana Univ. Math. J.},
  FJOURNAL = {Indiana University Mathematics Journal},
    VOLUME = {63},
      YEAR = {2014},
    NUMBER = {6},
     PAGES = {1911--1955},
      ISSN = {0022-2518,1943-5258},
   MRCLASS = {58J05 (35R01 58J32)},
  MRNUMBER = {3298726},
MRREVIEWER = {Pierre\ Albin},
       DOI = {10.1512/iumj.2014.63.5435},
       URL = {https://doi.org/10.1512/iumj.2014.63.5435},
}

@article{A,
    AUTHOR = {Aronszajn, N.},
     TITLE = {A unique continuation theorem for solutions of elliptic
              partial differential equations or inequalities of second
              order},
   JOURNAL = {J. Math. Pures Appl. (9)},
  FJOURNAL = {Journal de Math\'{e}matiques Pures et Appliqu\'{e}es.
              Neuvi\`eme S\'{e}rie},
    VOLUME = {36},
      YEAR = {1957},
     PAGES = {235--249},
      ISSN = {0021-7824,1776-3371},
   MRCLASS = {35.0X},
  MRNUMBER = {92067},
MRREVIEWER = {H.\ Bremekamp},
}

@article{Be26,
    AUTHOR = {Bera, Gorapada},
     TITLE = {Deformations and desingularizations of conically singular
              associative submanifolds},
   JOURNAL = {Geom. Topol.},
  FJOURNAL = {Geometry \& Topology},
    VOLUME = {30},
      YEAR = {2026},
    NUMBER = {4},
     PAGES = {1371--1449},
      ISSN = {1465-3060,1364-0380},
   MRCLASS = {53C38 (32Q60 32Q65 53C25 53C29 53C40 58K60)},
  MRNUMBER = {5101080},
       DOI = {10.2140/gt.2026.30.1371},
       URL = {https://doi.org/10.2140/gt.2026.30.1371},
}

@misc{BOS26,
  author = {Bhattacharya, Arunima and Orriols, Gerard and Skorobogatova, Anna},
  title = {Sharp partial regularity of {H}amiltonian stationary and special {L}agrangian graphs},
  note = {Preprint, arXiv:2608.27324},
  year = {2026}
}

@article{CHS84,
    AUTHOR = {Caffarelli, Luis and Hardt, Robert and Simon, Leon},
     TITLE = {Minimal surfaces with isolated singularities},
   JOURNAL = {Manuscripta Math.},
  FJOURNAL = {Manuscripta Mathematica},
    VOLUME = {48},
      YEAR = {1984},
    NUMBER = {1-3},
     PAGES = {1--18},
      ISSN = {0025-2611,1432-1785},
   MRCLASS = {53A10 (49F10)},
  MRNUMBER = {753722},
       DOI = {10.1007/BF01168999},
       URL = {https://doi.org/10.1007/BF01168999},
}

@misc{De12,
  author = {Demailly, Jean-Pierre},
  title = {Complex Analytic and Differential Geometry},
  note = {Online monograph, version of June 21, 2012, available at \url{https://www-fourier.univ-grenoble-alpes.fr/~demailly/manuscripts/agbook.pdf}},
  url = {https://www-fourier.univ-grenoble-alpes.fr/~demailly/manuscripts/agbook.pdf},
  year = {2012}
}

@article{DVV90,
    AUTHOR = {Dillen, F. and Verstraelen, L. and Vrancken, L.},
     TITLE = {Classification of totally real {$3$}-dimensional submanifolds
              of {$S^6(1)$} with {$K\ge 1/16$}},
   JOURNAL = {J. Math. Soc. Japan},
  FJOURNAL = {Journal of the Mathematical Society of Japan},
    VOLUME = {42},
      YEAR = {1990},
    NUMBER = {4},
     PAGES = {565--584},
      ISSN = {0025-5645,1881-1167},
   MRCLASS = {53C40 (53C15)},
  MRNUMBER = {1069845},
MRREVIEWER = {Kouei\ Sekigawa},
       DOI = {10.2969/jmsj/04240565},
       URL = {https://doi.org/10.2969/jmsj/04240565},
}

@article{BD2,
    AUTHOR = {Dimler, Bryan},
     TITLE = {Partial regularity for {L}ipschitz solutions to the minimal
              surface system},
   JOURNAL = {Calc. Var. Partial Differential Equations},
  FJOURNAL = {Calculus of Variations and Partial Differential Equations},
    VOLUME = {62},
      YEAR = {2023},
    NUMBER = {9},
     PAGES = {Paper No. 260, 30},
      ISSN = {0944-2669,1432-0835},
   MRCLASS = {35J47 (35J50 35J60 49Q05 49Q15 49Q20)},
  MRNUMBER = {4660718},
MRREVIEWER = {Giorgio\ Saracco},
       DOI = {10.1007/s00526-023-02591-7},
       URL = {https://doi.org/10.1007/s00526-023-02591-7},
}

@misc{Dim25,
  author = {Dimler, Bryan},
  title = {Minimal submanifolds with multiple isolated singularities},
  note = {arXiv preprint: 2409.20327},
  year = {2025}
}

@article{DL252,
    AUTHOR = {Dimler, Bryan and Lee, Jooho},
     TITLE = {Strict stability of calibrated cones},
   JOURNAL = {Proc. Amer. Math. Soc.},
  FJOURNAL = {Proceedings of the American Mathematical Society},
    VOLUME = {153},
      YEAR = {2025},
    NUMBER = {10},
     PAGES = {4411--4422},
      ISSN = {0002-9939,1088-6826},
   MRCLASS = {53A10 (53C38)},
  MRNUMBER = {4949773},
MRREVIEWER = {Kotaro\ Kawai},
       DOI = {10.1090/proc/17296},
       URL = {https://doi.org/10.1090/proc/17296},
}

@misc{DZ26,
  author = {Ding, Qi and Zhang, Lei},
  title = {Integrability of {L}awson--{O}sserman cone and its applications},
  note = {Preprint, arXiv:2605.24916},
  year = {2026}
}

@book{Fed69,
    AUTHOR = {Federer, Herbert},
     TITLE = {Geometric measure theory},
    SERIES = {Die Grundlehren der mathematischen Wissenschaften, Band 153},
 PUBLISHER = {Springer-Verlag New York, Inc., New York},
      YEAR = {1969},
   MRCLASS = {28.80 (26.00)},
  MRNUMBER = {257325},
MRREVIEWER = {J.\ E.\ Brothers},
}

@article{FHN21,
    AUTHOR = {Foscolo, Lorenzo and Haskins, Mark and Nordstr\"{o}m,
              Johannes},
     TITLE = {Complete noncompact {$\rm G_2$}-manifolds from asymptotically
              conical {C}alabi-{Y}au 3-folds},
   JOURNAL = {Duke Math. J.},
  FJOURNAL = {Duke Mathematical Journal},
    VOLUME = {170},
      YEAR = {2021},
    NUMBER = {15},
     PAGES = {3323--3416},
      ISSN = {0012-7094,1547-7398},
   MRCLASS = {53C29 (14J32 53C25)},
  MRNUMBER = {4324180},
MRREVIEWER = {Marco\ Freibert},
       DOI = {10.1215/00127094-2020-0092},
       URL = {https://doi.org/10.1215/00127094-2020-0092},
}

@book{GH78,
    AUTHOR = {Griffiths, Phillip and Harris, Joseph},
     TITLE = {Principles of algebraic geometry},
    SERIES = {Pure and Applied Mathematics},
 PUBLISHER = {Wiley-Interscience [John Wiley \& Sons], New York},
      YEAR = {1978},
      ISBN = {0-471-32792-1},
   MRCLASS = {14-01},
  MRNUMBER = {507725},
MRREVIEWER = {Gerhard\ Pfister},
}

@article{HS85,
    AUTHOR = {Hardt, Robert and Simon, Leon},
     TITLE = {Area minimizing hypersurfaces with isolated singularities},
   JOURNAL = {J. Reine Angew. Math.},
  FJOURNAL = {Journal f\"{u}r die Reine und Angewandte Mathematik. [Crelle's
              Journal]},
    VOLUME = {362},
      YEAR = {1985},
     PAGES = {102--129},
      ISSN = {0075-4102,1435-5345},
   MRCLASS = {49F10 (58E12)},
  MRNUMBER = {809969},
MRREVIEWER = {A.\ Averna},
       DOI = {10.1515/crll.1985.362.102},
       URL = {https://doi.org/10.1515/crll.1985.362.102},
}

@article{HL82,
    AUTHOR = {Harvey, Reese and Lawson, Jr., H. Blaine},
     TITLE = {Calibrated geometries},
   JOURNAL = {Acta Math.},
  FJOURNAL = {Acta Mathematica},
    VOLUME = {148},
      YEAR = {1982},
     PAGES = {47--157},
      ISSN = {0001-5962,1871-2509},
   MRCLASS = {53C40 (49F20 53C65 58E15 58G30)},
  MRNUMBER = {666108},
       DOI = {10.1007/BF02392726},
       URL = {https://doi.org/10.1007/BF02392726},
}

@article{Ha04,
    AUTHOR = {Haskins, Mark},
     TITLE = {The geometric complexity of special {L}agrangian
              {$T^2$}-cones},
   JOURNAL = {Invent. Math.},
  FJOURNAL = {Inventiones Mathematicae},
    VOLUME = {157},
      YEAR = {2004},
    NUMBER = {1},
     PAGES = {11--70},
      ISSN = {0020-9910,1432-1297},
   MRCLASS = {53C38 (32Q25 53C42)},
  MRNUMBER = {2135184},
MRREVIEWER = {Diego\ Matessi},
       DOI = {10.1007/s00222-003-0348-x},
       URL = {https://doi.org/10.1007/s00222-003-0348-x},
}

@article{HP06,
    AUTHOR = {Haskins, Mark and Pacini, Tommaso},
     TITLE = {Obstructions to special {L}agrangian desingularizations and
              the {L}agrangian prescribed boundary problem},
   JOURNAL = {Geom. Topol.},
  FJOURNAL = {Geometry and Topology},
    VOLUME = {10},
      YEAR = {2006},
     PAGES = {1453--1521},
      ISSN = {1465-3060,1364-0380},
   MRCLASS = {53C38 (53C42 53D12)},
  MRNUMBER = {2255504},
MRREVIEWER = {Diego\ Matessi},
       DOI = {10.2140/gt.2006.10.1453},
       URL = {https://doi.org/10.2140/gt.2006.10.1453},
}

@article{Hitchin,
    AUTHOR = {Hitchin, Nigel J.},
     TITLE = {The moduli space of special {L}agrangian submanifolds},
      NOTE = {Dedicated to Ennio De Giorgi},
   JOURNAL = {Ann. Scuola Norm. Sup. Pisa Cl. Sci. (4)},
  FJOURNAL = {Annali della Scuola Normale Superiore di Pisa. Classe di
              Scienze. Serie IV},
    VOLUME = {25},
      YEAR = {1997},
    NUMBER = {3-4},
     PAGES = {503--515},
      ISSN = {0391-173X,2036-2145},
   MRCLASS = {32Q25 (14J32 53C38 53D12 58D27)},
  MRNUMBER = {1655530},
MRREVIEWER = {Matthew\ B.\ Stenzel},
       URL = {http://www.numdam.org/item?id=ASNSP_1997_4_25_3-4_503_0},
}

@book{Huy05,
    AUTHOR = {Huybrechts, Daniel},
     TITLE = {Complex geometry: an introduction},
    SERIES = {Universitext},
 PUBLISHER = {Springer-Verlag, Berlin},
      YEAR = {2005},
      ISBN = {3-540-21290-6},
   MRCLASS = {32Qxx (14-01 32-01 32G05 32J25 53C55 53C56)},
  MRNUMBER = {2093043},
MRREVIEWER = {Richard\ P.\ Thomas},
}

@article{JoyceV,
    AUTHOR = {Joyce, Dominic},
     TITLE = {Special {L}agrangian submanifolds with isolated conical
              singularities. {V}. {S}urvey and applications},
   JOURNAL = {J. Differential Geom.},
  FJOURNAL = {Journal of Differential Geometry},
    VOLUME = {63},
      YEAR = {2003},
    NUMBER = {2},
     PAGES = {279--347},
      ISSN = {0022-040X,1945-743X},
   MRCLASS = {53C38 (32Q25)},
  MRNUMBER = {2015549},
MRREVIEWER = {Tommaso\ Pacini},
       URL = {http://projecteuclid.org/euclid.jdg/1090426679},
}

@article{Kalinin,
    AUTHOR = {Kalinin, N.},
     TITLE = {Legendrian curves in {$\Bbb CP^3$}: cubics and curves on a
              quadric surface},
   JOURNAL = {Zap. Nauchn. Sem. S.-Peterburg. Otdel. Mat. Inst. Steklov.
              (POMI)},
  FJOURNAL = {Rossi\u{\i}skaya Akademiya Nauk. Sankt-Peterburgskoe
              Otdelenie. Matematicheski\u{\i} Institut im. V. A. Steklova.
              Zapiski Nauchnykh Seminarov (POMI)},
    VOLUME = {476},
      YEAR = {2018},
     PAGES = {92--110},
      ISSN = {0373-2703},
   MRCLASS = {53D45 (14N10)},
  MRNUMBER = {3904044},
MRREVIEWER = {Gary\ P.\ Kennedy},
note = {arXiv:1607.07486},
}

@article{CW26,
  author  = {Cui, Qing and Wang, Shichao},
  title   = {A Gap for the First Jacobi Eigenvalue of Embedded
             Minimal Hypersurfaces in Spheres},
  journal = {arXiv preprint arXiv:2612.32064},
  year    = {2026},
}

@article{Ka17,
    AUTHOR = {Kawai, Kotaro},
     TITLE = {Deformations of homogeneous associative submanifolds in nearly
              parallel {$G_2$}-manifolds},
   JOURNAL = {Asian J. Math.},
  FJOURNAL = {Asian Journal of Mathematics},
    VOLUME = {21},
      YEAR = {2017},
    NUMBER = {3},
     PAGES = {429--461},
      ISSN = {1093-6106,1945-0036},
   MRCLASS = {53C38 (53C29 53C30)},
  MRNUMBER = {3672213},
MRREVIEWER = {Marco\ Freibert},
       DOI = {10.4310/AJM.2017.v21.n3.a2},
       URL = {https://doi.org/10.4310/AJM.2017.v21.n3.a2},
}

@article{LV17,
    AUTHOR = {L\^{e}, H\^{o}ng V\^{a}n and Van\v{z}ura, Ji\v{r}\'{\i}},
     TITLE = {Mc{L}ean's second variation formula revisited},
   JOURNAL = {J. Geom. Phys.},
  FJOURNAL = {Journal of Geometry and Physics},
    VOLUME = {113},
      YEAR = {2017},
     PAGES = {188--196},
      ISSN = {0393-0440,1879-1662},
   MRCLASS = {53C38 (53C40)},
  MRNUMBER = {3603764},
MRREVIEWER = {Jason\ Dean\ Lotay},
       DOI = {10.1016/j.geomphys.2016.10.002},
       URL = {https://doi.org/10.1016/j.geomphys.2016.10.002},
}

@article{LM85,
    AUTHOR = {Lockhart, Robert B. and McOwen, Robert C.},
     TITLE = {Elliptic differential operators on noncompact manifolds},
   JOURNAL = {Ann. Scuola Norm. Sup. Pisa Cl. Sci. (4)},
  FJOURNAL = {Annali della Scuola Normale Superiore di Pisa. Classe di
              Scienze. Serie IV},
    VOLUME = {12},
      YEAR = {1985},
    NUMBER = {3},
     PAGES = {409--447},
      ISSN = {0391-173X,2036-2145},
   MRCLASS = {58G15 (47A53 47F05 58G10)},
  MRNUMBER = {837256},
MRREVIEWER = {William\ Margulies},
       URL = {http://www.numdam.org/item?id=ASNSP_1985_4_12_3_409_0},
}

@article{Lo11,
    AUTHOR = {Lotay, Jason D.},
     TITLE = {Asymptotically conical associative 3-folds},
   JOURNAL = {Q. J. Math.},
  FJOURNAL = {The Quarterly Journal of Mathematics},
    VOLUME = {62},
      YEAR = {2011},
    NUMBER = {1},
     PAGES = {131--156},
      ISSN = {0033-5606,1464-3847},
   MRCLASS = {53C38 (58D27)},
  MRNUMBER = {2774358},
MRREVIEWER = {Spiro\ Karigiannis},
       DOI = {10.1093/qmath/hap036},
       URL = {https://doi.org/10.1093/qmath/hap036},
}

@article{Lo12,
    AUTHOR = {Lotay, Jason D.},
     TITLE = {Stability of coassociative conical singularities},
   JOURNAL = {Comm. Anal. Geom.},
  FJOURNAL = {Communications in Analysis and Geometry},
    VOLUME = {20},
      YEAR = {2012},
    NUMBER = {4},
     PAGES = {803--867},
      ISSN = {1019-8385,1944-9992},
   MRCLASS = {53C38},
  MRNUMBER = {2981841},
MRREVIEWER = {Andreas\ Savas-Halilaj},
       DOI = {10.4310/CAG.2012.v20.n4.a5},
       URL = {https://doi.org/10.4310/CAG.2012.v20.n4.a5},
}

@article{Mad22,
    AUTHOR = {Madnick, Jesse},
     TITLE = {The second variation for null-torsion holomorphic curves in
              the 6-sphere},
   JOURNAL = {J. Geom. Anal.},
  FJOURNAL = {Journal of Geometric Analysis},
    VOLUME = {32},
      YEAR = {2022},
    NUMBER = {12},
     PAGES = {Paper No. 295, 43},
      ISSN = {1050-6926,1559-002X},
   MRCLASS = {53C38 (53A10 53C40 53C42 58E12)},
  MRNUMBER = {4487759},
MRREVIEWER = {Takashi\ Sakai},
       DOI = {10.1007/s12220-022-01040-9},
       URL = {https://doi.org/10.1007/s12220-022-01040-9},
}

@article{Ma85,
    AUTHOR = {Mashimo, Katsuya},
     TITLE = {Homogeneous totally real submanifolds of {$S^6$}},
   JOURNAL = {Tsukuba J. Math.},
  FJOURNAL = {Tsukuba Journal of Mathematics},
    VOLUME = {9},
      YEAR = {1985},
    NUMBER = {1},
     PAGES = {185--202},
      ISSN = {0387-4982,2423-821X},
   MRCLASS = {53C40 (53C15 53C30)},
  MRNUMBER = {794670},
MRREVIEWER = {Lieven\ Vanhecke},
       DOI = {10.21099/tkbjm/1496160202},
       URL = {https://doi.org/10.21099/tkbjm/1496160202},
}

@article{Mc98,
    AUTHOR = {McLean, Robert C.},
     TITLE = {Deformations of calibrated submanifolds},
   JOURNAL = {Comm. Anal. Geom.},
  FJOURNAL = {Communications in Analysis and Geometry},
    VOLUME = {6},
      YEAR = {1998},
    NUMBER = {4},
     PAGES = {705--747},
      ISSN = {1019-8385,1944-9992},
   MRCLASS = {53C42 (32G10 32J18 53C25 58D27)},
  MRNUMBER = {1664890},
MRREVIEWER = {N.\ J.\ Hitchin},
       DOI = {10.4310/CAG.1998.v6.n4.a4},
       URL = {https://doi.org/10.4310/CAG.1998.v6.n4.a4},
}

@article{Moore,
    AUTHOR = {Moore, Kim},
     TITLE = {Deformations of conically singular {C}ayley submanifolds},
   JOURNAL = {J. Geom. Anal.},
  FJOURNAL = {Journal of Geometric Analysis},
    VOLUME = {29},
      YEAR = {2019},
    NUMBER = {3},
     PAGES = {2147--2216},
      ISSN = {1050-6926,1559-002X},
   MRCLASS = {53C38},
  MRNUMBER = {3969424},
MRREVIEWER = {Kotaro\ Kawai},
       DOI = {10.1007/s12220-018-0074-7},
       URL = {https://doi.org/10.1007/s12220-018-0074-7},
}

@article{NV13,
    AUTHOR = {Nadirashvili, Nikolai and Vl\u{a}du\c{t}, Serge},
     TITLE = {Homogeneous solutions of fully nonlinear elliptic equations in
              four dimensions},
   JOURNAL = {Comm. Pure Appl. Math.},
  FJOURNAL = {Communications on Pure and Applied Mathematics},
    VOLUME = {66},
      YEAR = {2013},
    NUMBER = {10},
     PAGES = {1653--1662},
      ISSN = {0010-3640,1097-0312},
   MRCLASS = {35J60 (35B65)},
  MRNUMBER = {3084701},
MRREVIEWER = {Fabiana\ Leoni},
       DOI = {10.1002/cpa.21456},
       URL = {https://doi.org/10.1002/cpa.21456},
}

@article{Oh90,
    AUTHOR = {Oh, Yong-Geun},
     TITLE = {Second variation and stabilities of minimal {L}agrangian
              submanifolds in {K}\"{a}hler manifolds},
   JOURNAL = {Invent. Math.},
  FJOURNAL = {Inventiones Mathematicae},
    VOLUME = {101},
      YEAR = {1990},
    NUMBER = {2},
     PAGES = {501--519},
      ISSN = {0020-9910,1432-1297},
   MRCLASS = {58E15 (53C40 53C55)},
  MRNUMBER = {1062973},
MRREVIEWER = {Yang\ Lian\ Pan},
       DOI = {10.1007/BF01231513},
       URL = {https://doi.org/10.1007/BF01231513},
}

@article{Ohn07,
    AUTHOR = {Ohnita, Yoshihiro},
     TITLE = {Stability and rigidity of special {L}agrangian cones over
              certain minimal {L}egendrian orbits},
   JOURNAL = {Osaka J. Math.},
  FJOURNAL = {Osaka Journal of Mathematics},
    VOLUME = {44},
      YEAR = {2007},
    NUMBER = {2},
     PAGES = {305--334},
      ISSN = {0030-6126},
   MRCLASS = {53C38 (53C42)},
  MRNUMBER = {2351004},
MRREVIEWER = {Spiro\ Karigiannis},
       URL = {http://projecteuclid.org/euclid.ojm/1183667983},
}

@article{Pan17,
    AUTHOR = {Pan, Xuanyu},
     TITLE = {Spaces of low-degree rational curves on {F}ano complete
              intersections},
   JOURNAL = {Int. Math. Res. Not. IMRN},
      YEAR = {2020},
    NUMBER = {24},
     PAGES = {10346--10380},
  MRNUMBER = {4190405},
       DOI = {10.1093/imrn/rnz026},
}

@article{Si83,
    AUTHOR = {Simon, Leon},
     TITLE = {Asymptotics for a class of nonlinear evolution equations, with
              applications to geometric problems},
   JOURNAL = {Ann. of Math. (2)},
  FJOURNAL = {Annals of Mathematics. Second Series},
    VOLUME = {118},
      YEAR = {1983},
    NUMBER = {3},
     PAGES = {525--571},
      ISSN = {0003-486X,1939-8980},
   MRCLASS = {58G11 (35B40 49F99 58E20)},
  MRNUMBER = {727703},
MRREVIEWER = {Helmut\ Kaul},
       DOI = {10.2307/2006981},
       URL = {https://doi.org/10.2307/2006981},
}

@article{Sim68,
    AUTHOR = {Simons, James},
     TITLE = {Minimal varieties in {R}iemannian manifolds},
   JOURNAL = {Ann. of Math. (2)},
  FJOURNAL = {Annals of Mathematics. Second Series},
    VOLUME = {88},
      YEAR = {1968},
     PAGES = {62--105},
      ISSN = {0003-486X},
   MRCLASS = {53.04 (35.00)},
  MRNUMBER = {233295},
MRREVIEWER = {W.\ F.\ Pohl},
       DOI = {10.2307/1970556},
       URL = {https://doi.org/10.2307/1970556},
}

@article{Sm89,
    AUTHOR = {Smale, Nathan},
     TITLE = {Minimal hypersurfaces with many isolated singularities},
   JOURNAL = {Ann. of Math. (2)},
  FJOURNAL = {Annals of Mathematics. Second Series},
    VOLUME = {130},
      YEAR = {1989},
    NUMBER = {3},
     PAGES = {603--642},
      ISSN = {0003-486X,1939-8980},
   MRCLASS = {53A10 (49Q05 53C42)},
  MRNUMBER = {1025168},
MRREVIEWER = {Jon\ T.\ Pitts},
       DOI = {10.2307/1971456},
       URL = {https://doi.org/10.2307/1971456},
}

@article{SSY75,
    AUTHOR = {Schoen, R. and Simon, L. and Yau, S. T.},
     TITLE = {Curvature estimates for minimal hypersurfaces},
   JOURNAL = {Acta Math.},
  FJOURNAL = {Acta Mathematica},
    VOLUME = {134},
      YEAR = {1975},
    NUMBER = {3-4},
     PAGES = {275--288},
      ISSN = {0001-5962,1871-2509},
   MRCLASS = {53C40 (49F10)},
  MRNUMBER = {423263},
MRREVIEWER = {Robert\ Gulliver},
       DOI = {10.1007/BF02392104},
       URL = {https://doi.org/10.1007/BF02392104},
}

@article{ES23,
    AUTHOR = {Edelen, Nick and Spolaor, Luca},
     TITLE = {Regularity of minimal surfaces near quadratic cones},
   JOURNAL = {Ann. of Math. (2)},
  FJOURNAL = {Annals of Mathematics. Second Series},
    VOLUME = {198},
      YEAR = {2023},
    NUMBER = {3},
     PAGES = {1013--1046},
      ISSN = {0003-486X,1939-8980},
   MRCLASS = {49Q05 (35J93 49Q20 53A10)},
  MRNUMBER = {4660135},
MRREVIEWER = {Annalisa\ Cesaroni},
       DOI = {10.4007/annals.2023.198.3.2},
       URL = {https://doi.org/10.4007/annals.2023.198.3.2},
}

@article{LO77,
    AUTHOR = {Lawson, Jr., H. B. and Osserman, R.},
     TITLE = {Non-existence, non-uniqueness and irregularity of solutions to
              the minimal surface system},
   JOURNAL = {Acta Math.},
  FJOURNAL = {Acta Mathematica},
    VOLUME = {139},
      YEAR = {1977},
    NUMBER = {1-2},
     PAGES = {1--17},
      ISSN = {0001-5962,1871-2509},
   MRCLASS = {35J60 (53A10 58E12)},
  MRNUMBER = {452745},
       DOI = {10.1007/BF02392232},
       URL = {https://doi.org/10.1007/BF02392232},
}

@article{NZ24,
    AUTHOR = {Nie, Zhaohu and Zhang, Yongsheng},
     TITLE = {Instability of {T}ype ({II}) {L}awson-{O}sserman cones},
   JOURNAL = {Calc. Var. Partial Differential Equations},
  FJOURNAL = {Calculus of Variations and Partial Differential Equations},
    VOLUME = {63},
      YEAR = {2024},
    NUMBER = {9},
     PAGES = {Paper No. 227, 16},
      ISSN = {0944-2669,1432-0835},
   MRCLASS = {49Q05 (53A10 53C42 58E20)},
  MRNUMBER = {4805881},
MRREVIEWER = {Dorian\ Martino},
       DOI = {10.1007/s00526-024-02834-1},
       URL = {https://doi.org/10.1007/s00526-024-02834-1},
}

@inproceedings{CdCK70,
    AUTHOR = {Chern, S. S. and do Carmo, M. and Kobayashi, S.},
     TITLE = {Minimal submanifolds of a sphere with second fundamental form
              of constant length},
 BOOKTITLE = {Functional {A}nalysis and {R}elated {F}ields ({P}roc. {C}onf.
              for {M}. {S}tone, {U}niv. {C}hicago, {C}hicago, {I}ll., 1968)},
     PAGES = {59--75},
 PUBLISHER = {Springer, New York-Berlin},
      YEAR = {1970},
   MRCLASS = {53.74},
  MRNUMBER = {273546},
MRREVIEWER = {B.\ Smyth},
}

@book{GT01,
    AUTHOR = {Gilbarg, David and Trudinger, Neil S.},
     TITLE = {Elliptic partial differential equations of second order},
    SERIES = {Classics in Mathematics},
 PUBLISHER = {Springer-Verlag, Berlin},
      YEAR = {2001},
      NOTE = {Reprint of the 1998 edition},
      ISBN = {3-540-41160-7},
   MRCLASS = {35-02 (35Jxx)},
  MRNUMBER = {1814364},
}

@misc{Cui26,
  author = {Cui, Hongbin},
  title = {Laplacian algebras and subcalibrations for minimal hypercones},
  note = {Preprint, arXiv:2609.17217v2},
  year = {2026}
}

@misc{CMSW25,
  author = {Chodosh, Otis and Mantoulidis, Christos and Schulze, Felix and Wang, Zhihan},
  title = {Generic regularity for minimizing hypersurfaces in dimension 11},
  note = {Preprint, arXiv:2506.12852},
  year = {2025}
}

@incollection{Cho26,
  author = {Chodosh, Otis},
  title = {Minimal surfaces and comparison geometry},
  booktitle = {Proceedings of the {I}nternational {C}ongress of {M}athematicians 2026, {V}ol. 4},
  publisher = {{SIAM, Philadelphia, PA}},
  year = {2026},
  pages = {82--102},
  doi = {10.1137/25M1804340}
}

@article{CW83,
    AUTHOR = {Choi, Hyeong In and Wang, Ai Nung},
     TITLE = {A first eigenvalue estimate for minimal hypersurfaces},
   JOURNAL = {J. Differential Geom.},
  FJOURNAL = {Journal of Differential Geometry},
    VOLUME = {18},
      YEAR = {1983},
    NUMBER = {3},
     PAGES = {559--562},
      ISSN = {0022-040X,1945-743X},
   MRCLASS = {53C42 (58G25)},
  MRNUMBER = {723817},
MRREVIEWER = {Samuel\ I.\ Goldberg},
       URL = {http://projecteuclid.org/euclid.jdg/1214437788},
}

@article{Per02,
    AUTHOR = {Perdomo, Oscar},
     TITLE = {First stability eigenvalue characterization of {C}lifford
              hypersurfaces},
   JOURNAL = {Proc. Amer. Math. Soc.},
  FJOURNAL = {Proceedings of the American Mathematical Society},
    VOLUME = {130},
      YEAR = {2002},
    NUMBER = {11},
     PAGES = {3379--3384},
      ISSN = {0002-9939,1088-6826},
   MRCLASS = {53C42 (58J50)},
  MRNUMBER = {1913017},
MRREVIEWER = {Hillel\ Gauchman},
       DOI = {10.1090/S0002-9939-02-06451-1},
       URL = {https://doi.org/10.1090/S0002-9939-02-06451-1},
}

@article{Wu93,
    AUTHOR = {Wu, Chuan Xi},
     TITLE = {New characterizations of the {C}lifford tori and the
              {V}eronese surface},
   JOURNAL = {Arch. Math. (Basel)},
  FJOURNAL = {Archiv der Mathematik},
    VOLUME = {61},
      YEAR = {1993},
    NUMBER = {3},
     PAGES = {277--284},
      ISSN = {0003-889X,1420-8938},
   MRCLASS = {53C42 (53C20 53C40)},
  MRNUMBER = {1231163},
MRREVIEWER = {An-Min\ Li},
       DOI = {10.1007/BF01198725},
       URL = {https://doi.org/10.1007/BF01198725},
}

@article{Bar19,
    AUTHOR = {B\"{a}r, Christian},
     TITLE = {The curl operator on odd-dimensional manifolds},
   JOURNAL = {J. Math. Phys.},
  FJOURNAL = {Journal of Mathematical Physics},
    VOLUME = {60},
      YEAR = {2019},
    NUMBER = {3},
     PAGES = {031501, 16},
      ISSN = {0022-2488,1089-7658},
   MRCLASS = {53A45},
  MRNUMBER = {3920324},
MRREVIEWER = {Alfonso\ Garc\'{\i}a-Parrado},
       DOI = {10.1063/1.5082528},
       URL = {https://doi.org/10.1063/1.5082528},
}

@misc{DG26,
      title={Special {L}agrangians with multiple isolated singularities}, 
      author={Bryan Dimler and Filippo Gaia},
      year={2026},
      eprint={2607.26302},
      archivePrefix={arXiv},
      primaryClass={math.DG},
      url={https://arxiv.org/abs/2607.26302},
      note= {arXiv preprint: 2607.26302},
}

@book{Joyce07,
    AUTHOR = {Joyce, Dominic D.},
     TITLE = {Riemannian holonomy groups and calibrated geometry},
    SERIES = {Oxford Graduate Texts in Mathematics},
    VOLUME = {12},
 PUBLISHER = {Oxford University Press, Oxford},
      YEAR = {2007},
      ISBN = {978-0-19-921559-1},
   MRCLASS = {53C38 (53C29)},
  MRNUMBER = {2292510},
MRREVIEWER = {Spiro\ Karigiannis},
}

@article{Bar93,
    AUTHOR = {B\"{a}r, Christian},
     TITLE = {Real {K}illing spinors and holonomy},
   JOURNAL = {Comm. Math. Phys.},
  FJOURNAL = {Communications in Mathematical Physics},
    VOLUME = {154},
      YEAR = {1993},
    NUMBER = {3},
     PAGES = {509--521},
      ISSN = {0010-3616,1432-0916},
   MRCLASS = {53C25 (58G30)},
  MRNUMBER = {1224089},
MRREVIEWER = {Oussama\ Hijazi},
       URL = {http://projecteuclid.org/euclid.cmp/1104253076},
}

@book{BG08,
    AUTHOR = {Boyer, Charles P. and Galicki, Krzysztof},
     TITLE = {Sasakian geometry},
    SERIES = {Oxford Mathematical Monographs},
 PUBLISHER = {Oxford University Press, Oxford},
      YEAR = {2008},
      ISBN = {978-0-19-856495-9},
   MRCLASS = {53C25 (14J45 32J27 53-02 57R30 57S25)},
  MRNUMBER = {2382957},
MRREVIEWER = {Andrew\ Swann},
}

@article{Law69,
    AUTHOR = {Lawson, Jr., H. Blaine},
     TITLE = {Local rigidity theorems for minimal hypersurfaces},
   JOURNAL = {Ann. of Math. (2)},
  FJOURNAL = {Annals of Mathematics. Second Series},
    VOLUME = {89},
      YEAR = {1969},
     PAGES = {187--197},
      ISSN = {0003-486X},
   MRCLASS = {53.74},
  MRNUMBER = {238229},
MRREVIEWER = {K.\ Nomizu},
       DOI = {10.2307/1970816},
       URL = {https://doi.org/10.2307/1970816},
}

@article{PR24,
    AUTHOR = {Pacini, Tommaso and Raffero, Alberto},
     TITLE = {Variation formulae for the volume of coassociative
              submanifolds},
   JOURNAL = {Ann. Global Anal. Geom.},
  FJOURNAL = {Annals of Global Analysis and Geometry},
    VOLUME = {65},
      YEAR = {2024},
    NUMBER = {3},
     PAGES = {Paper No. 24, 27},
      ISSN = {0232-704X,1572-9060},
   MRCLASS = {53C38 (53C29)},
  MRNUMBER = {4739885},
       DOI = {10.1007/s10455-024-09955-y},
       URL = {https://doi.org/10.1007/s10455-024-09955-y},
}

@misc{Dim26b,
  author = {Dimler, Bryan},
  title  = {An explicit spectral gap for minimal hypercones},
  note   = {Available at \url{https://sites.google.com/view/bryandimlermath/research}},
  year   = {2026}
}

@article{Fra66,
    AUTHOR = {Frankel, T.},
     TITLE = {On the fundamental group of a compact minimal submanifold},
   JOURNAL = {Ann. of Math. (2)},
  FJOURNAL = {Annals of Mathematics. Second Series},
    VOLUME = {83},
      YEAR = {1966},
     PAGES = {68--73},
      ISSN = {0003-486X},
   MRCLASS = {53.74 (57.00)},
  MRNUMBER = {187183},
MRREVIEWER = {R.\ Hermann},
       DOI = {10.2307/1970471},
       URL = {https://doi.org/10.2307/1970471},
}

@article{ES24,
    AUTHOR = {Edelen, Nick and Sz\'{e}kelyhidi, G\'{a}bor},
     TITLE = {A {L}iouville-type theorem for cylindrical cones},
   JOURNAL = {Comm. Pure Appl. Math.},
  FJOURNAL = {Communications on Pure and Applied Mathematics},
    VOLUME = {77},
      YEAR = {2024},
    NUMBER = {8},
     PAGES = {3557--3580},
      ISSN = {0010-3640,1097-0312},
   MRCLASS = {53C42 (49Q05 53A10)},
  MRNUMBER = {4764748},
MRREVIEWER = {Andreas\ Savas-Halilaj},
       DOI = {10.1002/cpa.22192},
       URL = {https://doi.org/10.1002/cpa.22192},
}

@article{Si94,
    AUTHOR = {Simon, Leon},
     TITLE = {Uniqueness of some cylindrical tangent cones},
   JOURNAL = {Comm. Anal. Geom.},
  FJOURNAL = {Communications in Analysis and Geometry},
    VOLUME = {2},
      YEAR = {1994},
    NUMBER = {1},
     PAGES = {1--33},
      ISSN = {1019-8385,1944-9992},
   MRCLASS = {49Q05 (49J52)},
  MRNUMBER = {1312675},
MRREVIEWER = {Sisto\ Baldo},
       DOI = {10.4310/CAG.1994.v2.n1.a1},
       URL = {https://doi.org/10.4310/CAG.1994.v2.n1.a1},
}

@article{Sm91,
    AUTHOR = {Smale, Nathan},
     TITLE = {An equivariant construction of minimal surfaces with
              nontrivial singular sets},
   JOURNAL = {Indiana Univ. Math. J.},
  FJOURNAL = {Indiana University Mathematics Journal},
    VOLUME = {40},
      YEAR = {1991},
    NUMBER = {2},
     PAGES = {595--616},
      ISSN = {0022-2518,1943-5258},
   MRCLASS = {53A10 (35J60 49Q05 58E12)},
  MRNUMBER = {1119190},
MRREVIEWER = {Friedrich\ Sauvigny},
       DOI = {10.1512/iumj.1991.40.40028},
       URL = {https://doi.org/10.1512/iumj.1991.40.40028},
}

@article{Sm93,
    AUTHOR = {Smale, Nathan},
     TITLE = {Geometric {P}.{D}.{E}.s with isolated singularities},
   JOURNAL = {J. Reine Angew. Math.},
  FJOURNAL = {Journal f\"{u}r die Reine und Angewandte Mathematik. [Crelle's
              Journal]},
    VOLUME = {440},
      YEAR = {1993},
     PAGES = {1--41},
      ISSN = {0075-4102,1435-5345},
   MRCLASS = {58G20 (53A10 58E20 58G18)},
  MRNUMBER = {1225956},
MRREVIEWER = {Libin\ Mou},
       DOI = {10.1515/crll.1993.440.1},
       URL = {https://doi.org/10.1515/crll.1993.440.1},
}

@article{Bry82,
    AUTHOR = {Bryant, Robert L.},
     TITLE = {Submanifolds and special structures on the octonians},
   JOURNAL = {J. Differential Geom.},
  FJOURNAL = {Journal of Differential Geometry},
    VOLUME = {17},
      YEAR = {1982},
    NUMBER = {2},
     PAGES = {185--232},
      ISSN = {0022-040X,1945-743X},
   MRCLASS = {53C55 (22E99 53C40)},
  MRNUMBER = {664494},
MRREVIEWER = {Franco\ Tricerri},
       URL = {http://projecteuclid.org/euclid.jdg/1214436919},
}

@article{Car38,
    AUTHOR = {Cartan, \'{E}lie},
     TITLE = {Familles de surfaces isoparam\'{e}triques dans les espaces \`a
              courbure constante},
   JOURNAL = {Ann. Mat. Pura Appl.},
  FJOURNAL = {Annali di Matematica Pura ed Applicata},
    VOLUME = {17},
      YEAR = {1938},
    NUMBER = {1},
     PAGES = {177--191},
   MRCLASS = {DML},
  MRNUMBER = {1553310},
       DOI = {10.1007/BF02410700},
       URL = {https://doi.org/10.1007/BF02410700},
}

@article{AP13,
    AUTHOR = {Al\'{\i}as, Luis J. and Piccione, Paolo},
     TITLE = {Bifurcation of constant mean curvature tori in {E}uclidean
              spheres},
   JOURNAL = {J. Geom. Anal.},
  FJOURNAL = {Journal of Geometric Analysis},
    VOLUME = {23},
      YEAR = {2013},
    NUMBER = {2},
     PAGES = {677--708},
      ISSN = {1050-6926,1559-002X},
   MRCLASS = {58J55 (53C42)},
  MRNUMBER = {3023855},
MRREVIEWER = {Tatyana\ E.\ Barron},
       DOI = {10.1007/s12220-011-9260-6},
       URL = {https://doi.org/10.1007/s12220-011-9260-6},
}

@article{Sim74,
    AUTHOR = {Simoes, Plinio},
     TITLE = {On a class of minimal cones in {${\bf R}\sp{n}$}},
   JOURNAL = {Bull. Amer. Math. Soc.},
    VOLUME = {80},
      YEAR = {1974},
     PAGES = {488--489},
  MRNUMBER = {331197},
       DOI = {10.1090/S0002-9904-1974-13461-0},
}

@article{Lin87,
    AUTHOR = {Lin, Fang-Hua},
     TITLE = {Minimality and stability of minimal hypersurfaces in {${\bf R}^N$}},
   JOURNAL = {Bull. Austral. Math. Soc.},
    VOLUME = {36},
      YEAR = {1987},
    NUMBER = {2},
     PAGES = {209--214},
  MRNUMBER = {909768},
       DOI = {10.1017/S0004972700026484},
}

@article{Ej83,
    AUTHOR = {Ejiri, Norio},
     TITLE = {The index of minimal immersions of {$S^2$} into {$S^{2n}$}},
   JOURNAL = {Math. Z.},
    VOLUME = {184},
      YEAR = {1983},
    NUMBER = {1},
     PAGES = {127--132},
  MRNUMBER = {711733},
       DOI = {10.1007/BF01162011},
}

@article{Bry82b,
    AUTHOR = {Bryant, Robert L.},
     TITLE = {Conformal and minimal immersions of compact surfaces into the {$4$}-sphere},
   JOURNAL = {J. Differential Geom.},
    VOLUME = {17},
      YEAR = {1982},
    NUMBER = {3},
     PAGES = {455--473},
  MRNUMBER = {679067},
}
\enlargethispage{4\baselineskip}

\end{document}